\documentclass{amsart}
\usepackage{amssymb}

\pdfoutput=1

\usepackage[utf8]{inputenc}
\usepackage[T1]{fontenc}
\usepackage[backend=biber,
            isbn=false,
            doi=false,
            maxbibnames=9,
            giveninits=true,
            style=alphabetic,
            citestyle=alphabetic]{biblatex}
\usepackage{url}
\renewbibmacro{in:}{}
\bibliography{skeins.bib}

\usepackage{xcolor}
\definecolor{e-mail}{rgb}{0,.40,.80}
\definecolor{reference}{rgb}{.20,.60,.22}
\definecolor{citation}{rgb}{0,.40,.80}
\usepackage[colorlinks=true,
            linkcolor=reference,
            citecolor=citation,
            urlcolor=e-mail]{hyperref}

\usepackage[all]{xy}
\usepackage{cleveref}
\usepackage{eucal}
\usepackage{mathrsfs}
\usepackage{fullpage}
\usepackage{verbatim}
\usepackage{stmaryrd}
\usepackage{enumitem}

\usepackage{tikz}
\usetikzlibrary{arrows.meta,calc,braids}

\usepackage{todonotes,setspace}

\usepackage{todonotes,setspace}

\newtheorem{maintheorem}{Theorem}

\newtheorem{thm}{Theorem}[section]
\newtheorem{prop}[thm]{Proposition}
\newtheorem{lm}[thm]{Lemma}
\crefname{lm}{lemma}{lemmas}
\newtheorem{cor}[thm]{Corollary}

\theoremstyle{definition}
\newtheorem{defn}[thm]{Definition}
\newtheorem{example}[thm]{Example}

\theoremstyle{remark}
\newtheorem{remark}[thm]{Remark}

\AddToHook{env/lm/begin}{\crefalias{thm}{lm}}
\AddToHook{env/prop/begin}{\crefalias{thm}{prop}}
\AddToHook{env/cor/begin}{\crefalias{thm}{cor}}
\AddToHook{env/defn/begin}{\crefalias{thm}{defn}}
\AddToHook{env/example/begin}{\crefalias{thm}{example}}
\AddToHook{env/remark/begin}{\crefalias{thm}{remark}}

\newcommand{\bA}{\mathbf{A}}
\newcommand{\C}{\mathbf{C}}
\newcommand{\bD}{\mathbf{D}}
\newcommand{\bbD}{\mathbb{D}}

\newcommand{\bL}{\mathbf{L}}
\newcommand{\bbL}{\mathbb{L}}

\newcommand{\Q}{\mathbf{Q}}
\newcommand{\R}{\mathbf{R}}
\newcommand{\bT}{\mathbf{T}}
\newcommand{\Z}{\mathbf{Z}}

\newcommand{\B}{\mathrm{B}}
\newcommand{\rC}{\mathrm{C}}
\newcommand{\rD}{\mathrm{D}}
\newcommand{\rH}{\mathrm{H}}

\newcommand{\rM}{\mathrm{M}}
\newcommand{\rN}{\mathrm{N}}
\newcommand{\rR}{\mathrm{R}}
\newcommand{\T}{\mathrm{T}}

\newcommand{\rZ}{\mathrm{Z}}

\newcommand{\fb}{\mathfrak{b}}
\newcommand{\fg}{\mathfrak{g}}
\newcommand{\fh}{\mathfrak{h}}
\newcommand{\fn}{\mathfrak{n}}
\newcommand{\fp}{\mathfrak{p}}
\newcommand{\ft}{\mathfrak{t}}
\newcommand{\fu}{\mathfrak{u}}

\newcommand{\cA}{\mathcal{A}}
\newcommand{\cC}{\mathcal{C}}
\newcommand{\cD}{\mathcal{D}}
\newcommand{\cF}{\mathcal{F}}
\newcommand{\cG}{\mathcal{G}}
\newcommand{\cI}{\mathcal{I}}
\newcommand{\cJ}{\mathcal{J}}
\newcommand{\cL}{\mathcal{L}}
\newcommand{\cM}{\mathcal{M}}

\newcommand{\cO}{\mathcal{O}}
\newcommand{\cS}{\mathcal{S}}
\newcommand{\cX}{\mathcal{X}}

\newcommand{\sfE}{\mathsf{E}}
\newcommand{\sfG}{\mathsf{G}}

\newcommand{\sfM}{\mathsf{M}}
\newcommand{\sfW}{\mathsf{W}}

\newcommand{\hLambda}{\check{\Lambda}}
\newcommand{\bu}{\mathbf{1}}

\newcommand{\Ad}{\mathrm{Ad}}
\newcommand{\ad}{\mathrm{ad}}
\newcommand{\Ann}{\mathbb{A}\mathrm{nn}}
\newcommand{\AMM}{\mathrm{AMM}}
\newcommand{\an}{\mathrm{an}}
\newcommand{\Aut}{\mathrm{Aut}}
\newcommand{\bb}{\mathrm{bb}}

\newcommand{\Bun}{\mathrm{Bun}}

\newcommand{\can}{\mathrm{can}}
\newcommand{\Ch}{\mathrm{Ch}}

\newcommand{\cl}{\mathrm{cl}}

\newcommand{\codim}{\operatorname{codim}}
\newcommand{\coh}{\mathrm{coh}}
\newcommand{\colim}{\operatorname*{colim}}

\newcommand{\rConn}{\mathrm{Conn}}
\newcommand{\Conn}{\mathsf{Conn}}
\newcommand{\const}{\mathrm{const}}
\newcommand{\coord}{\mathrm{coord}}
\newcommand{\cpl}{\mathrm{cpl}}
\newcommand{\Crit}{\mathrm{Crit}}
\newcommand{\bDb}{\mathbf{D}^{\mathrm{b}}}
\newcommand{\Dbc}{\mathbf{D}^{\mathrm{b}}_{\mathrm{c}}}

\newcommand{\Der}{\operatorname{Der}}
\newcommand{\sDer}{\operatorname{\mathsf{Der}}}
\newcommand{\dR}{\mathrm{dR}}
\newcommand{\DR}{\mathrm{DR}}
\renewcommand{\d}{\mathrm{d}}
\newcommand{\ddr}{\mathrm{d}_{\mathrm{dR}}}
\newcommand{\End}{\mathrm{End}}
\newcommand{\ev}{\mathrm{ev}}

\newcommand{\Ext}{\mathrm{Ext}}
\newcommand{\fd}{\mathrm{fd}}
\newcommand{\fib}{\mathrm{fib}}

\newcommand{\flip}{\mathrm{flip}}
\newcommand{\fr}{\mathrm{fr}}
\newcommand{\Fun}{\mathrm{Fun}}
\newcommand{\gen}{\mathrm{gen}}
\newcommand{\GL}{\mathrm{GL}}
\newcommand{\gl}{\mathfrak{gl}}
\newcommand{\Gm}{\mathbf{G}_{\mathrm{m}}}
\newcommand{\gr}{\operatorname{gr}}
\newcommand{\Hess}{\mathrm{Hess}}
\newcommand{\Higgs}{\mathrm{Higgs}}
\newcommand{\Hom}{\mathrm{Hom}}
\newcommand{\RcHom}{\mathbb{R}\mathcal{H}\mathrm{om}}

\newcommand{\HP}{\mathrm{HP}}
\newcommand{\id}{\mathrm{id}}

\newcommand{\Ind}{\mathrm{Ind}}
\newcommand{\ind}{\mathrm{ind}}
\newcommand{\irr}{\mathrm{irr}}

\newcommand{\Lag}{\mathrm{Lag}}
\newcommand{\cLie}{\mathcal{L}\mathrm{ie}}
\newcommand{\Lie}{\mathrm{Lie}}
\newcommand{\Loc}{\mathrm{Loc}}
\newcommand{\Map}{\mathrm{Map}}

\newcommand{\ML}{\mathrm{ML}}
\newcommand{\Mod}{\mathrm{Mod}}
\newcommand{\mop}{\otimes\op}

\newcommand{\oblv}{\mathrm{oblv}}
\newcommand{\obs}{\mathrm{obs}}
\newcommand{\op}{\mathrm{op}}
\newcommand{\Per}{\mathsf{Per}}
\newcommand{\per}{\mathrm{per}}

\newcommand{\Perv}{\mathrm{Perv}}
\newcommand{\PGL}{\mathrm{PGL}}

\newcommand{\pt}{\mathrm{pt}}

\newcommand{\rd}{\mathrm{rd}}
\renewcommand{\Re}{\operatorname{Re}}
\newcommand{\red}{\mathrm{red}}

\newcommand{\rel}{\mathrm{rel}}
\newcommand{\Rep}{\mathrm{Rep}}
\newcommand{\Shv}{\mathrm{Shv}}
\newcommand{\Sk}{\mathrm{Sk}}
\newcommand{\SkAlgint}{\mathrm{SkAlg}^{\mathrm{int}}}
\newcommand{\SkCat}{\mathrm{SkCat}}
\newcommand{\SL}{\mathrm{SL}}
\newcommand{\SO}{\mathrm{SO}}
\newcommand{\Sp}{\mathrm{Sp}}
\renewcommand{\sp}{\mathfrak{sp}}

\newcommand{\Spf}{\operatorname{Spf}}
\newcommand{\Spin}{\mathrm{Spin}}
\renewcommand{\ss}{\mathrm{ss}}
\newcommand{\STS}{\mathrm{STS}}
\newcommand{\SU}{\mathrm{SU}}
\newcommand{\Sym}{\mathrm{Sym}}

\newcommand{\symp}{\mathrm{symp}}
\newcommand{\tors}{\mathrm{tors}}
\newcommand{\tr}{\operatorname{tr}}

\newcommand{\tw}{\mathrm{tw}}
\newcommand{\Uh}{\mathrm{U}_\hbar}
\newcommand{\vir}{\mathrm{vir}}
\newcommand{\vol}{\mathrm{vol}}

\newcommand{\ZDr}{\mathrm{Z}_{\mathrm{Dr}}}

\newcommand{\defterm}[1]{\textbf{\emph{#1}}}

\newcommand{\KP}[1]{%
  \begin{tikzpicture}[baseline=-\dimexpr\fontdimen22\textfont2\relax, color=black, thick]
  #1
  \end{tikzpicture}%
}

\newcommand{\KPA}{%
  \KP{\filldraw[fill=none] circle (0.3);}%
}
\newcommand{\KPB}{%
  \KP{
    \draw (-0.3,-0.3) -- (0.3,0.3);
    \draw (-0.3,0.3) -- (-0.05,0.05);
    \draw (0.05,-0.05) -- (0.3,-0.3);
  }%
}
\newcommand{\KPC}{%
  \KP{%
    \draw (-0.3,-0.3) .. controls (0.05,0) .. (-0.3,0.3);
    \draw (0.3,-0.3) .. controls (-0.05,0) .. (0.3,0.3);
  }%
}
\newcommand{\KPD}{%
  \KP{%
    \draw (-0.3,0.3) .. controls (0,-0.05) .. (0.3,0.3);
    \draw (-0.3,-0.3) .. controls (0,0.05) .. (0.3,-0.3);
  }%
}

\begin{document}

\title{Skein modules via perverse sheaves}
\author{Sam Gunningham}
\address{Department of Mathematical Sciences, Montana State University, Bozeman, MT, USA}
\email{sam.gunningham@montana.edu}
\author{Pavel Safronov}
\address{School of Mathematics, University of Edinburgh, Edinburgh, UK}
\email{p.safronov@ed.ac.uk}
\begin{abstract}
In cohomological Donaldson--Thomas theory a central role is played by critical cohomology of moduli stacks. In this paper we relate the critical cohomology of the $G$-character stack of a closed oriented 3-manifold $M$, where $G$ is a connected reductive group, to the $G$-skein module of $M$. As a particular case, for $G=\SL_2(\C)$ we identify the zeroth framed complexified instanton Floer homology of Abouzaid--Manolescu with the completed generic Kauffman bracket skein module. These identifications allow us to define a Hall multiplication on completed generic skein modules and provide new estimates on the dimensions of generic skein modules for finite character stacks.
\end{abstract}

\maketitle

\section*{Introduction}

\subsection*{Skein modules}

The Jones polynomial of a link in $S^3$ as well as its close relative, the Kauffman bracket, are fundamental invariants in quantum topology. In an attempt to extend the Kauffman bracket to links in an arbitrary oriented 3-manifold $M$, Przytycki and Turaev \cite{Przytycki,Turaev} introduced the Kauffman bracket skein module $\Sk(M)$ which is a module over $\C[A, A^{-1}]$ generated by framed links in $M$ modulo isotopy invariance and the Kauffman bracket relations. The Kauffman bracket skein module $\Sk(M)$ is expected to be connected to subtle topological properties of the 3-manifold $M$, such as the existence of incompressible surfaces, and so its computation is an important problem in low-dimensional topology. It was shown by Bullock, Frohman and Kania-Bartoszynska \cite{BFKB} that there is an isomorphism
\[\Sk(M)|_{A=-1}\cong \cO(\Loc_{\SL_2}(M)),\]
where $\Loc_{\SL_2}(M) = \Hom(\pi_1(M), \SL_2) / \SL_2$ is the $\SL_2(\C)$ character stack of the manifold $M$. Thus, the Kauffman bracket skein module is a deformation (``quantization'') of the $\SL_2(\C)$ character stack of the 3-manifold.

It was observed by Walker \cite{Walker} that one can construct generalized skein modules starting with any ribbon category $\cC$. As in \cite{GJS} we will be interested in the ribbon category $\cC=\Rep^{\fd}_q(G)$ of representations of the quantum group over $\C[\![\hbar]\!]$ associated to a connected complex reductive group $G$ equipped with a nondegenerate pairing $(-, -)$ on its Lie algebra. We denote by $\Sk_G(M)$ the corresponding $G$-skein module, so that $\Sk_{\SL_2}(M) = \Sk(M)$ is the Kauffman bracket skein module defined over $\C[\![\hbar]\!]$ with $A=-\exp(\hbar/2)$. In the last 10 years computations of the dimensions of \emph{generic $G$-skein modules} $\Sk^{\gen}_G(M) = \Sk_G(M)[\hbar^{-1}]$ have attracted significant attention. Some of the computations of $\dim_{\C(\!(\hbar)\!)} \Sk^{\gen}_G(M)$ include the cases $(M=T^3,G=\SL_n, \GL_n)$ computed in \cite{Carrega,Gilmer,GJV}, the cases $(M=\Sigma_g\times S^1,G=\SL_2)$ computed in \cite{GilmerMasbaum,DetcherryWolff} and the cases $(M=T^2\times_\gamma S^1, G=\SL_2,\GL_n)$ for $\gamma\in\SL_2(\Z)$ computed in \cite{Kinnear,BJVV}. These computations involve either an analysis of links in $M$, a method which is difficult to generalize away from the case $G=\SL_2$, or the computation of the $\SL_n$ and $\GL_n$ skein categories of $T^2$ from \cite{GJV} which is only applicable to 3-manifolds obtained from $T^2$ in a controlled way and for groups of type A.

In this paper we will be interested in a close variant of the generic $G$-skein module introduced in \cite{GJS}: let $\widehat{\Sk}_G(M)$ be the completion of $\Sk_G(M)$ with respect to $\hbar$ and consider the \emph{completed generic $G$-skein module} $\widehat{\Sk}^{\gen}_G(M) = \widehat{\Sk}_G(M)[\hbar^{-1}]$. As shown in \cite[Proposition 4.10]{GJS}, the natural completion map
\[\Sk^{\gen}_G(M)\longrightarrow \widehat{\Sk}^{\gen}_G(M)\]
is surjective, so $\dim_{\C(\!(\hbar)\!)} \widehat{\Sk}^{\gen}_G(M)$ provides a lower bound for $\dim_{\C(\!(\hbar)\!)}\Sk^{\gen}_G(M)$.

\subsection*{Cohomological DT theory}

Our main result connects the completed generic $G$-skein module to cohomological Donaldson--Thomas invariants which we will now briefly recall. For a complex algebraic stack $X$ Joyce \cite{JoycedCrit} defined the notion of a d-critical structure $s$ on $X$; in particular, $X$ is smooth-locally the critical locus of a function $f\colon U\rightarrow \bA^1$ on a smooth scheme $U$. For a d-critical stack $(X, s)$ one has its virtual canonical bundle $K^{\vir}_X$ and an \emph{orientation} $o$ of $(X, s)$ is the choice of the square root line bundle $(K^{\vir}_X)^{1/2}$ of $K^{\vir}_X$. For an oriented d-critical stack $(X, s, o)$ the works \cite{KiemLi,BBDJS,BBBBJ} define a remarkable $\C$-linear perverse sheaf $\varphi_X$ on $X$ which we call the \emph{DT sheaf} which allows one to define cohomological DT invariants (also known as critical cohomology) of $X$ via the cohomology of $X$ with coefficients in $\varphi_X$. In recent years critical cohomology has been applied to define microlocal homology of quasi-smooth stacks \cite{SchefersMicrolocal,KinjoDimred}, critical cohomological Hall algebras of 3CY categories \cite{KS,KPS,Descombes} and Gopakumar--Vafa invariants of 3CY varieties \cite{MaulikToda}.

The oriented d-critical stack we care about is the character stack $\Loc_G(M)$ of a closed oriented 3-manifold, where $G$ is a connected complex reductive group equipped with a nondegenerate pairing $(-, -)$ on its Lie algebra: the d-critical structure is obtained from its $(-1)$-shifted symplectic derived enhancement constructed in \cite{PTVV} and the orientation is constructed in \cite{NaefSafronov} using adjoint Reidemeister torsion.

\subsection*{Main results}

Let us now state the main result. It will connect completed generic $G$-skein modules to \emph{renormalized} cohomological DT invariants of the oriented d-critical stack $\Loc_G(M)$. Here we recall that for a quasi-compact algebraic stack $X$, in addition to ordinary sheaf cohomology $\rH^0(X, -)$ and compactly supported cohomology $\rH^0_{\mathrm{c}}(X, -)$ there is also a mixed version $\rH^0_{\blacktriangle}(X, -)$ introduced in \cite{DGfiniteness}: the renormalized cohomology $\rH^0_{\blacktriangle}([Y/G], \cF)$, where $G$ is a connected reductive group, $Y$ an affine scheme with a $G$-action and $\cF$ a constructible complex, involves ordinary cohomology along $[Y/G]\rightarrow \B G$ and compactly supported cohomology along $\B G\rightarrow \pt$. The following is \cref{thm:main}, which proves a corrected version of \cite[Conjecture C]{GS}.

\begin{maintheorem}\label{mainthm:A}
Let $M$ be a closed oriented 3-manifold and $G$ a connected complex reductive group equipped with a nondegenerate $G$-invariant symmetric bilinear form on its Lie algebra. Then there is an isomorphism of $\C(\!(\hbar)\!)$-vector spaces
\[\widehat{\Sk}^{\gen}_G(M)\cong \rH^0_{\blacktriangle}(\Loc_G(M), \varphi_{\Loc_G(M)})(\!(\hbar)\!).\]
\end{maintheorem}

This theorem explains that the quantum invariant $\widehat{\Sk}^{\gen}_G(M)$ is completely captured by the \emph{classical} geometry of the character stack $\Loc_G(M)$. In future works we will use recent developments in the study of cohomological DT invariants of 3-manifolds \cite{Kaubrys,HennecartKinjo,KinjoMultiplicative} to provide new computations of completed generic $G$-skein modules. In this paper we restrict ourselves to the following two applications of this isomorphism:
\begin{enumerate}
    \item In \cref{thm:parabolicinduction} we use the results of \cite{KPS} on 3-dimensional cohomological Hall algebras to show that there is a parabolic induction map
    \[\ind_P\colon \widehat{\Sk}^{\gen}_L(M)\longrightarrow \widehat{\Sk}^{\gen}_G(M)\]
    for a parabolic subgroup $P\subset G$ with Levi factor $L$. The structure of parabolic subgroups of $\GL_n$ is particularly simple and we show in \cref{thm:hallmultiplication} that the parabolic induction maps assemble to provide a Hall multiplication on the graded vector space
    \[\bigoplus_n \widehat{\Sk}^{\gen}_{\GL_n}(M).\]
    We do not know of a way to define the parabolic induction map purely in skein-theoretic terms (in particular, it is unclear if there is a non-completed version $\ind_P\colon \Sk^{\gen}_L(M)\rightarrow \Sk^{\gen}_G(M)$), but such a parabolic induction map provides an important structure connecting different $G$-skein modules.
    \item In \cref{thm:SkfiniteLocG} we show that if the character stack $\Loc_G(M)$ is finite and smooth (i.e. it is a finite disjoint union of classifying stacks), then the completed $G$-skein module $\widehat{\Sk}_G(M)$ is free. In particular, $\dim_{\C(\!(\hbar)\!)} \widehat{\Sk}^{\gen}_G(M)$ coincides with the number of points in the $G$-character variety of $M$. A related result was shown in \cite{DKS}: if the Kauffman bracket skein module of $M$ is tame, then \[\dim_{\C(\!(\hbar)\!)}\Sk^{\gen}_{\SL_2}(M) \leq \dim_\C \cO(\Loc_{\SL_2}(M)).\]
    See \cref{ex:skeinfigureeight} for an example of a computation of $\widehat{\Sk}^{\gen}_{\SL_2}(M)$ when the Kauffman bracket skein module of $M$ is not tame (in particular, in the example the above inequality is violated).
\end{enumerate}

Using the DT sheaf Abouzaid and Manolescu \cite{AbouzaidManolescu} have defined \emph{complexified instanton Floer homology} groups of 3-manifolds $\HP^\bullet(M)$ and $\HP^\bullet_\sharp(M)$, which may be thought of as $\SL_2(\C)$ counterparts of the classical instanton Floer homology invariants of 3-manifolds associated to the group $\SU(2)$. However, neither $\HP^\bullet(M)$ nor $\HP^\bullet_\sharp(M)$ involves the character stack of $M$: $\HP^\bullet(M)$ is the cohomological DT invariant of the subset $\Ch^{\irr}_{\SL_2}(M)\subset \Ch_{\SL_2}(M) = \Hom(\pi_1(M), \SL_2)\sslash \SL_2$ of \emph{irreducible} characters in the $\SL_2$ character variety and $\HP^\bullet_\sharp(M)$ is the cohomological DT invariant of the twisted $\SL_2$ character variety of $M\sharp (T^2\times [0, 1])$. In \cref{cor:HPsharp} we show that one nevertheless has an isomorphism
\[\HP^0_\sharp(M)\cong \rH^0_{\blacktriangle}(\Loc_{\SL_2}(M), \varphi_{\Loc_{\SL_2}(M)})\]
and so \cref{mainthm:A} implies the following.

\begin{maintheorem}
Let $M$ be a closed oriented 3-manifold. Then there is an isomorphism of $\C(\!(\hbar)\!)$-vector spaces
\[\widehat{\Sk}^{\gen}_{\SL_2}(M)\cong \HP^0_\sharp(M)(\!(\hbar)\!).\]
\end{maintheorem}

\subsection*{Deformation quantization}

To establish \cref{mainthm:A} we use methods of deformation quantization. Namely, choose a Heegaard splitting of a closed oriented 3-manifold $M$ specified by a closed oriented surface $\Sigma$ of genus $g$ equipped with an orientation-preserving diffeomorphism $\sigma$ and a handlebody $U$ with boundary $\Sigma$, so that $M$ is obtained by gluing $U$ to itself along the boundary with respect to $\sigma$. Then we have the following algebraic objects associated to this geometry:
\begin{itemize}
    \item There is an algebra $\rD_q(G^g)$ of quantum differential operators defined over $\C[\![\hbar]\!]$ which provides a deformation quantization of $G^{2g}$. Moreover, $\sigma$ lifts to an automorphism of $\rD_q(G^g)$.
    \item There is a $\rD_q(G^g)$-module $\cO_q(G^g)$ which defines a deformation quantization of a Lagrangian subvariety $G^g\subset G^{2g}$.
    \item There is an isomorphism
    \[\widehat{\Sk}^{\gen}_G(M)\cong \left(\sigma(\cO_q(G^g))\otimes_{\rD_q(G^g)}\cO_q(G^g)\right)[\hbar^{-1}].\]
\end{itemize}

Thus, to prove \cref{mainthm:A} we have to relate quantized Lagrangian intersections to cohomological DT invariants. We call a deformation quantization $\cA_S$ of a smooth symplectic scheme $S$ a \emph{DQ algebra} and a deformation quantization $\cM_L$ of a line bundle on a smooth Lagrangian subvariety $L\subset S$ a \emph{DQ module simple along $L$}. We then show (see \cref{def:quantizedLagrangianperiod}) that given two such DQ modules $\cM_{L_1}, \cM_{L_2}$ simple along Lagrangians $L_1, L_2\subset S$ together with an additional self-duality structure there is a natural cohomology class
\[\Per_{\cap}(\cA_S, \cM_{L_1}, \cM_{L_2})\in\rH^1_{\dR}(L_1\cap L_2)[\![\hbar^2]\!]\]
which lives on the Lagrangian intersection. This is analogous to the Fedosov period \cite{Fedosov,NestTsygan,BezrukavnikovKaledin} (which is a class in $\rH^2_{\dR}(S)[\![\hbar]\!])$ parametrizing DQ algebras on a symplectic scheme $S$. The following statement is \cref{thm:DQDT}.

\begin{maintheorem}\label{mainthm:C}
Let $\cA_S$ be an antiinvolutive DQ algebra defined on a smooth complex symplectic scheme $S$ and $\cM_{L_1},\cM_{L_2}$ self-dual DQ modules simple along smooth Lagrangian subvarieties $L_1,L_2\subset S$. Suppose $\Per_\cap(\cA_S, \cM_{L_1}, \cM_{L_2}) = 0$ and $L_1\cap L_2$ is affine. Then there is an isomorphism
\[\rH^\bullet(L_1\cap L_2, \cM_{L_1}\otimes^{\bL}_{\cA_S}\cM_{L_2})[\hbar^{-1}]\cong \rH^\bullet(L_1\cap L_2, \varphi_{L_1\cap L_2})(\!(\hbar)\!).\]
\end{maintheorem}

A related result was shown in \cite[Theorem A]{GS} in the complex analytic setting instead of the complex algebraic setting we consider here. As $S$ is not proper, the corresponding algebraic-to-analytic comparison (shown in \cref{thm:DQGAGA}) is not automatic (see \cref{ex:GAGAfails}) and relies crucially on the self-duality conditions and the vanishing of the period $\Per_\cap(\cA_S, \cM_{L_1}, \cM_{L_2})$. Namely, using those conditions we reduce the algebraic-to-analytic comparison for quantized Lagrangian intersections to the algebraic-to-analytic comparison for the twisted de Rham complex which was shown in \cite{Sabbah,SabbahSaito,Schefers}.

To use \cref{mainthm:C} to prove \cref{mainthm:A} we check the assumptions as follows:
\begin{itemize}
    \item Self-duality of the deformation quantizations coming from skein modules follows from the following fundamental structure of the category of representations of the quantum group $\Rep_q(G)$ (which itself may be viewed as a ``deformation quantization'' of the classifying stack $\B G$) shown in \cref{sect:quantumgroups}: the bar involution of the quantum group provides a braided equivalence $\Rep_q(G)^{\sigma\op}\cong \Rep_{q^{-1}}(G)$, i.e. $\Rep_q(G)$ is a bar category with an antireal braiding in the sense of \cite{BeggsMajid}.
    \item The vanishing of the period $\Per_\cap(\cA_S, \cM_{L_1}, \cM_{L_2}) = 0$ is easy to check for $G$ a torus by an explicit computation (see \cref{prop:obsGm}). To reduce the computation for a general $G$ to the case of the torus we use the following result shown in \cref{thm:Higgscohomology} which may be of independent interest: if $G$ is a connected simply-connected simple group and $g\geq 3$, then $\rH^2(\Loc_G(\Sigma))$ is one-dimensional. Since $\Loc_G(\Sigma)$ is singular, the computation of this cohomology group is nontrivial. We use the recent nonabelian Hodge result of \cite{NAHT} to identify $\rH^2(\Loc_G(\Sigma))\cong \rH^2(\Higgs^{\ss}_G(\Sigma))$ and then use an estimate on the dimensions of the Harder--Narasimhan strata to relate $\rH^2(\Higgs^{\ss}_G(\Sigma))$ to $\rH^2(\Higgs_G(\Sigma))$ which is known to be one-dimensional by \cite{AtiyahBott}.
\end{itemize}

\subsection*{Perturbative complex Chern--Simons theory}

An isomorphism given by \cref{mainthm:A} has an interpretation as providing a stationary phase approximation for perturbative complex Chern--Simons theory for possibly degenerate critical points. Before we explain this interpretation, let us recall the stationary phase approximation. Let $U$ be a smooth complex algebraic variety of dimension $d$ and $f\colon U\rightarrow \bA^1$ a function. Let
\[\rH^{\rd}_p(U, f) = \lim_{r\rightarrow +\infty} \rH_p(U, f^{-1}\{\Re(z)\geq r\}; \C),\qquad \rH^p_{\rd}(U, f) = \colim_{r\rightarrow +\infty} \rH^p(U, f^{-1}\{\Re(z)\geq r\}; \C)\]
be the rapid decay homology and cohomology groups which are naturally dual \cite{FresanJossen}. Then there is a period isomorphism \cite{DimcaSaito,SabbahComparison,Hien}
\begin{equation}\label{eq:dRrd}
\rH^p(\Omega^\bullet_U, \ddr - \ddr f)\xrightarrow{\sim} \rH^p_{\rd}(U, f)
\end{equation}
from the twisted de Rham cohomology to the rapid decay cohomology given by the exponential integral
\[\gamma\in \rH^{\rd}_p(U, f), [\omega]\in \rH^p(\Omega^\bullet_U, \ddr - \ddr f)\mapsto \int_\gamma \omega \exp(-f).\]

There is also a formal analog of the period isomorphism \eqref{eq:dRrd} constructed in \cite{Sabbah,SabbahSaito} which is an isomorphism
\begin{equation}\label{eq:dRvanishing}
\rH^{p+d}(\Omega^\bullet_U(\!(\hbar)\!), \hbar\ddr - \ddr f)\xrightarrow{\sim} \bigoplus_{c\in \C} \rH^p(f^{-1}(c), \varphi_{f-c}(\C_U[d]))\otimes_\C\C(\!(\hbar)\!),
\end{equation}
from the formal twisted de Rham cohomology to the cohomology of the sheaf of vanishing cycles. Consider a nondegenerate critical point $x\in U$ of $f$, a top form $\omega$ on $U$ and $\gamma\in \rH^{\rd}_d(U, f)$ passing through $x$. Then the Hessian $\Hess_x(f)$ defines a nondegenerate quadratic form on $\T_x U$ and the choice of $\gamma$ provides an orientation of $\Hess_x(f)$. We then have the following contribution of $x$ to the asymptotic expansion of the exponential integral \cite[Part II]{AGV}:
\[\int_\gamma \omega \exp(-f/\hbar)\sim \exp(-f(x)/\hbar) \frac{(2\pi\hbar)^{d/2}}{\sqrt{\det(\Hess_x(f))}}\sum_{n=0}^\infty a_n\hbar^n.\]
The complex vector space $\varphi_{f-f(x)}(\C_U[d])|_x$ is one-dimensional and it has a canonical trivialization up to sign (determined by an orientation of $\Hess_x(f)$). Then the image of $[\omega]$ under \eqref{eq:dRvanishing} has value $\sum_{n=0}^\infty a_n\hbar^n$ up to scale; this follows from a compatibility between the isomorphism \eqref{eq:dRvanishing} with the natural $\hbar$-connections on both sides. Thus, one might think of the isomorphism \eqref{eq:dRvanishing} as providing the stationary phase approximation for exponential integrals for possibly degenerate critical points. We refer to \cite{KSHolomorphic} for more details on connections between rapid decay homology, twisted de Rham cohomology and exponential integrals.

Assuming an appropriate integrality condition on the pairing $(-, -)$ the Chern--Simons functional defines a holomorphic function
\[S_{CS}\colon \rConn_G(M)\longrightarrow \C/\Z\]
on the $\infty$-dimensional moduli space of all $G$-connections on $M$ modulo gauge. While we do not know a rigorous version of the isomorphism \eqref{eq:dRrd} for Chern--Simons theory, the perturbative version \eqref{eq:dRvanishing} has a rigorous version. Namely, critical points of $S_{CS}$ correspond to flat $G$-connections; using the Riemann--Hilbert correspondence we identify the set of critical points with $\Loc_G(M)$, the moduli stack of $G$-local systems. Thus, the right-hand side of \eqref{eq:dRvanishing} in this case is given by the critical cohomology of $\Loc_G(M)$. The left-hand side of \eqref{eq:dRvanishing} is given by possible insertions in the Chern--Simons path integral. These are precisely (perturbative) global observables in Chern--Simons theory and one can interpret $\widehat{\Sk}^{\gen}_G(M)$ as the space of Wilson loop observables in perturbative Chern--Simons theory. Thus, \cref{mainthm:A} provides a rigorous version of the isomorphism \eqref{eq:dRvanishing} for the complex Chern--Simons functional.

The isomorphism we construct in \cref{mainthm:A} is not canonical (it depends on the choice of the Heegaard splitting and the choice of the trivialization of the cohomology class $\Per_\cap$ of the quantized Lagrangian intersection in \cref{thm:DQDT}). It would be interesting to make it canonical and interpret the perturbative Chern--Simons invariants for compact Lie groups \cite{AxelrodSinger1,AxelrodSinger2,MnevWernli} as well as the analytically continued perturbative Chern--Simons invariants \cite{DGLZ,WittenAnalytic,DimofteGaroufalidis} in these terms.

\subsection*{Acknowledgements}

PS would like to thank Tasuki Kinjo and \v{S}ar\={u}nas Kaubrys for useful discussions. The work of SG was partially supported by NSF grant DMS-2202363. Part of this research was performed while SG was visiting the Institute
for Pure and Applied Mathematics (IPAM), which is supported by the National
Science Foundation (Grant No. DMS-2422832), for the long program ``Quantum Topology, Character Varieties and Low-Dimensional Geometry''. This material is based upon work supported by the National Science Foundation under Grant No. DMS-2424139, while the authors were in residence at SLMath in Berkeley, California, during the Fall 2026 semester.

\subsection*{AI disclosure}

LLMs were used to search the literature, proofread and give the proofs of \cref{lm:H1vanishing} and \cref{lm:lcicohomologyvanishing}. The rest of the mathematical content and the writing was done by humans.

\section{Deformation quantization modules}\label{sect:DQ}

In this section we work over the field $\C$ of complex numbers.

\subsection{Definitions}

In this section we recall the basics of deformation quantization (DQ) algebras on algebraic varieties following \cite{BezrukavnikovKaledin,KashiwaraSchapira}.

\begin{defn}
Let $S$ be a smooth Poisson variety. A \defterm{star product} is an associative $\C[\![\hbar]\!]$-bilinear multiplication $\cdot\colon \cO_S[\![\hbar]\!]\times \cO_S[\![\hbar]\!]\rightarrow \cO_S[\![\hbar]\!]$ which satisfies
\[f\cdot g = \sum_{i\geq 0} P_i(f, g)\hbar^i,\qquad f,g\in \cO_S,\]
where
\begin{enumerate}
    \item $P_i(-,-)$ is a bidifferential operator for any $i$.
    \item $P_0(f, g)=fg$ is the multiplication in $\cO_S$.
    \item $P_i(1, f) = P_i(f, 1) = 0$ for any $i\geq 1$.
    \item $P_1(f, g) - P_1(g, f) = \{f, g\}$.
\end{enumerate}
\end{defn}

\begin{defn}
Let $S$ be a smooth Poisson variety and $\cdot$ and $\cdot'$ are two star products on $S$. A \defterm{gauge transformation} is an isomorphism of $\C[\![\hbar]\!]$-algebras $\varphi\colon (\cO_S[\![\hbar]\!], \cdot)\rightarrow (\cO_S[\![\hbar]\!], \cdot')$ of the form
\[\varphi(f) = \sum_{i\geq 0} R_i(f)\hbar^i,\qquad f\in \cO_S,\]
where
\begin{enumerate}
    \item $R_i$ is a differential operator for any $i$.
    \item $R_0(f) = f$.
\end{enumerate}
\end{defn}

We have the following global version of star product algebras.

\begin{defn}
Let $S$ be a smooth Poisson variety. A \defterm{DQ algebra} on $S$ is a sheaf $\cA_S$ of $\C[\![\hbar]\!]$-algebras equipped with an isomorphism $\sigma\colon \cA_S/\hbar\xrightarrow{\sim} \cO_S$ of sheaves of $\C$-algebras which satisfies the following properties:
\begin{enumerate}
    \item $\cA_S$ has no $\hbar$-torsion and is $\hbar$-complete.
    \item For any $a,b\in\cA_S$ we have
    \[\{\sigma(a), \sigma(b)\} = \sigma\left(\frac{ab-ba}{\hbar}\right).\]
\end{enumerate}
If $A$ is a Poisson algebra, a \defterm{deformation quantization} of $A$ is a $\C[\![\hbar]\!]$-algebra $A_\hbar$ equipped with an isomorphism $\sigma\colon A_\hbar/\hbar\cong A$ of $\C$-algebras which satisfies conditions as before.
\end{defn}

The relationship between DQ algebras and star products is given by the following standard result.

\begin{prop}\label{prop:DQalgebrastar}
Let $S$ be a smooth Poisson variety. Consider the functor $F$ from the prestack of star product algebras to the stack of DQ algebras.
\begin{enumerate}
    \item If $S$ is affine, then $F$ is an equivalence.
    \item For any $S$ the functor $F$ realizes the target as a sheafification of the source.
\end{enumerate}
\end{prop}
\begin{proof}
Indeed, the first statement is that on a smooth affine scheme any DQ algebra is isomorphic to a star product algebra, which is explained in \cite[Remark 1.7]{BezrukavnikovKaledin}. The second statement is that any isomorphism of DQ algebras $(\cO_S[\![\hbar]\!], \cdot)\rightarrow (\cO_S[\![\hbar]\!], \cdot')$ for two star products $\cdot$ and $\cdot'$ is given by a gauge transformation, which is \cite[Proposition 2.2.3]{KashiwaraSchapira}.
\end{proof}

For a smooth affine Poisson variety $S$ there is an equivalence of categories between DQ algebras on $S$ and deformation quantizations of the algebra $\cO(S)$ of global functions. Namely, $\Gamma(S, \cA_S)$ provides a deformation quantization of $\cO(S)$. Conversely, identifying a deformation quantization of $\cO(S)$ as $(\cO(S)[\![\hbar]\!], \cdot)$ for some star product $\cdot$, we obtain a DQ algebra $\cA_S=(\cO_S[\![\hbar]\!], \cdot)$, where we note that since $\cdot$ is given by bidifferential operators, it restricts to Zariski open subsets.

We will particularly be interested in the case when $S$ is symplectic. We fix the signs in the passage from symplectic forms to Poisson structures as follows. Let $(S, \omega)$ be a smooth symplectic scheme. For a function $f\in\cO_S$ define the Hamiltonian vector field $H_f\in\T_S$ by
\[\iota_{H_f} \omega = \ddr f\]
and the Poisson bracket $\cO_S\times \cO_S\rightarrow \cO_S$ by
\[\{f, g\} = H_f(g),\]
which satisfies the Jacobi identity
\[H_{\{f, g\}} = [H_f, H_g].\]

In the symplectic case the center of a DQ algebra consists of constants.

\begin{prop}\label{prop:DQcenter}
Let $S$ be a smooth symplectic scheme and $\cA_S$ a DQ algebra on $S$. The inclusion of constants $\C_S[\![\hbar]\!]\rightarrow \rZ(\cA_S)$ is an isomorphism.
\end{prop}
\begin{proof}
The question is local on $S$, so we may assume by \cref{prop:DQalgebrastar} that $\cA_S\cong (\cO_S[\![\hbar]\!], \cdot)$ for a star product $\cdot$. An element $f = \sum_i f_i\hbar^i\in\cO_S[\![\hbar]\!]$ is in the center if, and only if, for all $g\in\cO_S$ we have $0 = [f, g]$. We will now prove by induction that $f_i\in \C_S$ for all $i$. Assuming this is true for $i\leq n$ for some $n\geq -1$, consider
\[\tilde{f} = \frac{f - \sum_{i=0}^n f_i\hbar^i}{\hbar^{n+1}}.\]
Then
\[[\tilde{f}, g] = \hbar \{f_{n+1}, g\} + \hbar^2(\dots).\]
Therefore, $f_{n+1}$ lies in the Poisson center of $\cO_S$ and is therefore constant.
\end{proof}

%Any DQ algebra $\cA_S$ satisfies conditions \cite[(1.2.2) and (1.2.3)]{KashiwaraSchapira}. This will allow us to use the theory of cohomologically complete $\cA_S$-modules from \cite[Chapter 1]{KashiwaraSchapira}.

\subsection{DQ modules}

Let $S$ be a smooth Poisson variety equipped with a DQ algebra $\cA_S$. We have the notion of a coherent $\cA_S$-module as in \cite[Section 1]{KashiwaraSchapira}. Let $\bD(\cA_S)$ be the derived category of left $\cA_S$-modules and $\bD^b_{\coh}(\cA_S)\subset \bD(\cA_S)$ the bounded derived category with coherent cohomology sheaves.

\begin{defn}
Let $S$ be a smooth Poisson variety equipped with a DQ algebra $\cA_S$. A \defterm{DQ module} is a left $\cA_S$-module $\cM$ which satisfies the following properties:
\begin{enumerate}
    \item $\cM$ has no $\hbar$-torsion.
    \item $\cM$ is locally finitely generated as an $\cA_S$-module.
    \item $\cM/\hbar$ is a coherent $\cO_S$-module.
\end{enumerate}
Let $L\subset S$ be a smooth subvariety. A DQ module $\cM$ is \defterm{simple along $L$} if $\cM/\hbar$ is an invertible $\cO_L$-module.
\end{defn}

\begin{remark}
As is well-known, if there is a DQ module $\cM$ simple along $L\subset S$, then $L$ is coisotropic.
\end{remark}

By \cite[Theorem 1.3.6 (ii)]{KashiwaraSchapira} any DQ module $\cM$ is coherent as an $\cA_S$-module. We can localize DQ modules as follows.

\begin{prop}\label{prop:affineDQ}
Let $S$ be a smooth affine Poisson variety equipped with a DQ algebra $\cA_S$. Then the functor $\cM\mapsto \Gamma(S, \cM)$ establishes an equivalence between the category of DQ modules and finitely generated $\Gamma(S, \cA_S)$-modules which have no $\hbar$-torsion.
\end{prop}
\begin{proof}
Consider the functor $\Gamma(S, -)$ from the category of coherent $\cA_S$-modules to the category of finitely generated $\Gamma(S, \cA_S)$-modules. It has a left adjoint $L$ given by sending an $\Gamma(S, \cA_S)$-module $M$ to the sheafification $L(M)$ of $\cA_S\otimes_{\Gamma(S, \cA_S)} M$. So, we have to establish the following three facts:
\begin{enumerate}
    \item The sheafification of $\cA_S\otimes_{\Gamma(S, \cA_S)} M$ has no $\hbar$-torsion if $M$ has no $\hbar$-torsion.
    \item For any DQ module $\cM$ the natural morphism of presheaves
    \[\cA_S\otimes_{\Gamma(S, \cA_S)} \Gamma(S, \cM)\longrightarrow \cM\]
    induces an isomorphism after sheafification.
    \item For any finitely generated $\Gamma(S, \cA_S)$-module $M$ which has no $\hbar$-torsion the natural morphism
    \[M\longrightarrow \Gamma(S, L(M))\]
    is an isomorphism.
\end{enumerate}

Since $\cO_S$ is flat over $\Gamma(S, \cO_S)$, we get that $\cA_S$ is flat over $\Gamma(S, \cA_S)$ using \cite[Theorem 1.6.6]{KashiwaraSchapira}. This proves the first point.

We get that if $\cM$ is a DQ module, so is the sheafification of $\cA_S\otimes_{\Gamma(S, \cA_S)} \Gamma(S, \cM)$. The natural morphism
\[\Gamma(S, \cM)/\hbar\longrightarrow \Gamma(S, \cM/\hbar)\]
is an isomorphism: indeed, $\Gamma(S, -)$ is right exact on coherent $\cA_S$-modules by \cite[Lemma 1.2.5(v)]{KashiwaraSchapira}. Therefore, using \cite[Proposition 1.4.5]{KashiwaraSchapira} (a version of Nakayama's lemma) we have to show that
\[\cO_S\otimes_{\Gamma(S, \cO_S)} \Gamma(S, \cM/\hbar)\longrightarrow \cM/\hbar\]
is an isomorphism after sheafification, but this follows since $\cM/\hbar$ is a coherent $\cO_S$-module. This proves the second point.

The last point follows from the same Nakayama argument using that mod $\hbar$ we obtain the usual equivalence between coherent $\cO_S$-modules and finitely generated $\Gamma(S, \cO_S)$-modules.
\end{proof}

We will use the following observation about DQ modules simple along points, which is inspired by \cite{Willwacher}.

\begin{prop}\label{prop:uniquepointquantization}
Let $\cA_S$ be a DQ algebra on a smooth Poisson variety $(S, \pi)$. Let $s\in S$ be a point with $\pi|_s = 0$ and $\fg_s = \T^*_{S, s}$ the Lie algebra equipped with the Poisson bracket. Suppose $\fg_s$ is perfect, i.e. $\fg_s = [\fg_s, \fg_s]$. Then a deformation quantization of $\{s\}\subset S$ is unique, i.e. for any two DQ modules $\cM_1$, $\cM_2$ simple along $s$ there is an isomorphism $\cM_1\cong \cM_2$ unique up to scale.
\end{prop}
\begin{proof}
Since the question reduces to a Zariski open neighborhood of $s$, we may assume that $S$ is affine. Let $A = \Gamma(S, \cA_S)$ and $M_i = \Gamma(S, \cM_i)$. Then $M_i$ is an invertible $\C[\![\hbar]\!]$-module. Choosing a generator $m_i\in M_i$ define the homomorphism $\epsilon_i\colon A\rightarrow \C[\![\hbar]\!]$ by
\[am_i = \epsilon_i(a)m_i.\]
We may identify $A\cong (\cO(S)[\![\hbar]\!], \cdot)$ for a star product $\cdot$. Let $\epsilon^{(0)}\colon \cO(S)\rightarrow \C$ be the evaluation at $s$. For $a\in\cO(S)$ we have
\[\epsilon_i(a) = \sum_{n=0}^\infty \epsilon^{(n)}_i(a) \hbar^n,\]
where $\epsilon^{(0)}_i = \epsilon^{(0)}$. Suppose that $\epsilon_1 - \epsilon_2 = \hbar^d \nu + \hbar^{d+1}(\dots)$ for some $d\geq 1$. Using that $\epsilon_i$ is a homomorphism, we get that
\[\nu(ab) = \nu(a) \epsilon^{(0)}(b) + \epsilon^{(0)}(a) \nu(b).\]
In particular, $\nu\colon \fg_s\rightarrow \C$. Since $\epsilon_i$ is a homomorphism, we also have $\epsilon_i(a\cdot b - b\cdot a) = 0$. Thus,
\[\nu(\{a, b\}) = 0.\]
Thus, $\nu\colon \fg_s\rightarrow \C$ vanishes on $[\fg_s, \fg_s]$. Since $\fg_s$ is perfect, it implies that $\nu = 0$. Thus, $\epsilon_1 = \epsilon_2$. There is then a unique isomorphism $\cM_1\cong \cM_2$ which sends $m_1$ to $m_2$.
\end{proof}

Similarly to \cref{prop:DQcenter}, endomorphisms of a DQ module simple along a Lagrangian are given by constants.

\begin{prop}\label{prop:EndsimpleLagrangian}
Let $\cA_S$ be a DQ algebra on a smooth Poisson variety $S$. Let $\cM$ be a DQ module simple along a smooth Lagrangian subvariety $L\subset S$. Then the morphism
\[\C_L[\![\hbar]\!]\longrightarrow \End_{\cA_S}(\cM)\]
is an isomorphism.
\end{prop}
\begin{proof}
The claim is local, so we may assume that $\cA_S\cong (\cO_S[\![\hbar]\!], \cdot)$ for a star product $\cdot$. Fixing a local generator of $\cM$ we may further assume that there is an ideal sheaf $\cJ\subset \cO_S[\![\hbar]\!]$ such that $\cM=\cO_S[\![\hbar]\!]/\cJ$. Let $\cJ_L\subset \cO_S$ be the ideal sheaf of $L$. We have a surjective map
\[\cJ\longrightarrow \cJ_L\]
given by reduction modulo $\hbar$. Then $\End_{\cA_S}(\cM)$ is identified with $m = \sum_i m_i \hbar^i\in\cO_S[\![\hbar]\!]/\cJ$ such that $xm = 0$ for every $x\in\cJ$. We will now prove by induction that $m_i\in \C_L$ for all $i$. Assuming it is true for $i\leq n$ for some $n\geq -1$, consider
\[\tilde{m} = \frac{m - \sum_{i=0}^n m_i \hbar^i}{\hbar^{n+1}}.\]
Then
\[x \tilde{m} = \hbar \{x_0, m_{n+1}\} + \hbar^2(\dots),\]
where $x_0$ is the reduction of $x$ modulo $\hbar$. Since $L$ is Lagrangian, $\{x_0, m_{n+1}\} = 0$ for every $x_0\in \cJ_L$ implies that $m_{n+1}\in \C_L$.
\end{proof}

\subsection{Self-duality}

Let $S$ be a smooth variety. Let $\bD(\cO_S)$ be the derived category of $\cO_S$-modules and $\bDb_{\coh}(\cO_S)\subset \bD(\cO_S)$ the bounded derived category with coherent cohomology sheaves. For $\cF,\cG\in\bD(\cO_S)$ and an integer $m\in\Z$ we have a natural isomorphism
\[\alpha_m\colon \RcHom_{\cO_S}(\cF[m], \cG)\cong \RcHom_{\cO_S}(\cF, \cG)[-m]\]
defined in \cite[Equation (1.3.8)]{Conrad}. Since $S$ is smooth, the structure sheaf $\cO_S\in\bD(\cO_S)$ is a dualizing complex in the sense of \cite[Chapter V.2]{HartshorneRD}. In particular, we have a duality functor
\[\bbD_{\cO_S}\colon \bD(\cO_S)^{\op}\longrightarrow \bD(\cO_S)\]
given by
\[\bbD_{\cO_S}(\cM) = \RcHom_{\cO_S}(\cM, \cO_S)\]
such that the natural morphism
\begin{equation}\label{eq:Odualitysquared}
\cM\longrightarrow \bbD_{\cO_S}(\bbD_{\cO_S}(\cM))
\end{equation}
is an equivalence for $\cM\in\bDb_{\coh}(\cO_S)$ and the duality functor restricts to an equivalence
\[\bbD_{\cO_S}\colon \bDb_{\coh}(\cO_S)^{\op}\longrightarrow \bDb_{\coh}(\cO_S).\]

We will use the following fact from the theory of Grothendieck duality.

\begin{prop}\label{prop:grothendieckduality}
Let $S$ be a smooth variety and $i\colon L\hookrightarrow S$ a smooth closed subvariety equipped with a line bundle $\cL$. Then there is a canonical isomorphism
\[f_\cL\colon \bbD_{\cO_S}(i_* \cL)\xrightarrow{\sim} i_*(\cL^{-1}\otimes K_{L/S})[\dim L - \dim S],\]
where $K_{L/S}=K_L\otimes K_S^{-1}|_L$ is the relative canonical bundle of $L\rightarrow S$. Moreover, the composite
\begin{align*}
i_*\cL &\xrightarrow{\eqref{eq:Odualitysquared}} \bbD_{\cO_S}(\bbD_{\cO_S}(i_*\cL)) \\
&\xleftarrow{\bbD_{\cO_S}(f_{\cL})} \bbD_{\cO_S}(i_*(\cL^{-1}\otimes K_{L/S})[\dim L - \dim S]) \\
&\xrightarrow{\alpha_{\dim L - \dim S}} \bbD_{\cO_S}(i_*(\cL^{-1}\otimes K_{L/S}))[\dim S-\dim L] \\
&\xrightarrow{f_{\cL^{-1}\otimes K_{L/S}}} i_*\cL
\end{align*}
is given by multiplication by $(-1)^{d(d+1)/2}$ for $d=\dim S - \dim L$.
\end{prop}
\begin{proof}
Since $i$ is proper and lci, the functor $i_*\colon \bDb_{\coh}(\cO_L)\rightarrow \bDb_{\coh}(\cO_S)$ admits a right adjoint $i^!$. Then the isomorphism $f_\cL$ is constructed using the isomorphism
\[\eta_i\colon i^!\cO_S\xrightarrow{\sim} K_{L/S}[\dim L-\dim S],\]
which is the fundamental local isomorphism from \cite[Chapter III, Proposition 7.2]{HartshorneRD}. The claim about the square of $f_\cL$ is Zariski local, so we may assume that $\cL$ is trivial and $L\subset S$ is of pure codimension $d$. Then we have to show that the diagram
\[
\xymatrix{
\RcHom_{\cO_L}(K_{L/S}[-d], i^! \cO_S) \ar^-{\eta_i}[r] \ar^{\eta_i}[d] & \RcHom_{\cO_L}(K_{L/S}[-d], K_{L/S}[-d]) \ar^{\alpha_{-d}}[d] \\
\RcHom_{\cO_L}(i^!\cO_S, i^! \cO_S) & \cO_L \ar_{\eqref{eq:Odualitysquared}}[l]
}
\]
commutes up to the sign $(-1)^{d(d+1)/2}$. But the morphism
\[\RcHom_{\cO_L}(K_{L/S}[-d], K_{L/S}[-d])\xrightarrow{\alpha_{-d}} \RcHom_{\cO_L}(K_{L/S}, K_{L/S}[-d])[d]\cong \RcHom_{\cO_L}(K_{L/S}, K_{L/S})\]
sends $\id_{K_{L/S}[-d]}$ to $(-1)^{d(d+1)/2} \id_{K_{L/S}}$ which proves the claim.
\end{proof}

We will now describe the duality functor for DQ algebras. As a DQ algebra is not commutative, we need an extra structure to define the duality functor.

\begin{defn}
Let $S$ be a smooth Poisson variety. An \defterm{antiinvolutive DQ algebra on $S$} is a DQ algebra $\cA_S$ equipped with an isomorphism $\ast\colon \cA_S\rightarrow \cA_S^{\op}$ of sheaves of $\C$-algebras such that $\ast^2=\id$, $\hbar^\ast = -\hbar$ and $\sigma(a^*)=\sigma(a)$.
\end{defn}

For an antiinvolutive DQ algebra $\cA_S$ consider the duality functor
\[\bbD\colon \bD(\cA_S)^{\op}\longrightarrow \bD(\cA_S)\]
given by
\[\bbD(\cM) = \RcHom_{\cA_S}(\cM, \cA_S),\]
where we use the antiinvolution $\ast$ to regard it as a complex of left $\cA_S$-modules. We have the following properties of the duality functor:
\begin{enumerate}
    \item $\bbD$ restricts to an equivalence
    \[\bbD\colon\bDb_{\coh}(\cA_S)^{\op}\longrightarrow \bDb_{\coh}(\cA_S)\]
    on the bounded derived categories with coherent cohomology sheaves, such that the natural morphism
    \begin{equation}\label{eq:DQdualitysquared}
    \cM\longrightarrow \bbD(\bbD(\cM))
    \end{equation}
    is an isomorphism for any $\cM\in\bDb_{\coh}(\cA_S)$.
    \item For two $\cA_S$-modules $\cM_1,\cM_2$ with $\cM_1$ coherent we have
    \[\cM_1\otimes^\bL_{\cA_S} \cM_2\cong \RcHom_{\cA_S}(\bbD(\cM_1), \cM_2).\]
\end{enumerate}

The following statement is \cite[Proposition 2.3.11]{KashiwaraSchapira}.

\begin{prop}\label{prop:simpledualsimple}
Let $S$ be a smooth Poisson variety, $\cA_S$ a DQ algebra on $S$, $L\subset S$ a smooth subvariety of codimension $d$ and $\cM$ a DQ module simple along $L$. Then $\bbD(\cM)$ has cohomology concentrated in degree $d$; moreover, its $d$-th cohomology sheaf is a DQ module simple along $L$.
\end{prop}

The above statement allows us to define the notion of self-duality for DQ modules.

\begin{defn}\label{def:sdDQmodule}
Let $\cA_S$ be an antiinvolutive DQ algebra on a smooth Poisson variety $S$, $L\subset S$ a smooth subvariety of codimension $d$ and $\cM$ a DQ module simple along $L$. It is \defterm{self-dual} if it is equipped with an isomorphism
\[f\colon \bbD(\cM)\xrightarrow{\sim} \cM[-d]\]
such that the composite
\begin{equation}\label{eq:DQDsquarecomposite}
\cM\xrightarrow{\eqref{eq:DQdualitysquared}}\bbD(\bbD(\cM))\xleftarrow{\bbD(f)} \bbD(\cM[-d])\xrightarrow{\alpha_{-d}} \bbD(\cM)[d]\xrightarrow{f} \cM
\end{equation}
is equal to multiplication by $(-1)^{d(d+1)/2}$.
\end{defn}

\begin{remark}\label{rmk:DQDsquarecompositeclassical}
By \cref{prop:grothendieckduality}, for any choice of $f\colon \bbD(\cM)\rightarrow \cM[-d]$ the composite \eqref{eq:DQDsquarecomposite} reduced modulo $\hbar$ is equal to multiplication by $(-1)^{d(d+1)/2}$.
\end{remark}

We have the following classical shadow of the self-duality structure.

\begin{prop}\label{prop:simpleDQmodulesdstructure}
Let $\cA$ be an antiinvolutive DQ algebra on a smooth Poisson variety $S$ and $\cM$ a DQ module simple along a smooth subvariety $i\colon L\hookrightarrow S$ of codimension $d$ equipped with an isomorphism
\[f\colon \bbD(\cM)\xrightarrow{\sim} \cM[-d].\]
Let $\cL$ be the line bundle on $L$ such that $\cM/\hbar = i_*\cL$.
\begin{enumerate}
    \item There is a canonical isomorphism
    \begin{equation}\label{eq:simpleDQmoduleorientation1}
    \cL^{\otimes 2}\cong K_{L/S}
    \end{equation}
    depending on $f$.
    \item Suppose $L$ is Lagrangian. There is an isomorphism $f'\colon \bbD(\cM)\xrightarrow{\sim} \cM[-d]$ such that the isomorphisms \eqref{eq:simpleDQmoduleorientation1} for $f$ and $f'$ are equal and such that $f'$ satisfies the assumption of \cref{def:sdDQmodule}.
\end{enumerate}
\end{prop}
\begin{proof}
By \cite[Proposition 2.3.8]{KashiwaraSchapira}, $\bbD_{\cA_S}(\cM)/\hbar$ is isomorphic to $\bbD_{\cO_S}(\cM/\hbar)$. Thus, we obtain an isomorphism
\[i_*(\cL^{-1}\otimes K_{L/S})[-d]\xleftarrow{f_\cL} \bbD_{\cO_S}(i_*\cL)\xrightarrow{f} i_*\cL[-d]\]
which is the same as an isomorphism $\cL^{\otimes 2}\cong K_{L/S}$.

By \cref{prop:EndsimpleLagrangian} the composite \eqref{eq:DQDsquarecomposite} for $f$ is equal to multiplication by an invertible locally constant function $g$ on $L$ valued in $\C[\![\hbar]\!]$. Then
\[g(\hbar)g(-\hbar) = 1\]
and, as explained in \cref{rmk:DQDsquarecompositeclassical},
\[g(0) = (-1)^{d(d+1)/2}.\]
Let
\[f' = a f\]
for some invertible locally constant function $a$ on $L$ valued in $\C[\![\hbar]\!]$ with $a(0) = 1$. Then the composite \eqref{eq:DQDsquarecomposite} for $f'$ is equal to multiplication by $g(\hbar) a(\hbar) a(-\hbar)^{-1}$. Expanding $\log(a(\hbar))$ as a power series in $\hbar$ it is then immediate to find $a$ such that
\[g(\hbar) a(\hbar) a(-\hbar)^{-1} = (-1)^{d(d+1)/2}.\]
\end{proof}

Throughout the paper by a smooth Lagrangian subvariety $L\subset S$ of a smooth Poisson variety $(S, \pi)$ we mean a half-dimensional coisotropic subvariety such that $\pi$ is nondegenerate in a neighborhood of $L$. In particular, $K_S|_L$ is canonically trivial using the symplectic volume form, so from \eqref{eq:simpleDQmoduleorientation1} we obtain an isomorphism
\begin{equation}\label{eq:simpleDQmoduleorientation2}
\cL^{\otimes 2}\cong K_L.
\end{equation}

We also have the following classification theorem for self-dual DQ modules simple along a Lagrangian.

\begin{prop}\label{prop:simpleselfdualDQmoduleclassification}
Let $\cA$ be an antiinvolutive DQ algebra on a smooth Poisson variety $S$ and $L\subset S$ a smooth Lagrangian subvariety. If the set of isomorphism classes of self-dual DQ modules simple along $L$ is nonempty, then it carries a free and transitive action of the group of Hermitian $(\cO_L[\![\hbar]\!])^\times$-torsors equipped with a flat connection, where the involution is given by $\hbar^\ast = -\hbar$.
\end{prop}
\begin{proof}
In \cite[Theorem 1.1.4]{BGKP} it is shown that if the set of isomorphism classes of DQ modules simple along $L$ is nonempty, then it carries a free and transitive action of the group of $(\cO_L[\![\hbar]\!])^\times$-torsors equipped with a flat connection.

Therefore, if $\cM_1$ and $\cM_2$ are two self-dual DQ modules simple along $L$, there is a flat $(\cO_L[\![\hbar]\!])^\times$-torsor $\cL$ such that $\cM_2 \cong \cL\otimes \cM_1$. We have $\bbD(\cL\otimes \cM_1)\cong (\overline{\cL})^{-1}\otimes \bbD(\cM_1)$, where $\overline{\cL}$ denotes the conjugate torsor. Thus, the self-duality structures on $\cM_1$ and $\cM_2$ induce a Hermitian structure on $\cL$.
\end{proof}

\subsection{Derivations}

Let $\cA_S$ be a DQ algebra on a symplectic scheme $S$ and $\Der^0_\C(\cA_S)$ the sheaf of $\C$-linear derivations which preserve $\hbar \C_S[\![\hbar]\!]\subset \cA_S$. Consider the morphisms
\begin{equation}\label{eq:Dersequence}
\cA_S\longrightarrow \Der^0_\C(\cA_S)\longrightarrow \C_S[\![\hbar]\!] \hbar\partial_\hbar,
\end{equation}
where the first morphism sends $P\in\cA_S$ to the derivation $1/\hbar [P, -]$ and the second morphism restricts a derivation to the center. Clearly, the composite of the above maps is zero.

\begin{defn}
Let $\cA_S$ be a DQ algebra on a symplectic scheme $S$.
\begin{itemize}
    \item The \defterm{groupoid $\Conn(\cA_S)$ of $\hbar$-connections} is the full subgroupoid of $|\R\Gamma(S, \cA_S\rightarrow \Der^0_\C(\cA_S))[1]|$ consisting of elements whose image in $\Gamma(S, \C_S[\![\hbar]\!]\hbar\partial_\hbar)$ is given by $\hbar\partial_\hbar$.
    \item The \defterm{groupoid $\sDer_{\C[\![\hbar]\!]}(\cA_S)$ of derivations} is
    \[\sDer_{\C[\![\hbar]\!]}(\cA_S) = |\R\Gamma(S, \cA_S\rightarrow \Der_{\C[\![\hbar]\!]}(\cA_S))[1]|.\]
\end{itemize}
\end{defn}

\begin{remark}
$\hbar$-connections on DQ algebras appear under the name $\hbar$-Euler derivations in \cite{GuttRawnsleyEquivalence}. Closely related structures are called dilation equivariance structures in \cite{BresslerRojas}.
\end{remark}

The above definitions extend to DQ modules as follows. Let $(\cA_S, \cM)$ be a pair consisting of a DQ algebra and a DQ module on $S$. We denote by $\Der^0_\C(\cA_S, \cM)$ the sheaf of $\C$-vector spaces on $L$ of pairs $(D_\cA, D_\cM)$ consisting of a derivation $D_\cA\in\Der^0_\C(\cA_S)$ and a $\C$-linear endomorphism $D_\cM\colon \cM\rightarrow \cM$ such that $D_\cM(am) = D_\cA(a)m + a D_\cM(m)$ for every $a\in\cA_S$ and $m\in\cM$. If $\cM$ is simple along $L\subset S$, let $\cJ_L\subset \cA_S|_L$ be the kernel of the composite
\[\cA_S|_L\rightarrow \cA_S|_L/\hbar\cong \cO_S|_L\rightarrow \cO_L.\]
Then we have a natural morphism
\[\cJ_L\longrightarrow \Der^0_\C(\cA_S, \cM)\]
given by sending $P\in\cJ_L$ to the pair $(1/\hbar [P, -], 1/\hbar P\cdot(-))$.

\begin{defn}
Let $\cA_S$ be a DQ algebra on $S$ and $\cM$ a DQ module simple along $L\subset S$. The \defterm{groupoid $\Conn(\cA_S, \cM)$ of $\hbar$-connections on $(\cA_S, \cM)$} is the fiber product
\[
\xymatrix{
\Conn(\cA_S, \cM) \ar[r] \ar[d] & |\R\Gamma(L, \cJ_L\rightarrow \Der^0_\C(\cA_S, \cM))[1]| \ar[d] \\
\Conn(\cA_S) \ar[r] & |\R\Gamma(L, \cA_S|_L\rightarrow \Der^0_\C(\cA_S|_L))[1]|.
}
\]
\end{defn}

The classical limits of $\hbar$-connections have the following interpretation. Observe that vector fields on $S$ naturally form a groupoid $|\R\Gamma(S, \cO_S\rightarrow \T_S)[1]|$, where the morphism $\cO_S\rightarrow \T_S$ is given by the Hamiltonian vector field.

\begin{prop}\label{prop:connectionmodhbar}
Let $\cA_S$ be a DQ algebra.
\begin{enumerate}
    \item Reducing derivations modulo $\hbar$ defines a functor
    \[\Conn(\cA_S)\longrightarrow |\R\Gamma(S, \cO_S\rightarrow \T_S)[1]|\]
    and the corresponding vector fields $v\in\T_S$ are conformal, i.e. $\cLie_v\omega=\omega$.
    \item Let $\cM$ be a DQ module simple along $L\subset S$. Reducing derivations modulo $\hbar$ defines a functor
    \[\Conn(\cA_S, \cM)\longrightarrow |\R\Gamma(L, \cI_L\rightarrow \T_S|_L)[1]|,\]
    where $\cI_L$ is the ideal sheaf of $L$ and the image consists of conformal vector fields which are tangent to $L$.
\end{enumerate}
\end{prop}
\begin{proof}$ $
\begin{enumerate}
    \item We obtain a diagram
    \[
    \xymatrix{
    \cA_S \ar[r] \ar[d] & \Der^0_\C(\cA_S) \ar[r] \ar[d] & \C[\![\hbar]\!]\hbar\partial_\hbar \ar[d] \\
    \cO_S \ar[r] & \T_S \ar[r] & \Omega^{2, \cl}_S
    }
    \]
    where $\T_S\rightarrow \Omega^{2, \cl}_S$ is given by $v\mapsto \cL_v \omega$, $\C[\![\hbar]\!]\hbar\partial_\hbar\rightarrow \Omega^{2, \cl}_S$ is given by $f(\hbar)\hbar\partial_\hbar\mapsto f(0)\omega$ and the other vertical maps are obtained by reduction modulo $\hbar$. The square on the left obviously commutes; let us now show that the square on the right commutes as well. For $D_\cA\in\Der^0_\C(\cA_S)$ with $D(\hbar)=f(\hbar)\hbar$ we have $D(\hbar^{-1}) = -f(\hbar)\hbar^{-1}$. For $a,b\in\cA_S$ consider the ratio $[a, b]/\hbar$. We have
    \[D_\cA\left(\frac{[a, b]}{\hbar}\right) = \frac{[D_\cA(a), b]}{\hbar} + \frac{[a, D_\cA(b)]}{\hbar} - f(\hbar)\frac{[a, b]}{\hbar}.\]
    Passing to principal symbols we get
    \[D_\cA(\{\sigma_0(a), \sigma_0(b)\}) = \{D_\cA(\sigma_0(a)), \sigma_0(b)\} + \{\sigma_0(a), D_\cA(\sigma_0(b))\} - f(0)\{\sigma_0(a), \sigma_0(b)\}.\]
    In other words, the vector field $v\in\T_S$ corresponding to the derivation $D$ on $\cO_S$ satisfies $\cL_v\pi = -f(0)\pi$, where $\pi$ is the Poisson bivector. Thus, $\cL_v\omega = f(0)\omega$.
    \item Let $i\colon L\rightarrow S$ be the inclusion of the Lagrangian. Let $(D_\cA, D_\cM)\in\Der^0_\C(\cA_S, \cM)$, where $D_\cA\in\Der^0_\C(\cA_S)$. For $a\in\cA_S/\hbar$ and $m\in\cM/\hbar$ we have
    \[D_\cM(am) = D_\cA(a)m + a D_\cM(m).\]
    If $i^* a = 0$, we have $am = 0$ and $a D_\cM(m) = 0$. Thus, $i^* D_\cA(a) = 0$. In other words, $D_\cA$ preserves the ideal defining $L$, so the corresponding vector field $v$ is tangent to $L$.
\end{enumerate}
\end{proof}

\subsection{Formal completions}

For definitions relating to formal schemes we refer the reader to \cite{EGAI,TLR}. Recall that a locally Noetherian formal scheme is a formal scheme $X$ which is Zariski locally of the form $\Spf A$ for $A$ an adic Noetherian ring. All formal schemes considered in this paper are assumed to be locally Noetherian. In particular, for a formal scheme $X$ we have a reduced subscheme $X_{\red}\subset X$. For a formal scheme $X$ we denote by $\T_X$ the complete $\cO_X$-module given by the sheaf of derivations (which are automatically continuous). If $X$ is a smooth formal scheme (i.e. $X\rightarrow \pt$ is formally smooth), we denote by $\Omega^1_X$ the module of continuous K\"ahler differentials.

Let $Z\subset X$ be a closed subscheme of a formal scheme $X$ and $v$ a vector field on $X$ vanishing along $Z$. If $\cI_Z\subset \cO_X$ is the ideal sheaf of $Z$, then such a vector field $v$ induces an $\cO_Z$-linear endomorphism
\[v\colon \cI_Z/\cI_Z^2\longrightarrow \cI_Z/\cI_Z^2\]
of the conormal sheaf.

\begin{prop}\label{prop:formalautomorphisms}
Let $X$ be a formal scheme with an ideal of definition $\cI$ and denote by $X_0$ the corresponding closed subscheme. Let $v_t\in\Gamma(X, \T_X)[\![t]\!]$ be a formal $t$-dependent family of vector fields on $X$ satisfying the following conditions:
\begin{enumerate}
    \item $v_t$ vanishes on $X_0$.
    \item $v_t$ acts nilpotently on the conormal sheaf of $X_0\subset X$, i.e. there is a finite decreasing filtration $F^i$ of $\cI/\cI^2$ such that $v_t\colon F^i\rightarrow F^{i+1}$.
    \item $v_t$ is convergent with respect to the adic topology on $\Gamma(X, \T_X)$.
\end{enumerate}
Then there is a unique $\bA^1$-family of automorphisms $\rho_t\colon X\rightarrow X$ which satisfies the following properties:
\begin{enumerate}
    \item $\rho_0 = \id$.
    \item For every $f\in\cO_X$ we have
    \[\frac{d\rho_t^*(f)}{dt} = \rho_t^*(v_t f).\]
\end{enumerate}
Moreover, this family satisfies the following property:
\begin{enumerate}[resume]
    \item $\rho_t$ restricts to the identity on $X_{\red}$.
\end{enumerate}
\end{prop}
\begin{proof}
Since $v_t$ vanishes on $X_0$, we have $v_t\colon \cO_X\rightarrow \cI$. Since $v_t$ is nilpotent on $\cI/\cI^2$ we obtain that
\[v_t\colon \cO_X/\cI^n\longrightarrow \cO_X/\cI^n\]
is nilpotent for any $n$. Finally, convergence of $v_t$ implies that the above endomorphism (for a fixed $n$) is polynomial in $t$. Uniqueness of $\rho_t$ is clear, so let us show existence. Consider a compatible family of automorphisms
\[\rho_t\colon \cO_X/\cI^n\longrightarrow \cO_X/\cI^n\]
satisfying the two properties of $\rho_t$. Since $v_t\colon \cO_X/\cI^n\rightarrow \cO_X/\cI^n$ is nilpotent and polynomial, the corresponding Cauchy problem for $\rho_t$ has a solution which finishes the proof.
\end{proof}

\begin{example}
Let $X = \Spf \C[x][\![y]\!]$ and $v = xy\partial_y$. Then $v$ vanishes on $X_{\red}$, but the induced endomorphism of the conormal sheaf of $X_{\red}$ is given by multiplication by $x$ and is not locally nilpotent. This vector field integrates to a flow $\rho_t\colon X\rightarrow X$ only for formal $t$: indeed, we have $\rho_t^*(y) = \exp(tx) y$.
\end{example}

The definitions and constructions described in the previous sections work verbatim with formal schemes. Moreover, DQ modules pass to formal completions:
\begin{itemize}
    \item Let $S$ be a smooth Poisson (formal) scheme and $Z\subset S$ a closed subscheme. Then $\widehat{S}_Z$, the formal completion of $S$ along $Z$, is again a smooth Poisson formal scheme. If $\cA_S$ is a DQ algebra on $S$, there is a canonical DQ algebra $\widehat{\cA}_S$ on $\widehat{S}_Z$ obtained locally restricting the star product to the formal completion. By \cite[Theorem 1.6.6]{KashiwaraSchapira} $\widehat{\cA}_S$ is a flat $\cA_S|_{\widehat{S}_Z}$-module.
    \item Let $L\subset S$ be a smooth formal (Lagrangian) subscheme and $Z\subset S$ a closed subscheme. Then $\widehat{L}_{Z\cap L}\subset \widehat{S}_Z$ is a smooth formal (Lagrangian) subscheme. If $\cA_S$ is a DQ algebra on $S$ and $\cM$ is a DQ module, there is a natural DQ module
    \[\widehat{\cM} = \widehat{\cA}_S \otimes_{\cA_S|_Z} \cM|_Z\]
    on $\widehat{S}_Z$. Moreover, if $\cM$ is simple along $L\subset S$, then $\widehat{\cM}$ is simple along $\widehat{L}_{L\cap Z}$.
\end{itemize}

The following statement shows that to understand quantized Lagrangian intersections it is enough to complete along a given Lagrangian subvariety.

\begin{prop}\label{prop:quantizedintersectioncomplete}
Let $S$ be a smooth Poisson formal scheme and $L, M\subset S$ smooth closed subschemes. Let $\cA_S$ be a DQ algebra on $S$ and $\cM_L$ and $\cM_M$ DQ modules simple along $L$ and $M$ respectively. Let $\widehat{\cA}_S$, $\widehat{\cM}_L$ and $\widehat{\cM}_M$ be their completions along $L\cap M\subset S$. Then the natural morphism
\[\cM_L\otimes^{\bL}_{\cA_S} \cM_M\longrightarrow \widehat{\cM}_L\otimes^{\bL}_{\widehat{\cA}_S} \widehat{\cM}_M\]
is a quasi-isomorphism.
\end{prop}
\begin{proof}
It will be enough to prove the claim about the formal completions along $L\subset S$. Indeed, replacing the roles of $L$ and $M$ and repeating the procedure we get the claim about the formal completion along $L\cap M$. So, from now on $\widehat{\cA}_S$, $\widehat{\cM}_L$ and $\widehat{\cM}_M$ will denote the formal completions along $L\subset S$.

We will now show that the morphism $\cM_L\rightarrow \widehat{\cM}_L$ is an isomorphism. Since this is a morphism of cohomologically complete $\C[\![\hbar]\!]$-modules, using \cite[Proposition 1.4.5]{KashiwaraSchapira} it is enough to prove that $\cM_L/\hbar\rightarrow \widehat{\cM}_L/\hbar$ is an isomorphism. Denoting by $\cI$ the kernel of $\cO_S|_L\rightarrow \cO_L$, we have to prove that $\cM_L/\hbar\rightarrow \lim_n (\cM_L/\hbar) / (\cI^n \cM_L/\hbar)$ is an isomorphism. This follows from the fact that $\cI \cM_L/\hbar = 0$.

Therefore, in the composite
\[\cM_L\otimes^{\bL}_{\cA_S} \cM_M\longrightarrow \widehat{\cM}_L\otimes^{\bL}_{\cA_S} \cM_M\longrightarrow \widehat{\cM}_L\otimes^{\bL}_{\widehat{\cA}_S} \widehat{\cM}_M\]
the first morphism is a quasi-isomorphism by what we have just proven and the second morphism is a quasi-isomorphism by the definition of the completion $\widehat{\cM}_M$.
\end{proof}

We will now explain a local model of classical Lagrangian intersections.

\begin{prop} \label{prop:Lagrangiannormalform}
Let $S$ be a smooth Poisson formal scheme and $L\subset S$ a smooth Lagrangian formal subscheme.
\begin{enumerate}
    \item If $L$ is formal affine, there is a symplectomorphism $\widehat{S}_L\cong \widehat{\T}^* L$ preserving $L$.
    \item Let $M\subset S$ be another smooth Lagrangian formal subscheme with $M^{\red}=L^{\red}$. \'Etale locally on $S$ near a point of $L\cap M$ we may identify $\widehat{S}_L\cong \widehat{\T}^* L$ with $L$ the zero section and $\widehat{M}_L$ the graph $\Gamma_{\ddr f}$ for $f\in\cO(L)$ which satisfies $f|_{L^{\red}} = 0$ and $\ddr f|_{L^{\red}} = 0$.
\end{enumerate}
\end{prop}
\begin{proof}
The first statement is shown in \cite[Theorem 3.10]{GJS}. To simplify the notation, we replace $M$ and $S$ by their formal completions along $L$. Since the second statement is local, we may assume that $L$ is formal affine, so using the first statement we find a symplectomorphism $g\colon S\xrightarrow{\sim} \widehat{\T}^* L$. Consider a point $p\in L\cap M$. For a quadratic form $q$ on $\T^*_L$ let $H_q$ be the associated quadratic Hamiltonian on $\widehat{\T}^* L$. By \cref{prop:formalautomorphisms} the corresponding Hamiltonian vector field integrates to a $1$-parameter family of symplectomorphisms $\rho_t\colon \widehat{\T}^* L\rightarrow \widehat{\T}^* L$ preserving the zero section. Let $f_q=\rho_1\colon \widehat{\T}^* L\rightarrow \widehat{\T}^* L$. We then have
\[d_p f_q\colon \T^*_{L, p}\oplus \T_{L, p}\rightarrow \T^*_{L, p}\oplus \T_{L, p}\]
given by $(\phi, v)\mapsto (\phi, v + q_p(\phi))$. Let
\[V = \T_{L, p}\cap \T_{M, p}.\]
Then there is a unique quadratic form $Q$ on $V^\perp\subset \T^*_{L, p}$ such that
\[d_p g(\T_{M, p}) = \{(\phi\in V^\perp, v\in \T_{L, p})\mid v - Q(\phi)\in V\},\]
see e.g. \cite[Lemma A.2.1]{FintzenKaletha}. The composite
\[M\hookrightarrow S\xrightarrow{g} \widehat{\T}^* L\xrightarrow{f_q} \widehat{\T}^* L\longrightarrow L\]
is \'etale at $p$ if $(q_p)|_{V^\perp} + Q$ is a nondegenerate quadratic form on $V^\perp$, which can always be arranged for a generic choice of $q_p$. Thus, replacing $g$ by $f_q\circ g$ for a suitable quadratic form $q$ on $\T^*_L$ we may assume that $M\rightarrow S\cong \widehat{\T}^* L\rightarrow L$ is \'etale at $p$. So, restricting $L$ and $M$ to Zariski open subsets we may assume that $M\rightarrow S\cong \widehat{\T}^* L\rightarrow L$ is an isomorphism.

A section $L\rightarrow \widehat{\T}^* L$ of the projection is uniquely determined by a one-form $\alpha\in\Omega^1_L$ such that $\alpha|_{L^{\red}}=0\in\Omega^1_L|_{L^{\red}}$. Since $M\subset \widehat{\T}^*L$ is Lagrangian, $\alpha$ is closed. The restriction map $\rH^\bullet_{\dR}(L)\rightarrow \rH^\bullet_{\dR}(L^{\red})$ is an isomorphism. Moreover, by \cite[Proposition 5.2]{Bhatt} the natural morphism $\rH^\bullet_{\dR}(L^{\red})\rightarrow \rH^\bullet_{\dR, \mathrm{naive}}(L^{\red})$ to the naive de Rham cohomology is injective. Therefore, $[\alpha] = 0$ in $\rH^1_{\dR}(L)$. So, there is a function $f\in \cO(L)$ with $\alpha = \ddr f$. Since $\alpha|_{L^{\red}} = 0$ we get that $f|_{L^{\red}}$ is locally constant by \cite[Corollary 2.14]{JoycedCrit}. Therefore, changing $f$ by a locally constant function on $L$ we may arrange $f|_{L^{\red}} = 0$.
\end{proof}

We will now explain a quantized Lagrangian neighborhood theorem describing a completion of a DQ algebra and a DQ module along a Lagrangian. Let $L$ be a smooth affine variety equipped with a line bundle $\cL$. Let $\rD^\cL(L)$ be the $\C$-algebra of differential operators acting on the line bundle $\cL$. It admits a filtration $\rD^{\cL, \leq n}(L)$ given by the order of the differential operator. Let $\rD^\cL_\hbar(L)$ be the Rees algebra of this filtered algebra, which is a graded $\C[\hbar]$-algebra. Let $\widehat{\rD}^\cL_\hbar(L)$ be the completion of $\rD^\cL_\hbar(L)$ with respect to the grading. Explicitly, the subalgebra
\[\widehat{\rD}^\cL_\hbar(L)\subset \rD^\cL(L)[\![\hbar]\!]\]
consists of formal power series $\sum_{n=0}^\infty P_n \hbar^n$, where $P_n\in\rD^{\cL, \leq n}(L)$.

The space $\widehat{\rD}^\cL_\hbar(L)$ carries a Lie bracket given by
\[\{a, b\} = \frac{[a, b]}{\hbar},\qquad a,b\in \widehat{\rD}^\cL_\hbar(L).\]
Let $\widehat{\rD}^{\cL, \geq 2}_\hbar(L)\subset \widehat{\rD}^\cL_\hbar(L)$ be the subspace of power series $\sum_{n\geq 2} P_n\hbar^n$, which becomes a pronilpotent Lie algebra. We denote by $\exp(\widehat{\rD}^{\cL, \geq 2}_\hbar(L)/\hbar)$ the prounipotent group integrating this Lie algebra.

Now consider $\cL=K_L^{1/2}$. For a vector field $v\in\T_L$ we have the Lie derivative $\cLie_v\in\rD^{\cL, \leq 1}(L)$ whose symbol is $v$ and which satisfies
\[\cLie_{fv} = f\cLie_v + \frac{v.f}{2},\qquad f\in\cO_L,\ v\in\T_L.\]
It allows us to define an antiinvolution $\rD^\cL(L)$ given by passing to the adjoint differential operator \cite[Section 2.4]{BeilinsonBernstein}:
\begin{equation}\label{eq:Dadjoint}
f^\ast = f,\qquad P^\ast = P - 2\cLie_{\sigma(P)},\qquad f\in\cO_L,\ P\in \rD^{\cL, \leq 1}(L).
\end{equation}
It descends to an antiinvolution on $\widehat{\rD}^\cL_\hbar(L)$ where we set $\hbar^\ast = -\hbar$ which preserves the Lie bracket $\{-, -\}$ on $\widehat{\rD}^\cL_\hbar(L)$. Let $\widehat{\rD}^{\cL, \geq 2, \ast}_\hbar(L)\subset \widehat{\rD}^{\cL, \geq 2}_\hbar(L)$ be the Lie subalgebra of self-adjoint elements.

\begin{example}\label{ex:cotangentDQmodule}
The algebra $\widehat{\rD}^\cL_\hbar(L)$ defines a deformation quantization of $S=\widehat{\T}^* L$. We denote by $\widehat{\rD}^\cL_{L, \hbar}$ the corresponding DQ algebra on $S$. The grading on $\rD^\cL_\hbar(L)$ extends to a $\C$-linear derivation $D_\cA\colon \widehat{\rD}^\cL_{L, \hbar}\rightarrow \widehat{\rD}^\cL_{L, \hbar}$ which acts as $D_\cA(\hbar) = \hbar$, i.e. $D_\cA$ defines an $\hbar$-connection on $\widehat{\rD}^\cL_{L, \hbar}$. The sheaf $\cM = \cL[\![\hbar]\!]$ carries a natural $\widehat{\rD}^\cL_{L, \hbar}$-action, which makes it into a DQ module simple along the zero section $L\subset \widehat{\T}^* L$. Let $D_\cM=\hbar\partial_\hbar\colon \cL[\![\hbar]\!]\rightarrow \cL[\![\hbar]\!]$. Then the pair $(D_\cA, D_\cM)$ defines an $\hbar$-connection on $(\widehat{\rD}^\cL_{L, \hbar}, \cM)$. Given an isomorphism $\cL^{\otimes 2}\cong K_L$, $\widehat{\rD}^\cL_{L, \hbar}$ is an antiinvolutive DQ algebra and $\cL[\![\hbar]\!]$ is a self-dual DQ module.
\end{example}

The above constructions generalize from smooth schemes to smooth formal schemes in the obvious way. In the setting of smooth formal schemes we will only consider the following variant of the DQ module from \cref{ex:cotangentDQmodule}.

\begin{example}\label{ex:graphDQmodule}
Let $L$ be a smooth formal scheme with a pair of line bundles $\cL_L$ and $\cL_M$. Let $\{\alpha_n\}_{n\geq 0, n\neq 1}$ be a sequence of closed one-forms on $L$ with $\alpha_0|_{L^{\red}} = 0\in\Omega^1_L|_{L^{\red}}$ together with a flat connection $\nabla$ on $\cL_M\otimes \cL_L^{-1}$ and consider the operator
\[\nabla^\hbar = \sum_{n\geq 0,n\neq 1} \alpha_n\hbar^n + \hbar\nabla\colon \cL_M\otimes \cL_L^{-1}\longrightarrow \cL_M\otimes \cL_L^{-1}\otimes \Omega^1_L[\![\hbar]\!]\]
satisfying $\nabla^\hbar(fs) = f\nabla^\hbar(s) + \hbar \ddr f\otimes s$ for $s\in\cL_M\otimes \cL_L^{-1}$ and $f\in\cO_L$. The sheaf $\cM = \cL_M[\![\hbar]\!]$ carries the following $\widehat{\rD}^{\cL_L}_{L, \hbar}$-action: functions $f\in\cO_L$ act by multiplication and for $P\in\rD^{\cL_L, \leq 1}_L$, $s_{ML}\in\cL_M\otimes \cL_L^{-1}$ and $s_L\in\cL_L$ with
\[s_{ML}\otimes s_L\in(\cL_M\otimes \cL_L^{-1})\otimes \cL_L\cong \cL_M\]
we have
\[(\hbar P)(s_{ML}\otimes s_L) = \nabla^\hbar_{\sigma(P)}(s_{ML})\otimes s_L + \hbar s_{ML}\otimes (P s_L).\]
Then $\cM$ is a DQ module over $\widehat{\rD}^{\cL_L}_{L, \hbar}$ simple along $\Gamma_{\alpha_0}\subset \widehat{\T}^* L$. Given isomorphisms $\cL_L^{\otimes 2}\cong K_L$ and $\cL_M^{\otimes 2}\cong K_L$, there is an antiinvolution on $\widehat{\rD}^{\cL_L}_{L, \hbar}$. Using the canonical trivialization of the square of $\cL_M\otimes \cL_L^{-1}$ we obtain a canonical connection $\nabla_{\can}$. Then $\cM$ is a self-dual DQ module if $\nabla = \nabla_{\can}$ and $\alpha_{2n+1}=0$ for all $n$.
\end{example}

We have the following classification of DQ modules simple along a Lagrangian in the affine case.

\begin{prop}\label{prop:simpleDQclassification}
Let $S$ be a smooth Poisson formal scheme equipped with a DQ algebra $\cA_S$. Let $L\subset S$ be a smooth Lagrangian formal subscheme and $\cM_L$ a DQ module simple along $L$ with $\cM_L/\hbar\cong \cL_L$ for a line bundle $\cL_L$ on $L$. Suppose $L$ is formal affine. Then:
\begin{enumerate}
    \item Choose a symplectomorphism $\widehat{S}_L\cong \widehat{\T}^* L$ preserving $L$ as in \cref{prop:Lagrangiannormalform}. Then there is an isomorphism of pairs
    \[(\cA_{\widehat{S}_L}, \cM_L)\cong (\widehat{\rD}^{\cL_L}_{L, \hbar}, \cL_L[\![\hbar]\!])\]
    of a DQ algebra on $\widehat{\T}^* L$ and a DQ module simple along $L\subset \widehat{\T}^* L$ with $\cM_L/\hbar\cong \cL_L$. If $\cA_S$ is antiinvolutive and $\cM_L$ is a self-dual DQ module then this isomorphism may be chosen to be compatible with these structures.
    \item In addition, consider a function $f\in\cO(L)$ which satisfies $f|_{L^{\red}} = 0$ and $\ddr f|_{L^{\red}} = 0$ and let $M=\Gamma_{\ddr f}\subset \widehat{\T}^* L$ which we identify with $L$ via the projection. Let $\cM_M$ be a DQ module simple along $M$ with $\cM_M/\hbar\cong \cL_M$. Then there is a sequence of closed one-forms $\{\alpha_n\}_{n\geq 2}$ together with a flat connection $\nabla$ on $\cL_M\otimes \cL_L^{-1}$ such that there is an isomorphism of triples
    \[(\cA_{\widehat{S}_L}, \cM_L, \cM_M)\cong (\widehat{\rD}^{\cL_L}_{L, \hbar}, \cL_L[\![\hbar]\!], \cL_M[\![\hbar]\!])\]
    where $\widehat{\rD}^{\cL_L}_{L, \hbar}$ acts on $\cL_M[\![\hbar]\!]$ via $\nabla^\hbar = \ddr f + \hbar\nabla + \sum_{n\geq 2}\alpha_n\hbar^n$ as in \cref{ex:graphDQmodule}. If $\cA_S$ is antiinvolutive and $\cM_L, \cM_M$ are self-dual DQ modules, then we have such an isomorphism of triples with $\nabla = \nabla_{\can}$ the canonical connection on $\cL_M\otimes \cL_L^{-1}$ (see \cref{ex:graphDQmodule}) and $\alpha_{2n+1} = 0$ for all $n$.
\end{enumerate}
\end{prop}
\begin{proof}
The claim that there is an isomorphism
\[F\colon \cA_{\widehat{S}_L}\xrightarrow{\sim}\widehat{\rD}^{\cL_L}_{L, \hbar}\]
is essentially \cite[Proposition 3.11]{GJS}, which deals with the case $\cL_L = \cO_L$. Under the isomorphism $F$ we obtain two DQ modules over $\widehat{\rD}^{\cL_L}_{L, \hbar}$ simple along $L\subset \widehat{\T}^* L$: $\cM_L$ and $\cL_L[\![\hbar]\!]$. Moreover, for both DQ modules the mod $\hbar$ reduction is isomorphic to $\cL_L$. By the classification of simple DQ modules from \cite[Theorem 1.1.4(ii)]{BGKP} we see that we can find a closed one-form $\beta\in\Omega^{1, \cl}(L)[\![\hbar]\!]$ such that $\cM_L$ and $\cL_L[\![\hbar]\!]$ differ by an action of the flat line bundle $(\cO_L[\![\hbar]\!], \ddr + \beta)$. Now consider a $\C[\![\hbar]\!]$-linear automorphism $g_\beta\colon \widehat{\rD}^{\cL_L}_{L, \hbar}\rightarrow \widehat{\rD}^{\cL_L}_{L, \hbar}$ given by
\begin{equation}\label{eq:gbeta}
g_\beta(P) = P + \iota_{\sigma(P)} \beta
\end{equation}
for $P\in\rD^{\cL_L, \leq 1}_L$, where $\sigma(P)\in\T_L$ denotes its symbol. Therefore, under the isomorphism $g_\beta\circ F\colon \cA_{\widehat{S}_L}\xrightarrow{\sim}\widehat{\rD}^{\cL_L}_{L, \hbar}$ we obtain an isomorphism $\cM_L\cong \cL_L[\![\hbar]\!]$.

By \cite[Theorem 1.1.4(i)]{BGKP} the line bundle $\cL_M\otimes \cL_L^{-1}$ admits a flat connection $\tilde{\nabla}$. Therefore, under the isomorphism $g_\beta\circ F$ we have two DQ modules simple along $M\subset \widehat{\T}^* L$: $\cM_M$ and $\cL_M[\![\hbar]\!]$ with the action as in \cref{ex:graphDQmodule} defined by the operator $\tilde{\nabla}^\hbar = \ddr f + \hbar \tilde{\nabla}$. Again, from \cite[Theorem 1.1.4(ii)]{BGKP} we get that $\cM_M\cong \cL_M[\![\hbar]\!]$ with the action defined by the operator $\nabla^\hbar = \ddr f + \hbar\nabla + \sum_{n\geq 2} \alpha_n\hbar^n$ for some flat connection $\nabla$ on $\cL_M\otimes \cL_L^{-1}$ and a sequence of closed one-forms $\{\alpha_n\}_{n\geq 2}$.

Now suppose that $\cA_S$ is an antiinvolutive DQ algebra and $\cM_L$ is a self-dual DQ module, so that we obtain an isomorphism $\cL_L^{\otimes 2}\cong K_L$ from \eqref{eq:simpleDQmoduleorientation2}. Choose an isomorphism $F\colon \cA_{\widehat{S}_L}\xrightarrow{\sim}\widehat{\rD}^{\cL_L}_{L, \hbar}$ not necessarily compatible with the antiinvolutions. Then we obtain an isomorphism $g\colon \widehat{\rD}^{\cL_L}_{L, \hbar}\xrightarrow{\sim} \widehat{\rD}^{\cL_L}_{L, \hbar}$ trivial modulo $\hbar$ which satisfies
\[g(P) = F(F^{-1}(P^*)^*),\qquad g(P^*)^* = g^{-1}(P).\]
Denote by $\Aut^0_{\C[\![\hbar]\!]}(\widehat{\rD}^{\cL_L}_{L, \hbar})$ the pro-unipotent group of automorphisms reducing to the identity modulo $\hbar$. It carries a $\Z/2\Z$-action given by conjugating by the antiinvolution $\ast$ and we have $[g]\in\rH^1(\Z/2\Z, \Aut^0_{\C[\![\hbar]\!]}(\widehat{\rD}^{\cL_L}_{L, \hbar}))$. Since we are working over a characteristic zero field, this cohomology group is trivial, so we may postcompose $F$ by an automorphism of $\widehat{\rD}^{\cL_L}_{L, \hbar}$, so that the new isomorphism $F'\colon \cA_{\widehat{S}_L}\xrightarrow{\sim}\widehat{\rD}^{\cL_L}_{L, \hbar}$ is compatible with antiinvolutions. Using the classification of simple self-dual DQ modules from \cref{prop:simpleselfdualDQmoduleclassification} we may find a closed one-form $\beta\in\hbar\Omega^{1, \cl}(L)[\![\hbar^2]\!]$ such that $\cM_L$ and $\cL_L[\![\hbar]\!]$ differ by an action of the flat Hermitian line bundle $(\cO_L[\![\hbar]\!], \ddr + \beta)$. Since $\beta^* = -\beta$ and $\sigma(P^*) = -\sigma(P)$ for $P\in\cD^{\cL_L, \leq 1}_L$, the isomorphism $g_\beta\colon \widehat{\rD}^{\cL_L}_{L, \hbar}\rightarrow \widehat{\rD}^{\cL_L}_{L, \hbar}$ defined by \eqref{eq:gbeta} is compatible with antiinvolutions. We conclude that there is an isomorphism $(\widehat{\rD}^{\cL_L}_{L, \hbar}, \cL_L[\![\hbar]\!])\cong (\cA_{\widehat{S}_L}, \cM_L)$ compatible with antiinvolutions and self-duality.

Suppose in addition that $\cM_M$ is self-dual, so that we obtain an isomorphism $\cL_M^{\otimes 2}\cong K_L$ from \eqref{eq:simpleDQmoduleorientation2}. In particular, $\cL_M\otimes \cL_L^{-1}$ carries a canonical connection $\nabla_{\can}$ and the DQ module $\cL_M[\![\hbar]\!]$ with the $\widehat{\rD}^{\cL_L}_{L, \hbar}$-action defined via $\nabla^\hbar = \ddr f + \hbar \nabla_{\can}$ is self-dual. Using the classification of simple self-dual DQ modules from \cref{prop:simpleselfdualDQmoduleclassification} we may find a closed one-form $\alpha\in\hbar\Omega^{1, \cl}(L)[\![\hbar^2]\!]$ such that $\cM_M$ and $\cL_M[\![\hbar]\!]$ differ by an action of the flat Hermitian line bundle $(\cO_L[\![\hbar]\!], \ddr + \alpha)$. This finishes the proof of the stated description of the module $\cM_M$.
\end{proof}

\subsection{Periods}

Recall the notion of Harish-Chandra pairs $\langle G, \fh\rangle$, their modules and transitive torsors from \cite{BeilinsonBernstein}. For a $\langle G, \fh\rangle$-module $V$ we have its cohomology groups $\rH^\bullet(\langle G, \fh\rangle, V)$, see \cite[Chapter 1]{BorelWallach}. Explicitly, given a Levi decomposition $G = L\ltimes U$ we have
\[\rH^\bullet(\langle G, \fh\rangle, V) = \rH^\bullet(\fh, \mathfrak{l}, V)^{\pi_0(L)},\]
the relative Lie algebra cohomology, where $\mathfrak{l}$ is the Lie algebra of $L$. In particular, we have a natural morphism
\[\delta\colon \rH^1(\mathfrak{l}, V)^{\pi_0(L)}\longrightarrow \rH^2(\langle G, \fh\rangle, V).\]

For a transitive $\langle G, \fh\rangle$-torsor $P\rightarrow X$ over a smooth scheme $X$ and a $\langle G, \fh\rangle$-module $V$ we obtain a natural flat vector bundle $\Loc(P, V)$ over $X$. For example, if $\C$ is the trivial $\langle G, \fh\rangle$-module, then $\Loc(P, \C)\cong \cO_X$ with the trivial flat connection. The functor $\Loc(P, -)$ from $\langle G, \fh\rangle$-modules to flat vector bundles is exact and descends to derived categories. In particular, for a class $c\in\rH^n(\langle G, \fh\rangle, V)$ we obtain a class
\[\Loc(P, c)\in \rH^n_{\dR}(X, \Loc(P, V)).\]
It will be convenient to encode a Harish-Chandra pair in terms of a formal group scheme $G_\fh$ with
\[\Lie(G_\fh) = \fh,\qquad (G_\fh)^{\red} = G,\]
so that the data of a transitive $\langle G, \fh\rangle$-torsor $P\rightarrow X$ is the same as a Cartesian diagram
\[
\xymatrix{
X \ar[r] \ar[d] & \B G \ar[d] \\
X_{\dR} \ar[r] & \B G_\fh.
}
\]
We will simply refer to such a $P$ as a transitive $G_\fh$-torsor. See \cite[Section 3.3.3]{SGA3Exp7b} and \cite[Chapter 2.9]{BeilinsonDrinfeldChiral} for more details on this equivalence.

There is also an obvious relative version of the above constructions. Namely, for a morphism of Harish-Chandra pairs $f\colon \langle G_1, \fh_1\rangle\rightarrow \langle G_2, \fh_2\rangle$ and a morphism of smooth schemes $X_1\rightarrow X_2$ we may talk about transitive Harish-Chandra torsors: these are given by a diagram
\[
\xymatrix{
P_1 \ar[r] \ar[d] & P_2 \ar[d] \\
X_1 \ar^{g}[r] & X_2
}
\]
where $P_i$ is a transitive $\langle G_i, \fh_i\rangle$-torsor on $X_i$ and the morphism $P_1\rightarrow P_2$ is compatible with the actions. Given a $\langle G_2, \fh_2\rangle$-module $V$ we get flat vector bundles $\Loc(P_2, V)$ and $\Loc(P_1, f^* V)$ on $X_2$ and $X_1$ together with a morphism $g^*\Loc(P_2, V)\rightarrow \Loc(P_1, f^* V)$. Given a class $c\in\rH^n(\langle G_2, \fh_2\rangle, \langle G_1, \fh_1\rangle, V)$ we obtain a class
\[\Loc(P_1\rightarrow P_2, c)\in\rH^n_{\dR}(X_1\rightarrow X_2, \Loc(P_2, V)\rightarrow \Loc(P_1, f^*V))\]
in the relative de Rham cohomology group which fits into a long exact sequence
\[\dots\longrightarrow \rH^n_{\dR}(X_1\rightarrow X_2, \Loc(P_2, V)\rightarrow \Loc(P_1, f^* V))\longrightarrow \rH^n_{\dR}(X_2, \Loc(P_2, V))\xrightarrow{g^*} \rH^n_{\dR}(X_1, \Loc(P_1, f^*V))\longrightarrow \dots\]

One can phrase DQ algebras in the following way using these notions \cite{BezrukavnikovKaledin}. For a fixed integer $d$ let $D_0 = \C[\![x_1, \dots, x_d, y_1, \dots, y_d]\!]$ be the formal polydisk equipped with the standard symplectic form $\omega = \sum_i \ddr x_i\wedge \ddr y_i$. Let $\Aut^{\symp}(D_0)$ be the formal pro-algebraic group of symplectomorphisms. Then $(\Aut^{\symp}(D_0))^{\red}$ is the pro-algebraic group of symplectomorphisms preserving the origin. We have a morphism
\begin{equation}\label{eq:AutDlinear}
(\Aut^{\symp}(D_0))^{\red}\longrightarrow \Sp_{2d}    
\end{equation}
with a prounipotent kernel given by linearizing the action. Let $(S, \omega)$ be a symplectic scheme of dimension $2d$; then the bundle of symplectic coordinate systems $P_S\rightarrow S$ defines a transitive $\Aut^{\symp}(D_0)$-torsor.

Let $D$ be the formal Weyl algebra defining a deformation quantization of $D_0$. Denote by $\Aut(D)$ the formal pro-algebraic group of automorphisms of $D$, so that we have a morphism
\[\Aut(D)\longrightarrow \Aut^{\symp}(D_0)\]
with a prounipotent kernel. By \cite{BezrukavnikovKaledin} there is a natural bijection between the set of isomorphism classes of DQ algebras $\cA_S$ on $S$ and the set of isomorphism classes of lifts of the bundle of symplectic coordinate systems $P_S$ to a $\Aut(D)$-torsor $P_{\cA_S}$.

The vector space $D$ forms a Lie algebra under the bracket $[-, -]/\hbar$. This Lie algebra integrates to a formal pro-algebraic group which we denote by $\sfG$ (see \cite[Section 5.1]{BGKP} for more details). Then we have a central extension of Harish-Chandra pairs
\begin{equation}\label{eq:DQHCextension}
1\longrightarrow \C[\![\hbar]\!]\longrightarrow \sfG\longrightarrow \Aut(D)\longrightarrow 1
\end{equation}
as in \cite[Equation (5.1.1)]{BGKP}. This central extension is determined by a class
\[\per\in \rH^2(\Aut(D), \C[\![\hbar]\!]).\]
Explicitly, it has the following representative. Let $\const\colon D\rightarrow \C[\![\hbar]\!]$ be a splitting of the Lie algebra extension \eqref{eq:DQHCextension} constructed by combining the symmetrization isomorphism $D_0[\![\hbar]\!]\rightarrow D$ and the evaluation at the origin $D_0\rightarrow \C$. Let
\[\sp_{2d}\longrightarrow D\]
be the Lie algebra splitting of the surjection $\sfG\rightarrow \Aut(D)\rightarrow \Sp_{2d}$ given by the subspace of quadratic elements in $D_0\subset D$. Then for $a_1,a_2\in \Der_{\C[\![\hbar]\!]}(D)$ we have
\begin{equation}\label{eq:obsFed}
\per(a_1, a_2) = \const([\tilde{a}_1, \tilde{a}_2]/\hbar),
\end{equation}
where $\tilde{a}_1,\tilde{a}_2\in D$ are arbitrary lifts of $a_1,a_2$.

\begin{defn}
For a DQ algebra $\cA_S$ on a smooth symplectic scheme $S$, its \defterm{period} is
\[\Per(\cA_S) = \Loc(P_{\cA_S}, \per)\in \rH^2_{\dR}(S)[\![\hbar]\!].\]
\end{defn}

The above constructions have an obvious antiinvolutive analog. Namely, the formal Weyl algebra $D$ has a natural antiinvolution $\ast$. Consider the subgroup $\Aut^*(D)\subset \Aut(D)$ of automorphisms preserving the antiinvolution. The forgetful map $\Aut^*(D)\rightarrow \Aut^{\symp}(D_0)$ is again surjective with a prounipotent kernel. There is a natural bijection (see \cite[Section 2.3]{Losev}) between the set of isomorphism classes of antiinvolutive DQ algebras $\cA_S$ on $S$ and the set of isomorphism classes of lifts of the bundle of symplectic coordinate systems $P_S$ to a $\Aut^*(D)$-torsor $P_{\cA_S, *}$. In this case the central extension \eqref{eq:DQHCextension} restricts as
\begin{equation}\label{eq:selfdualDQHCextension}
1\longrightarrow \C[\![\hbar^2]\!]\longrightarrow \sfG^*\longrightarrow \Aut^*(D)\longrightarrow 1.
\end{equation}
Therefore, $\per\in\rH^2(\Aut(D), \C[\![\hbar]\!])$ restricts to a class $\per^*\in\rH^2(\Aut^*(D), \C[\![\hbar^2]\!])$.

We have the following elementary properties of periods of DQ algebras.

\begin{prop}\label{prop:periodproperties1}
Let $\cA_S$ be a DQ algebra on a smooth symplectic scheme $(S, \omega)$.
\begin{enumerate}
    \item The constant term of $\Per(\cA_S)$ is the de Rham cohomology class $[\omega]\in\rH^2_{\dR}(S)$ of the symplectic form.
    \item If $\cA_S$ is antiinvolutive, $\Per(\cA_S)$ lies in $\rH^2_{\dR}(S)[\![\hbar^2]\!]\subset \rH^2_{\dR}(S)[\![\hbar]\!]$.
\end{enumerate}
\end{prop}
\begin{proof}
The first claim is \cite[Theorem 1.8]{BezrukavnikovKaledin}. The second claim follows from the fact that the restriction of $\per\in\rH^2(\Aut(D), \C[\![\hbar]\!])$ to $\Aut^*(D)$ lies in $\rH^2(\Aut^*(D), \C[\![\hbar^2]\!])\subset \rH^2(\Aut^*(D), \C[\![\hbar]\!])$, see also the proof of \cite[Proposition 2.3.2]{Losev}.
\end{proof}

Let us now give a description of DQ modules using the formalism of Harish-Chandra pairs. Let $\cJ_0\subset D_0$ be the ideal $D_0(y_1, \dots, y_d)$, $M_0 = D_0/\cJ_0\cong \C[\![x_1, \dots, x_d]\!]$ and $\cJ\subset D$ the preimage of $\cJ_0$ under the projection $D\rightarrow D/\hbar=D_0$, which forms a Lie subalgebra. Consider the subgroup $\Aut^{\symp}(D_0)_{\cJ_0}\subset \Aut^{\symp}(D_0)$ of automorphisms preserving $\cJ_0$ and the subgroup $\Aut(D)_\cJ\subset \Aut(D)$ of automorphisms preserving $\cJ$. Then there is a linearization morphism
\begin{equation}\label{eq:AutDJlinear}
(\Aut(D)_\cJ)^{\red}\longrightarrow \GL_d    
\end{equation}
with a prounipotent kernel. The pair $(\cA_S, L)$ of a DQ algebra and a smooth Lagrangian subvariety $L\subset S$ defines a transitive $\Aut(D)_\cJ$-torsor $P_{\cA_S, L}$ lifting the $\Aut(D)$-torsor $P_{\cA_S}$.

Let $M = D/D(y_1, \dots, y_d)$ be the left $D$-module and $\Aut(D, M)$ the formal pro-algebraic group of automorphisms of $(D, M)$. We have a morphism
\begin{equation}\label{eq:AutDMlinear}
\Aut(D, M)^{\red}\longrightarrow \Gm\times \GL_d    
\end{equation}
with a prounipotent kernel, where the projection to $\GL_d$ is given by linearizing the action on $M_0$ and the projection to $\Gm$ is given by the action on $1\in M_0$. By \cite[Lemma 6.1.1]{BGKP} the choice of a DQ module $\cM$ simple along $L$ is equivalent to the choice of a lift of $P_{\cA_S, L}$ to an $\Aut(D, M)$-torsor $P_{\cA_S, \cM}$.

The $D$-module $M$ is naturally self-dual, i.e. there is an isomorphism $\Ext^d_D(M, D)\cong M$ of $D$-modules which satisfies \cref{def:sdDQmodule}. Let $\Aut^*(D, M)\subset \Aut(D, M)$ be the subgroup of automorphisms of the pair $(D, M)$ compatible with the antiinvolution on $D$ and the self-duality of $M$. The reductive quotient of $\Aut^*(D, M)^{\red}$ is the metalinear group
\[\ML_d = \{(d\in\Gm, g\in\GL_d)\mid \det(g) = d^2\}.\]
Then the choice of a self-dual DQ module $\cM$ simple along $L$ is equivalent to the choice of a lift of $P_{\cA_S, L}$ to an $\Aut^*(D, M)$-torsor.

To summarize, the formal groups fit into a diagram
\[
\xymatrix{
\Aut^*(D, M) \ar[r] \ar[d] & \Aut(D, M) \ar[d] \\
\Aut^*(D)_\cJ \ar[r] \ar[d] & \Aut(D)_\cJ \ar[r] \ar[d] & \Aut^{\symp}(D_0)_{\cJ_0} \ar[d] \\
\Aut^*(D) \ar[r] & \Aut(D) \ar[r] & \Aut^{\symp}(D_0) 
}
\]
and the torsors are as follows:
\begin{enumerate}
    \item For a symplectic scheme $S$ there is a transitive $\Aut^{\symp}(D_0)$-torsor $P_S\rightarrow S$. Given additionally a smooth Lagrangian subvariety $L\subset S$ there is a transitive $\Aut^{\symp}(D_0)_{\cJ_0}$-torsor $P_{S, L}\rightarrow L$.
    \item For a DQ algebra $\cA_S$ on $S$ there is a transitive $\Aut(D)$-torsor $P_{\cA_S}\rightarrow S$. If $\cA_S$ is antiinvolutive, it restricts to a $\Aut^*(D)$-torsor $P_{\cA_S, *}\rightarrow S$.
    \item For a DQ algebra $\cA_S$ and a smooth Lagrangian subvariety $L\subset S$ there is a transitive $\Aut(D)_\cJ$-torsor $P_{\cA_S, L}\rightarrow L$. If $\cA_S$ is antiinvolutive, it restricts to a $\Aut^*(D)_\cJ$-torsor $P_{\cA_S, L, *}\rightarrow L$.
    \item For a DQ algebra $\cA_S$ and a DQ module $\cM$ simple along a smooth Lagrangian subvariety $L\subset S$ there is a transitive $\Aut(D, M)$-torsor $P_{\cA_S, \cM}\rightarrow L$. If $\cA_S$ is antiinvolutive and $\cM$ is self-dual, it restricts to a $\Aut^*(D, M)$-torsor $P_{\cA_S, \cM, *}\rightarrow L$.
\end{enumerate}

We will now define relative versions of periods. We begin by recalling the description of the Lie algebra of $\Aut(D, M)$ given in \cite[Lemma 3.1.6]{BGKP}.

\begin{lm}\label{lm:Lagrangianderivations}
The morphism of Lie algebras $\cJ\rightarrow \Der_{\C[\![\hbar]\!]}(D, M)$ given by $a\mapsto (1/\hbar [a, -], 1/\hbar a\cdot(-))$ is an isomorphism.
\end{lm}

Consider the following functionals $t, \tr_d\colon \C\oplus \gl_d\rightarrow \C$, where $t$ is the projection on the first component and $\tr_d$ is the trace on the second component. Then
\[t, \tr_d\in\rH^1(\C\oplus \gl_d, \C)^{\Gm\times \GL_d}.\]

\begin{prop}\label{prop:periodrestriction}
We have the following:
\begin{enumerate}
    \item The restriction of $\per\in\rH^2(\Aut(D), \C[\![\hbar]\!])$ to $\rH^2(\Aut(D, M), \C[\![\hbar]\!])$ satisfies
    \[\per|_{\Aut(D, M)} = \hbar\delta(t - \tr_d/2).\]
    \item The restriction of $\per^*\in\rH^2(\Aut^*(D), \C[\![\hbar^2]\!])$ to $\rH^2(\Aut^*(D, M), \C[\![\hbar^2]\!])$ is zero.
\end{enumerate}
\end{prop}
\begin{proof}
Let $s\colon \Der_{\C[\![\hbar]\!]}(D, M)\rightarrow \cJ$ be the isomorphism from \cref{lm:Lagrangianderivations}. We have a splitting of \eqref{eq:AutDMlinear} on the level of Lie algebras given by the map
\[\C\oplus \gl_d\longrightarrow \cJ\]
which is $a, b\mapsto \hbar a + \sum_{i, j} b^{ij} x_i y_j$. The image of $\per$ under the restriction morphism
\[\rC^2(\Der_{\C[\![\hbar]\!]}(D), \sp_{2d}, \C[\![\hbar]\!])\longrightarrow \rC^2(\Der_{\C[\![\hbar]\!]}(D, M), \C\oplus \gl_d, \C[\![\hbar]\!])\]
is given by
\[a_1, a_2\in\Der_{\C[\![\hbar]\!]}(D, M)\mapsto\const([s(a_1), s(a_2)]/\hbar).\]
This class admits a non-relative nullhomotopy given by
\[a\in\Der_{\C[\![\hbar]\!]}(D, M)\mapsto \const(s(a)).\]
The cohomology group $\rH^1(\C\oplus \gl_d, \C[\![\hbar]\!])$ has rank $2$ generated by $t$ and $\tr_d$. Since
\[\const(\hbar a) = \hbar a,\qquad \const(x_i y_j) = -\frac{\hbar}{2}\delta_{ij}\]
we deduce that $\per|_{\Aut(D, M)} = \hbar\delta(t - \tr_d/2)$.

The isomorphism from \cref{lm:Lagrangianderivations} is compatible with antiinvolutions, so it restricts to an isomorphism $s^*\colon \Der^*_{\C[\![\hbar]\!]}(D, M)\rightarrow \cJ^*$, where $\cJ^*\subset \cJ$ is the subspace of self-adjoint elements. Repeating the previous proof, we get that the image of $\per^*$ under the restriction morphism
\[\rC^2(\Der^*_{\C[\![\hbar]\!]}(D), \sp_{2d}, \C[\![\hbar^2]\!])\longrightarrow \rC^2(\Der^*_{\C[\![\hbar]\!]}(D, M), \gl_d, \C[\![\hbar^2]\!])\]
admits a nullhomotopy given by
\[a\in\Der^*_{\C[\![\hbar]\!]}(D, M)\mapsto \const(s^*(a)).\]
The character $t-\tr_d/2$ of $\C\oplus\gl_d$ restricts to the trivial character on the metalinear Lie subalgebra $\gl_d\subset \C\oplus \gl_d$, so it is a relative nullhomotopy.
\end{proof}

\begin{remark}
The first claim in \cref{prop:periodrestriction} is essentially shown in \cite{BGKP}.
\end{remark}

Therefore, $\per^*\in\rH^2(\Aut^*(D), \C[\![\hbar^2]\!])$ admits a lift to a class in the relative cohomology
\[\per^{*, \rel}\in\rH^2(\Aut^*(D), \Aut^*(D, M), \C[\![\hbar^2]\!]).\]
In fact, such a lift is unique by the following claim.

\begin{lm}\label{lm:H1vanishing}
We have
\[\rH^1(\Aut(D), \C[\![\hbar]\!]) = \rH^1(\Aut(D, M), \C[\![\hbar]\!]) = \rH^1(\Aut^*(D), \C[\![\hbar]\!]) = \rH^1(\Aut^*(D, M), \C[\![\hbar]\!]) = 0.\]
\end{lm}
\begin{proof}
The proofs of the claims for the self-dual versions are identical to the claims for $\Aut(D)$ and $\Aut(D, M)$, so we will only give the proofs for $\Aut(D)$ and $\Aut(D, M)$.

Let us first show the claims on the level of (non-relative) Lie algebra cohomologies. Since the commutator map $D\rightarrow \Der_{\C[\![\hbar]\!]}(D)$ is surjective and using \cref{lm:Lagrangianderivations} the claims reduce to $\rH^1(D, \C[\![\hbar]\!]) = \rH^1(\cJ, \C[\![\hbar]\!])=0$. Using the symmetrization map we identify $D\cong \C[\![x_1, \dots, x_d, y_1, \dots, y_d, \hbar]\!]$ and $\cJ\subset D$ the two-sided ideal $(y_1, \dots, y_d, \hbar)$. For $f\in D$ we have
\[[y_1, f] / \hbar = \partial_{x_1} f.\]
Thus, $[y_1, -]/\hbar\colon D\rightarrow D$ and $[y_1, -]/\hbar\colon \cJ\rightarrow \cJ$ is surjective. Therefore, $D$ and $\cJ$ are perfect, i.e.
\[\rH^1(D, \C[\![\hbar]\!]) = \rH^1(\cJ, \C[\![\hbar]\!])=0.\]

The maps
\begin{align*}
\rH^1(\Aut(D), \C[\![\hbar]\!])&\longrightarrow \rH^1(\Der_{\C[\![\hbar]\!]}(D), \C[\![\hbar]\!])\\
\rH^1(\Aut(D, M), \C[\![\hbar]\!])&\longrightarrow \rH^1(\Der_{\C[\![\hbar]\!]}(D, M), \C[\![\hbar]\!])
\end{align*}
are injective, which finishes the proof.
\end{proof}

Suppose $\cA_S$ is an antiinvolutive DQ algebra on $S$ and $\cM$ a self-dual DQ module simple along a smooth Lagrangian subvariety $L\subset S$. Consider the diagram of Harish--Chandra torsors
\[
\xymatrix{
P_{\cA_S, \cM, *} \ar[r] \ar[d] & P_{\cA_S, *} \ar[d] \\
L \ar[r] & S.
}
\]

Localizing the relative class $\per^{*, \rel}$ we obtain a relative version of the period.

\begin{defn}
Let $\cA_S$ be an antiinvolutive DQ algebra on a smooth symplectic scheme $S$ and $\cM$ a self-dual DQ module simple along a smooth Lagrangian subvariety $L\subset S$. Their \defterm{period} is
\[\Per(\cA_S, \cM) = \Loc(P_{\cA_S, \cM, *}\rightarrow P_{\cA_S, *}, \per^{*, \rel})\in\rH^2_{\dR}(S, L)[\![\hbar^2]\!].\]
\end{defn}

\begin{remark}
By construction, the image of $\Per(\cA_S, \cM)\in\rH^2_{\dR}(S, L)[\![\hbar^2]\!]$ in $\rH^2_{\dR}(S)[\![\hbar^2]\!]$ coincides with $\Per(\cA_S)$.    
\end{remark}

\begin{lm}\label{lm:periodshift}
Let $\cA_S$ be an antiinvolutive DQ algebra on a smooth symplectic scheme $S$ and $\cM_L$ a self-dual DQ module simple along a smooth Lagrangian subvariety $L\subset S$. Let $\delta\colon \rH^1_{\dR}(L)[\![\hbar]\!]\rightarrow \rH^2_{\dR}(S, L)[\![\hbar]\!]$ be the connecting homomorphism in the natural long exact sequence. For a closed one-form $\alpha\in\hbar\Omega^{1, \cl}(L)[\![\hbar^2]\!]$ and the corresponding Hermitian flat line bundle $\cL_\alpha = (\cO_L[\![\hbar]\!], \ddr + \alpha)$ we have
\[\Per(\cA_S, \cL_\alpha\otimes \cM_L) = \hbar\delta([\alpha]) + \Per(\cA_S, \cM_L).\]
\end{lm}
\begin{proof}
We will first prove the claim on the level of Harish-Chandra pairs. Consider the unipotent group
\[U = \exp(\hbar \C[\![\hbar^2]\!]).\]
We embed $U\subset \Aut^*(D, M)$ as a central subgroup corresponding to the pair of the identity automorphism of $D$ and a multiplication of $M$ by the corresponding element.

Using the notation from \cref{prop:periodrestriction}, the class $\per^{*, \rel}\in\rH^2(\Aut^*(D), \Aut^*(D, M), \C[\![\hbar^2]\!])$ is represented by the pair $(\per^*, -h)$, where
\[\per^*(a_1, a_2) = \const([s^*(a_1), s^*(a_2)]/\hbar)\]
and $h$ is the nullhomotopy given by
\[h(a) = \const(s^*(a)).\]

The multiplication map $U\times \Aut^*(D, M)\rightarrow \Aut^*(D, M)$ gives rise to the restriction morphism
\begin{equation}\label{eq:Urestriction}
\rH^2(\Aut^*(D), \Aut^*(D, M), \C[\![\hbar^2]\!])\longrightarrow \rH^2(\Aut^*(D), U\times\Aut^*(D, M), \C[\![\hbar^2]\!]).
\end{equation}
Using that the composite $U\rightarrow \Aut^*(D, M)\rightarrow \Aut^*(D)$ is trivial, we identify
\[\rH^2(\Aut^*(D), U\times\Aut^*(D, M), \C[\![\hbar^2]\!])\cong \rH^1(U, \C[\![\hbar^2]\!])\oplus \rH^2(\Aut^*(D), \Aut^*(D, M), \C[\![\hbar^2]\!]).\]
Let $c_1\in\rH^1(U, \C[\![\hbar^2]\!])$ be the character given by the obvious embedding $\Lie(U)\hookrightarrow \C[\![\hbar]\!]$ multiplied by $\hbar$. Then under the map \eqref{eq:Urestriction} we have
\begin{equation}\label{eq:obsUrestriction}
\per^{*, \rel}\mapsto -c_1 + \per^{*, \rel}.
\end{equation}

As described in \cite[Section 6.2]{BGKP}, the transitive $\Aut^*(D, M)$-torsors $P_{\cA_S, \cM_L, *}$ and $P_{\cA_S, \cL_\alpha\otimes \cM_L, *}$ are related as follows. Let $P_{\coord}$ be the transitive $\Aut(M_0)$-torsor of formal coordinate systems on $L$ and $P_{\coord, \cL_\alpha}$ the transitive $\Aut(M_0)\times U$-torsor parametrizing formal coordinate systems together with a trivialization of $\cL_\alpha$ as a Hermitian flat line bundle with the trivial reduction mod $\hbar$. Then
\[P_{\cA_S, \cL_\alpha\otimes \cM_L, *} \cong (P_{\cA_S, \cM_L, *}\times_{P_{\coord}} P_{\coord, \cL_\alpha})/U.\]
Thus, using \eqref{eq:obsUrestriction} we get
\[\Loc(P_{\cA_S, \cL_\alpha\otimes \cM_L, *}, \per^{*, \rel}) = -\delta\Loc(P_{\coord, \cL_\alpha}, c_1) + \Loc(P_{\cA_S, \cM_L, *}, \per^{*, \rel}).\]
It remains to show that
\begin{equation}\label{eq:alphaglobal}
\Loc(P_{\coord, \cL_\alpha}, c_1) = -\hbar[\alpha].
\end{equation}
Both sides are maps $\hbar\rH^0(L, \Omega^{1, \cl}_L)[\![\hbar^2]\!]\rightarrow \hbar^2\rH^1_{\dR}(L)[\![\hbar^2]\!]$ viewed as functions of $\alpha$. They have the following description in terms of formal geometry. Consider the short exact sequence
\begin{equation}\label{eq:AutMSES}
0\longrightarrow \hbar^2\C[\![\hbar^2]\!]\longrightarrow \hbar^2 M_0[\![\hbar^2]\!]\xrightarrow{\ddr/\hbar} \hbar \Omega^{1, \cl}(M_0)[\![\hbar^2]\!]\longrightarrow 0  
\end{equation}
of $\Aut(M_0)$-modules. Then the two sides of \eqref{eq:alphaglobal} localize to the following two classes in
\[\Hom_{\Aut(M_0)}(\hbar\Omega^{1, \cl}(M_0)[\![\hbar^2]\!], \hbar^2 \C[\![\hbar^2]\!][1])\cong \rH^1(\Aut(M_0), \Hom_{\C[\![\hbar^2]\!]}(\hbar\Omega^{1, \cl}(M_0)[\![\hbar^2]\!], \hbar^2 \C[\![\hbar^2]\!])):\]
\begin{enumerate}
    \item Trivializations of $\cL_\alpha$ for $\alpha\in\hbar\Omega^{1, \cl}(M_0)[\![\hbar^2]\!]$ are given by solutions $f\in \hbar^2 M_0[\![\hbar^2]\!]$ of \[(\ddr + \alpha)\exp(f/\hbar) = 0,\]
    i.e. solutions of $\alpha = -\ddr f/\hbar$. Thus, the left-hand side is represented by the class $\alpha\mapsto g(f) - f$ for $g\in\Aut(M_0)$.
    \item The class $\hbar[\alpha]$ localizes to the connecting homomorphism in \eqref{eq:AutMSES}, i.e. the $\C[\![\hbar^2]\!]$-linear map
    \[\alpha\in \hbar \Omega^{1, \cl}(M_0)[\![\hbar^2]\!]\mapsto g(f') - f',\]
    where $f'\in \hbar^2 M_0[\![\hbar^2]\!]$ satisfies $\alpha = \ddr f'/\hbar$ and $g\in\Aut(M_0)$, which represents the class of the right-hand side.
\end{enumerate}
Thus, the corresponding classes in $\Aut(M_0)$-cohomology coincide which proves \eqref{eq:alphaglobal}.
\end{proof}

Now suppose we have a symplectic scheme $S$ together with two smooth Lagrangian subvarieties $L, M\subset S$ and self-dual DQ modules $\cM_L$ simple along $L$ and $\cM_M$ simple along $M$. The previous discussion can be generalized from closed subvarieties of $S$ to unramified morphisms. In particular, applying it to the unramified Lagrangian morphism $L\coprod M\rightarrow S$ we obtain the period
\[\Per(\cA_S, \cM_L, \cM_M)\in\rH^2_{\dR}(S, L\coprod M)[\![\hbar^2]\!]\]
of the triple $(\cA_S, \cM_L, \cM_M)$.

From the commutative diagram
\[
\xymatrix{
L\cap M \ar[r] \ar[d] & L \ar[d] \\
M \ar[r] & S
}
\]
we obtain a morphism
\begin{equation}\label{eq:deRhamintersectiondifference}
\rH^2_{\dR}(S, L\coprod M)\longrightarrow \rH^1_{\dR}(L\cap M).
\end{equation}

\begin{defn}\label{def:quantizedLagrangianperiod}
Let $\cA_S$ be an antiinvolutive DQ algebra on a smooth Poisson scheme $S$, $\cM_L$ a self-dual DQ module simple along a Lagrangian $L\subset S$ and $\cM_M$ a self-dual DQ module simple along a Lagrangian $M\subset S$. Let $S^\circ\subset S$ be an open symplectic subset containing $L$ and $M$. The \defterm{period}
\[\Per_\cap(\cA_S, \cM_L, \cM_M)\in\rH^1_{\dR}(L\cap M)[\![\hbar^2]\!]\]
is the image of $\Per(\cA_{S^\circ}, \cM_L, \cM_M)\in\rH^2_{\dR}(S^\circ, L\coprod M)[\![\hbar^2]\!]$ under \eqref{eq:deRhamintersectiondifference}.
\end{defn}

We have the following elementary properties of periods of quantized Lagrangian intersections.

\begin{prop}\label{prop:periodproperties2}
Let $\cA_S$ be an antiinvolutive DQ algebra on a smooth Poisson scheme $S$, $\cM_L$ a self-dual DQ module simple along a Lagrangian $L\subset S$ and $\cM_M$ a self-dual DQ module simple along a Lagrangian $M\subset S$. Then:
\begin{enumerate}
    \item The constant term of $\Per_\cap(\cA_S, \cM_L, \cM_M)$ is zero.
    \item Consider the long exact sequence
    \[
    \dots\longrightarrow \rH^1_{\dR}(L)[\![\hbar]\!]\oplus \rH^1_{\dR}(M)[\![\hbar]\!]\longrightarrow \rH^1_{\dR}(L\cap M)[\![\hbar]\!]\xrightarrow{\delta} \rH^2_{\dR}(L\cup M)[\![\hbar]\!]\longrightarrow \dots
    \]
    associated to the closed cover of $L\cup M$ by $L$ and $M$. Then
    \[\delta(\Per_\cap(\cA_S, \cM_L, \cM_M)) = \Per(\cA_S)|_{L\cup M}\in\rH^2_{\dR}(L\cup M)[\![\hbar]\!].\]
\end{enumerate}
\end{prop}
\begin{proof}
Without loss of generality, we assume $S$ is symplectic. Let us first prove that the constant term of $\Per(\cA_S, \cM_L)$ is the relative cohomology class in $\rH^2_{\dR}(S, L)$ of the symplectic structure $\omega$ on $S$. The classical version of the central extension \eqref{eq:DQHCextension} is
\begin{equation}\label{eq:classicalHCextension}
1\longrightarrow \C\longrightarrow \sfG_0\longrightarrow \Aut^{\symp}(D_0)\longrightarrow 1
\end{equation}
and the classical version of \cref{lm:Lagrangianderivations} is the claim that the map
\[\cJ_0\longrightarrow \Der^{\symp}_\C(D_0)_{\cJ_0}\]
given by $a\mapsto \{a, -\}$ is an isomorphism. Thus, \eqref{eq:classicalHCextension} defines a relative cohomology class
\[\per_0\in\rH^2(\Aut^{\symp}(D_0), \Aut^{\symp}(D_0)_{\cJ_0}, \C).\]
As in \cite[Section 3.1]{BezrukavnikovKaledin} (see the paragraph above Remark 3.3), one can show that it is equal to the relative cohomology class of the symplectic form on the polydisk. Localizing the latter relative cohomology class using the morphism of Harish-Chandra torsors $P_{S, L}\rightarrow P_S$ we get the claim about the constant term of $\Per(\cA_S, \cM_L)$.

Therefore, the constant term of $\Per(\cA_S, \cM_L, \cM_M)$ in $\rH^2_{\dR}(S, L\coprod M)$ coincides with the relative cohomology class of the symplectic structure $\omega$ on $S$. Thus, the constant term of $\Per_{\cap}(\cA_S, \cM_L, \cM_M)$ in $\rH^1_{\dR}(L\cap M)$ is the cohomology class of the $(-1)$-shifted symplectic structure (as in \cite{PTVV}) on the derived Lagrangian intersection $L\times^\R_S M$. But this class always vanishes (see \cite[Proposition 5.6(a)]{BBJ} for $L\times^\R_S M$ derived affine and \cite[Proposition 3.2]{KPS} or \cite[Proposition 2.2.11]{HHR} in general). This finishes the proof of the first claim.

We have isomorphisms of long exact sequences
\[
\xymatrix{
\dots \ar[r] & \rH^1_{\dR}(L)[\![\hbar]\!]\oplus \rH^1_{\dR}(M)[\![\hbar]\!] \ar[r] \ar@{=}[d] & \rH^2_{\dR}(\widehat{S}_{L\cup M}, L\coprod M)[\![\hbar]\!] \ar^{\delta'}[r] \ar[d] & \rH^2_{\dR}(\widehat{S}_{L\cup M})[\![\hbar]\!] \ar[r] \ar[d] & \dots \\
\dots\ar[r] & \rH^1_{\dR}(L)[\![\hbar]\!]\oplus \rH^1_{\dR}(M)[\![\hbar]\!]\ar[r] &\rH^1_{\dR}(L\cap M)[\![\hbar]\!]\ar^{\delta}[r] & \rH^2_{\dR}(L\cup M)[\![\hbar]\!]\ar[r] & \dots
}
\]
where the top long exact exact sequence is the long exact sequence of relative cohomology groups. Thus,
\[\delta(\Per_{\cap}(\cA_S, \cM_L, \cM_M)) = \delta'(\Per(\cA_{\widehat{S}_{L\cup M}}, \cM_L, \cM_M))|_{L\cup M} = \Per(\cA_{\widehat{S}_{L\cup M}})|_{L\cup M}\]
which proves the second claim.
\end{proof}

\begin{remark}
Combining \cref{prop:periodproperties1}(1) and \cref{prop:periodproperties2}(1),(2) we obtain that $[\omega]|_{L\cup M} = 0$. We refer to \cite[Proposition 1.12]{GS} for a related proof of this fact in the complex analytic setting.
\end{remark}

\subsection{Periods as obstructions for connections}

In this section we relate periods of deformation quantizations to $\hbar$-connections. We continue with the notation from the previous section.

Consider the sequences
\begin{equation}\label{eq:Derextension}
\xymatrix{
0 \ar[r] & \C[\![\hbar]\!]\ar[r] & D \ar[r] & \Der^0_\C(D)\ar[r] & \C[\![\hbar]\!]\hbar\partial_\hbar\ar[r] & 0 \\
0 \ar[r] & 0 \ar[r] \ar[u] & \cJ \ar[r] \ar[u] & \Der^0_\C(D, M)\ar[r] \ar[u] & \C[\![\hbar]\!]\hbar\partial_\hbar \ar[r] \ar@{=}[u] & 0,
}
\end{equation}
where the top row is a long exact sequence of $\Aut(D)$-representations and the bottom row is an exact sequence of $\Aut(D, M)$-representations. This $2$-extension defines a relative cohomology class
\[\obs^{\rel}\in \rH^2(\Aut(D), \Aut(D, M), \C[\![\hbar]\!])\]
as well as the non-relative class
\[\obs\in\rH^2(\Aut(D), \C[\![\hbar]\!]).\]

Similarly, we have a self-dual version of the above sequences:
\begin{equation}\label{eq:Derextensionsd}
\xymatrix{
0 \ar[r] & \C[\![\hbar^2]\!]\ar[r] & D^* \ar[r] & \Der^{0, *}_\C(D)\ar[r] & \C[\![\hbar^2]\!]\hbar\partial_\hbar\ar[r] & 0 \\
0 \ar[r] & 0 \ar[r] \ar[u] & \cJ^* \ar[r] \ar[u] & \Der^{0, *}_\C(D, M)\ar[r] \ar[u] & \C[\![\hbar^2]\!]\hbar\partial_\hbar \ar[r] \ar@{=}[u] & 0,
}
\end{equation}
which defines cohomology classes
\[\obs^*\in\rH^2(\Aut^*(D), \C[\![\hbar^2]\!]),\qquad \obs^{*, \rel}\in \rH^2(\Aut^*(D), \Aut^*(D, M), \C[\![\hbar^2]\!]).\]

\begin{prop}\label{prop:DLFed}
We have
\[\obs^{*, \rel} = (1-\hbar\partial_\hbar) \per^{*, \rel}\in\rH^2(\Aut^*(D), \Aut^*(D, M), \C[\![\hbar^2]\!])\]
and
\[\obs = (1-\hbar\partial_\hbar) \per\in\rH^2(\Aut(D), \C[\![\hbar]\!]).\]
\end{prop}
\begin{proof}
By \cref{lm:H1vanishing} the claim $\obs^{*, \rel} = (1-\hbar\partial_\hbar) \per^{*, \rel}$ follows from the corresponding non-relative claim $\obs^* = (1-\hbar\partial_\hbar) \per^*$. Moreover, the proofs for the self-dual and general versions are identical, so we will only give the proof for the claim $\obs = (1-\hbar\partial_\hbar) \per$.

The $2$-extension in the top row of \eqref{eq:Derextension} is the Yoneda product of the short exact sequences of $\Aut(D)$-representations
\begin{equation}\label{eq:Derextension1}
0\longrightarrow \C[\![\hbar]\!]\longrightarrow D\longrightarrow \Der_{\C[\![\hbar]\!]}(D)\longrightarrow 0
\end{equation}
and
\begin{equation}\label{eq:Derextension2}
0\longrightarrow \Der_{\C[\![\hbar]\!]}(D)\longrightarrow \Der^0_\C(D)\longrightarrow \C[\![\hbar]\!]\hbar\partial_\hbar\longrightarrow 0.
\end{equation}

The above short exact sequences are classified by the following relative $1$-cocycles:
\begin{itemize}
    \item \eqref{eq:Derextension1} is classified by
    \[a\in \Der_{\C[\![\hbar]\!]}(D), \delta\in\Der_{\C[\![\hbar]\!]}(D)\mapsto \const(a(\tilde{\delta})) = -\const(\delta(\tilde{a}))\in \C[\![\hbar]\!],\]
    where $\tilde{a},\tilde{\delta}\in D$ are arbitrary lifts of $a,\delta\in\Der_{\C[\![\hbar]\!]}(D)$.
    \item \eqref{eq:Derextension2} is classified by
    \[a\in \Der_{\C[\![\hbar]\!]}(D), f\in \C[\![\hbar]\!]\mapsto [a, f\delta_{\can}],\]
    where $\delta_{\can}(x_i) = x_i/2$, $\delta_{\can}(y_i) = y_i/2$ and $\delta_{\can}(\hbar) = \hbar$.
\end{itemize}

Thus, we obtain that their product is
\begin{align*}
\obs(a_1, a_2) &= -\const([a_2, \delta_{\can}](\tilde{a_1})) + \const([a_1, \delta_{\can}](\tilde{a_2})) \\
&= \const\left(-2\delta_{\can}([\tilde{a}_1, \tilde{a}_2]/\hbar) + [\delta_{\can}(\tilde{a}_1), \tilde{a}_2]/\hbar + [\tilde{a}_1, \delta_{\can}(\tilde{a}_2)]/\hbar\right) \\
&= \const\left(-\delta_{\can}([\tilde{a}_1, \tilde{a}_2]/\hbar) + [\tilde{a}_1, \tilde{a}_2]/\hbar\right) \\
&= (1-\hbar \partial_\hbar) \per(a_1, a_2).
\end{align*}
\end{proof}

\begin{remark}
An analog of \cref{prop:DLFed} in the $C^\infty$ setting is shown in \cite[Proposition 4.4]{Deligne}.
\end{remark}

We will now use formal geometry to describe the structure of the groupoids of $\hbar$-connections. For a chain complex $V$ concentrated in cohomological degrees $\geq -1$ we denote by $|V|$ the underlying groupoid: its objects are closed elements $z\in V^0$ and morphisms $z_1\rightarrow z_2$ are given by elements $y\in V^{-1}$ satisfying $\d y = z_2 - z_1$.

\begin{prop}
Let $\cA_S$ be a DQ algebra on $S$. Then there is a natural isomorphism
\[|\R\Gamma(S, \cA_S\rightarrow \Der^0_\C(\cA_S))[1]|\cong |\R\Gamma_{\dR}(S, \cO_S\rightarrow \cO_S[2])[\![\hbar]\!]|,\]
where the morphism on the right is given by multiplication by $(1-\hbar\partial_\hbar)\Per(\cA_S)\in\rH^2_{\dR}(S)[\![\hbar]\!]$ and under which the natural morphism $\R\Gamma(S, \cA_S\rightarrow \Der^0_\C(\cA_S))[1]\rightarrow \R\Gamma(S, \C_S)[\![\hbar]\!]$ goes to the projection on the first term.
\end{prop}
\begin{proof}
The long exact sequence \eqref{eq:Derextension} provides a quasi-isomorphism
\[\fib(D\longrightarrow \Der^0_\C(D))\cong \fib(\C[\![\hbar]\!][-1]\xrightarrow{\obs} \C[\![\hbar]\!][1])\]
of complexes of $\Aut(D)$-modules. Combining with the description of $\obs$ from \cref{prop:DLFed} we get a quasi-isomorphism
\[\R\Gamma_{\dR}(S, \Loc(P_{\cA_S}, D)\rightarrow \Loc(P_{\cA_S}, \Der^0_\C(D)))\cong \fib(\R\Gamma_{\dR}(S, \cO_S)[\![\hbar]\!][-1]\xrightarrow{(1-\hbar\partial_\hbar)\Per(\cA_S)} \R\Gamma_{\dR}(S, \cO_S)[\![\hbar]\!][1]).\]
We have $\Loc(P_{\cA_S}, D)\cong J^\infty\cA_S$, the jet bundle of $\cA_S$ as in \cite[Definition 1.4]{BezrukavnikovKaledin}. Therefore,
\[\R\Gamma_{\dR}(S, \Loc(P_{\cA_S}, D))\cong \R\Gamma(S, \cA_S).\]
Similarly, $\Der^0_\C(\cA_S)$ is the sheaf of flat sections of $\Loc(P_{\cA_S}, \Der^0_\C(D))$. Therefore, we get a natural morphism
\[\R\Gamma(S, \cA_S\rightarrow \Der^0_\C(\cA_S))\longrightarrow \R\Gamma_{\dR}(S, \Loc(P_{\cA_S}, D)\rightarrow \Loc(P_{\cA_S}, \Der^0_\C(D)))\]
which is a quasi-isomorphism in degrees $\leq 1$. Therefore,
\[|\R\Gamma(S, \cA_S\rightarrow \Der^0_\C(\cA_S))[1]|\cong |\fib(\R\Gamma_{\dR}(S, \cO_S)[\![\hbar]\!]\xrightarrow{(1-\hbar\partial_\hbar)\Per(\cA_S)} \R\Gamma_{\dR}(S, \cO_S)[\![\hbar]\!][2])|\]
which concludes the proof.
\end{proof}

\begin{cor}\label{cor:hbarconnectionDL}
Let $\cA_S$ be a DQ algebra on $S$. Then the groupoid $\Conn(\cA_S)$ is equivalent to the groupoid of nullhomotopies of
\[(1-\hbar\partial_\hbar)\Per(\cA_S)\in|\R\Gamma_{\dR}(S, \cO_S)[\![\hbar]\!][2]|.\]
Similarly, there is an equivalence of groupoids
\[\sDer_{\C[\![\hbar]\!]}(\cA_S)\cong |\R\Gamma_{\dR}(S, \cO_S)[\![\hbar]\!][1]|.\]
\end{cor}

\begin{example}
Reducing $\sDer_{\C[\![\hbar]\!]}(\cA_S)$ modulo $\hbar$ we obtain
\[|\R\Gamma(S, \cO_S\rightarrow \T_S\rightarrow \Omega^{2, \cl}_S)[1]|,\]
where the first differential is the Hamiltonian vector field and the second differential sends $v\mapsto \cL_v\omega$. Using the isomorphism $\T_S\cong \Omega^1_S$ given by $v\mapsto \iota_v \omega$ we obtain the de Rham complex.
\end{example}

\begin{prop}\label{prop:uniqueconnection}
Let $\cA_S$ be an antiinvolutive DQ algebra on $S$ and $\cM$ a self-dual DQ module simple along a smooth Lagrangian subvariety $L\subset S$. Let $\widehat{S}$ be the formal completion of $S$ along $L$ and $\widehat{\cJ}_L\subset \cA_{\widehat{S}}$ defined analogously to $\cJ_L\subset \cA_S|_L$. Then the sequence
\[0\longrightarrow \widehat{\cJ}_L\longrightarrow \Der^0_\C(\cA_{\widehat{S}}, \cM)\longrightarrow \C_L[\![\hbar]\!]\hbar\partial_\hbar\longrightarrow 0\]
is exact. In particular, the groupoid $\Conn(\cA_{\widehat{S}}, \cM)$ of $\hbar$-connections on $(\cA_{\widehat{S}}, \cM)$ is contractible, i.e. there is a canonical $\hbar$-connection on $(\cA_{\widehat{S}}, \cM)$. Moreover, the image of the canonical $\hbar$-connection under $\Conn(\cA_{\widehat{S}}, \cM)\rightarrow \Conn(\cA_{\widehat{S}})$ is equivalent to the $\hbar$-connection on $\cA_{\widehat{S}}$ obtained using the equivalence of \cref{cor:hbarconnectionDL} as well as the canonical nullhomotopy of $\Per(\cA_S)\in|\Gamma_{\dR}(S, \cO_S)[2]|$ on $L$ provided by the relative lift $\Per(\cA_S, \cM)$.
\end{prop}
\begin{proof}
Consider the $\Aut^*(D, M)$-modules $\cJ$, $\Der_{\C[\![\hbar]\!]}(D, M)$ and $\Der^0_\C(D, M)$. Consider the sequence
\begin{equation}\label{eq:JSES}
0\longrightarrow \cJ\longrightarrow \Der^0_\C(D, M)\longrightarrow \C[\![\hbar]\!]\hbar\partial_\hbar\longrightarrow 0,
\end{equation}
where the last morphism is given by restricting the derivation on $D$ to its center $\C[\![\hbar]\!]$. By \cref{lm:Lagrangianderivations} it is exact at the first two terms. Moreover, the map $\Der^0_\C(D, M)\rightarrow \C[\![\hbar]\!]\hbar\partial_\hbar$ is surjective: we have a derivation $D_D\colon D\rightarrow D$ given by
\[D_D(\hbar) = \hbar,\qquad D_D(x_i) = 0,\qquad D_D(y_i) = y_i\]
and the endomorphism $D_M=\hbar\partial_\hbar\colon M\rightarrow M$ which together define an element $(D_D, D_M)\in\Der^0_\C(D, M)$ mapping to $\hbar\partial_\hbar$.

The short exact sequence \eqref{eq:JSES} gives rise to a short exact sequence of flat vector bundles
\[0\longrightarrow \Loc(P_{\cA_{\widehat{S}, *}, \cM}, \cJ)\longrightarrow \Loc(P_{\cA_{\widehat{S}}, \cM, *}, \Der^0_\C(D, M))\longrightarrow \Loc(P_{\cA_{\widehat{S}}, \cM, *}, \C[\![\hbar]\!]\hbar\partial_\hbar)\longrightarrow 0\]
over $L$. Passing to sheaves of flat sections we get an exact sequence
\[0\longrightarrow \widehat{\cJ}_L\longrightarrow \Der^0_\C(\cA_{\widehat{S}}, \cM)\longrightarrow \C_L[\![\hbar]\!]\hbar\partial_\hbar.\]
So, it remains to show that the rightmost map is surjective.

The claim is local, so suppose $L$ is affine and $\cM/\hbar\cong \cO_L$. Using \cref{prop:simpleDQclassification} we may identify the individual pieces as follows:
\begin{itemize}
    \item $\widehat{S}\cong \widehat{\T}^* L$ preserving the natural inclusions of $L$.
    \item $\cA_{\widehat{S}}$ is isomorphic to the DQ algebra $\widehat{\rD}_{L,\hbar}$ of $\hbar$-differential operators.
    \item The DQ module $\cM$ is isomorphic to $\cO_L[\![\hbar]\!]$.
\end{itemize}
There is then an obvious $\hbar$-connection $(D_\cA, D_\cM)$ constructed in \cref{ex:cotangentDQmodule}. It remains to prove the asserted property. The diagram \eqref{eq:Derextensionsd} provides a quasi-isomorphism between the morphism of complexes of $\Aut^*(D, M)$-modules
\[\fib(J^*\rightarrow \Der^{0, *}_\C(D, M))\longrightarrow \fib(D^*\rightarrow \Der^{0, *}_\C(D))\]
and
\[\C[\![\hbar^2]\!][-1]\longrightarrow \fib(\C[\![\hbar^2]\!][-1]\xrightarrow{\obs^{*, \rel}} \C[\![\hbar^2]\!][1]).\]
The asserted property then follows by localization onto $L$ and the equality
\[\obs^{*, \rel} = (1-\hbar\partial_\hbar)\per^{*, \rel}\]
shown in \cref{prop:DLFed}.
\end{proof}

We can compute periods of quantized Lagrangian intersections using $\hbar$-connections in the following way.

\begin{prop}\label{prop:periodquantizedLagrangianintersection}
Let $\cA_S$ be an antiinvolutive DQ algebra on $S$, $\cM_L$ a self-dual DQ module simple along a smooth Lagrangian subvariety $L\subset S$ and $\cM_M$ a self-dual DQ module simple along a smooth Lagrangian subvariety $M\subset S$. Let $\widehat{S},\widehat{L},\widehat{M}$ be the completions along $L\cap M\subset S$. Let $D_L,D_M\in\Conn(\cA_{\widehat{S}})$ be the $\hbar$-connections on $\cA_{\widehat{S}}$ constructed using \cref{prop:uniqueconnection}. Let $[D_M - D_L]\in\rH^1_{\dR}(L\cap M)[\![\hbar]\!]$ be the class of $D_M-D_L\in\sDer_{\C[\![\hbar]\!]}(\cA_{\widehat{S}})$ under the isomorphism from \cref{cor:hbarconnectionDL}. Then
\[[D_M - D_L] = (1-\hbar\partial_\hbar) \Per_{\cap}(\cA_S, \cM_L, \cM_M).\]
\end{prop}
\begin{proof}
Consider the period $\Per(\cA_S, \cM_L, \cM_M)\in \rH^2(S, L\coprod M)[\![\hbar^2]\!]$ which represents a triple $(\omega_\hbar, \alpha_L, \alpha_M)$, where $\omega_\hbar\in|\R\Gamma_{\dR}(S, \cO_S)[\![\hbar^2]\!][2]|$, $\alpha_L$ is its nullhomotopy on $L$ and $\alpha_M$ is its nullhomotopy on $M$. The map
\[\rH^2(S, L\coprod M)[\![\hbar^2]\!]\longrightarrow \rH^1(L\cap M)[\![\hbar^2]\!]\]
sends $(\omega_\hbar, \alpha_L, \alpha_M)\mapsto [\alpha_M-\alpha_L]$.

By \cref{cor:hbarconnectionDL} $\Conn(\cA_{\widehat{S}})$ is equivalent to the groupoid of nullhomotopies of $(1-\hbar\partial_\hbar) \omega_\hbar|_{\widehat{S}}$ and by \cref{prop:uniqueconnection} the image of $D_L\in\Conn(\cA_{\widehat{S}}, \cM_{\widehat{L}})$ in $\Conn(\cA_{\widehat{S}})$ is equivalent to $(1-\hbar\partial_\hbar) \alpha_L$. The same claim applies to $M$ as well, so
\[[D_M-D_L] = (1-\hbar\partial_\hbar) [\alpha_M-\alpha_L] = (1-\hbar\partial_\hbar) \Per_\cap(\cA_S, \cM_L, \cM_M).\]
\end{proof}

Here is an application of the previous statement.

\begin{prop}\label{prop:periodlocalmodel}
Let $L$ be a smooth formal scheme equipped with a pair of line bundles $\cL_L$ and $\cL_M$ with $\cL_L^{\otimes 2}\cong \cL_M^{\otimes 2}\cong K_L$. Let $f\in\cO(L)$ be a function with $f|_{L^{\red}} = 0$ and $\ddr f|_{L^{\red}} = 0$ and $\{\alpha_{2n}\}_{n\geq 1}$ be a sequence of closed one-forms on $L$. Let $\cA_S = \widehat{\rD}^{\cL_L}_{L, \hbar}$, an antiinvolutive DQ algebra on $S=\widehat{\T}^* L$, $\cM_L = \cL_L[\![\hbar]\!]$ with its obvious $\cA_S$-module structure, a self-dual DQ module simple along the zero section $L\subset \widehat{\T}^* L$, and $\cM_M = \cL_M[\![\hbar]\!]$ with its $\cA_S$-module structure as in \cref{prop:simpleDQclassification}(2), a self-dual DQ module simple along $M=\Gamma_{\ddr f}\subset \widehat{\T}^* L$. Let $\alpha = \sum_{n\geq 1} \alpha_{2n}\hbar^{2n}$. Then
\[\Per_{\cap}(\cA_S, \cM_L, \cM_M) = [\alpha]|_{L\cap M}\in\rH^1_{\dR}(L\cap M)[\![\hbar^2]\!].\]
\end{prop}
\begin{proof}
We have a Hermitian flat line bundle $\cL_\alpha = (\cO_L[\![\hbar]\!], \d + \alpha/\hbar)$. Tensoring $\cM_M$ by $\cL_\alpha$ and using \cref{lm:periodshift} we are reduced to the claim with $\alpha = 0$.

Choose local coordinates $\{x^i\}$ on $L$ with $\{p_i\}$ the dual coordinates on $\widehat{\T}^* L$. Then we have the $\hbar$-connection
\[D_L = \hbar\partial_\hbar + \sum_i p_i\partial_{p_i}\]
on $\cA_S$ compatible with the endomorphism $\hbar\partial_{\hbar}$ on $\cM_L$. We also have the $\hbar$-connection
\[D_M = \hbar\partial_\hbar + \sum_i (p_i - \partial_i f)\partial_{p_i}\]
on $\cA_S$ compatible with the endomorphism $\hbar\partial_{\hbar}$ on $\cM_M$. Then
\[D_M - D_L = -\frac{\partial f}{\partial x^i} \partial_{p_i}.\]
Since
\[D_M - D_L = \frac{1}{\hbar}[f, -],\]
we get that $[D_M - D_L] = 0$. Therefore, by \cref{prop:periodquantizedLagrangianintersection} we get that $\Per_{\cap}(\cA_S, \cM_L, \cM_M) = 0$ in this case.
\end{proof}

\section{DT sheaf}

\subsection{Sheaves}

For a topological space $M$ and a commutative Noetherian ring $R$ of finite global dimension we denote by $\Shv(M; R)$ the derived $\infty$-category of complexes of sheaves of $R$-modules on $M$. For a complex algebraic variety $X$ we denote by $X^{\an}$ its analytification, which is a complex analytic space. Let $\Dbc(X;R)\subset \Shv(X^{\an}; R)$ be the full subcategory of algebraically constructible sheaves and
\[\bD(X; R) = \Ind(\Dbc(X;R))\]
its ind-completion, the $\infty$-category of ind-constructible sheaves. Let
\[\Perv(X;R)\subset \Dbc(X;R)\]
be the subcategory of perverse sheaves. The construction $\bD(-;R )$ admits a 6-functor formalism which allows us to extend $\bD(-;R)$, $\Dbc(-;R)$ and $\Perv(-;R)$ to Artin stacks locally of finite type, see e.g. \cite[Section 2.2]{KKPS}.

Let $X$ be an Artin stack locally of finite type. Then the presentable $\infty$-category $\bD(X;R)$ is compactly generated with
\[\bD(X;R)^\omega\subset \Dbc(X;R),\]
see \cite[Appendix F]{AGKRRV}.

\begin{example}
The inclusion $\bD(X;R)^\omega\subset \Dbc(X;R)$ tends to be strict for Artin stacks. For instance, for $X=\B\Gm$ the constant sheaf is constructible, but not compact.
\end{example}

We denote $\bD(X) = \bD(X; \C)$ and similarly for the other categories. Recall from \cite{AGKRRV} that an Artin stack is \defterm{Verdier-compatible} if the Verdier duality functor $\bD\colon \Dbc(X)^{\op}\rightarrow \Dbc(X)$ preserves compact objects. For instance, by \cite[Theorem F.2.8]{AGKRRV} the quotient stack $[X/G]$, where $X$ is an algebraic variety and $G$ an algebraic group, is Verdier-compatible. In this case Verdier duality establishes a self-duality
\begin{equation}\label{eq:Verdierselfduality}
\bD(X)^\vee\cong \bD(X)
\end{equation}
of the $\infty$-category of ind-constructible sheaves. If $f\colon X\rightarrow Y$ is a morphism of Verdier-compatible Artin stacks, we denote by
\[f_\blacktriangle\colon \bD(X)\longrightarrow \bD(Y)\]
the functor dual to $f^!\colon\bD(Y)\rightarrow \bD(X)$ with respect to the self-duality equivalence \eqref{eq:Verdierselfduality}.

For instance, consider a Verdier-compatible stack $X$ and let $p\colon X\rightarrow \pt$. Then $p_\blacktriangle\colon\bD(X)\rightarrow \bD(\pt)$ is the unique colimit-preserving functor equipped with a natural transformation $p_\blacktriangle\rightarrow p_*$ which is an equivalence for compact objects. For a constructible sheaf $\cF\in\Dbc(X)$ we denote by $\rH^k(X, \cF)$ the $k$-th cohomology of $p_*\cF$ and by $\rH^k_\blacktriangle(X, \cF)$ the $k$-th cohomology of $p_\blacktriangle \cF$.

\begin{remark}
The functor $f_\blacktriangle$ (in the context of $D$-modules on stacks) was first introduced in \cite{DGfiniteness} and is known as the \emph{renormalized} pushforward functor.
\end{remark}

For morphisms $X\xrightarrow{f} Y\xrightarrow{g} Z$ of Verdier-compatible stacks we have a natural equivalence
\[(g\circ f)_\blacktriangle\cong g_\blacktriangle f_\blacktriangle\]
dual under \eqref{eq:Verdierselfduality} to the equivalence $(g\circ f)^!\cong f^!g^!$. Moreover, if $f\colon X\rightarrow Y$ is schematic and quasi-compact, $f_\blacktriangle\rightarrow f_*$ is an equivalence. More generally, this holds if $f\colon X\rightarrow Y$ is \defterm{safe} in the sense of \cite[Definition 10.2.2]{DGfiniteness}, i.e. for any geometric point of any geometric fiber of $f$, the neutral connected component of its automorphism group is unipotent.

We have the following basic computation of the renormalized pushforward. Recall that if $G$ is a reductive group, its modular character is trivial on the neutral connected component, so it descends to a homomorphism $\Delta\colon \pi_0(G)\rightarrow \Gm$. Choosing a nondegenerate $G$-invariant symmetric bilinear form on $\fg$ we moreover see that the modular character factors through
\[\Delta\colon \pi_0(G)\longrightarrow \mu_2.\]

\begin{prop}\label{prop:zerothrenormalizedcohomology}
Let $G$ be a reductive group and $X$ an affine scheme of finite type. Let $\cF\in\Perv([X/G])$ and $\pi\colon X\rightarrow [X/G]$ the projection. Then there is a natural isomorphism
\[\rH^0_{\blacktriangle}([X/G], \cF)\cong \rH^0(X, \pi^*\cF[\dim G])_{\pi_0(G), \Delta},\]
where on the right we consider $\Delta$-twisted $\pi_0(G)$-coinvariants.
\end{prop}
\begin{proof}
There is an equivalence
\[\bD(\B G)\cong \Mod_{\rC_\bullet(G)}\]
such that the functor $\sigma^!\colon \bD(\B G)\rightarrow \Mod_\C$ goes to the forgetful functor $\Mod_{\rC_\bullet(G)}\rightarrow \Mod_\C$. Under this identification $p_!\colon \bD(\B G)\rightarrow \Mod_\C$ goes to $\C\otimes_{\rC_\bullet(G)}(-)$. We will now show that
\[p_\blacktriangle(-)\cong p_!(\cL_\Delta\otimes(-))[-\dim G]\colon \bD(\B G)\longrightarrow \Mod_\C,\]
where $\cL_\Delta$ is the local system on $\B G$ determined by the modular character. For $G$ connected (in which case the modular character is trivial) the claim is shown in \cite[Example 9.1.6]{DGfiniteness} and we closely follow the proof. The $\infty$-category $\bD(\B G)$ is compactly generated by $\cL_\Delta\otimes \sigma_!(\C)$, so it is enough to identify the values of the two sides on $\cL_\Delta\otimes \sigma_!(\C)$ as $\rC_\bullet(G)$-modules. That is, we have to show that there is an equivalence
\[p_\blacktriangle(\cL_\Delta\otimes \sigma_!(\C))\cong p_!(\sigma_!(\C))[-\dim G]\cong \C[-\dim G]\]
of $\rC_\bullet(G)$-modules. We have an isomorphism of $\rC_\bullet(G)$-modules
\[\sigma_!(\C)\cong \cL_\Delta\otimes \sigma_*(\C)[-\dim(G)].\]
Indeed, it boils down to an isomorphism $\rC_\bullet(G)\cong \rC^\bullet(G)\otimes \Delta[\dim G]$ of $\rC_\bullet(G)$-modules witnessed by a nonzero top-dimensional cohomology class $\alpha\in \rH^{\dim G}(G)$. Since $\cL_\Delta\otimes \sigma_!(\C)$ is compact, we therefore have
\[p_\blacktriangle(\cL_\Delta\otimes \sigma_!(\C))\cong p_*(\cL_\Delta\otimes \sigma_!(\C))\cong p_*(\sigma_*(\C))[-\dim G]\cong \C[-\dim G].\]

Next, consider the Cartesian square
\[
\xymatrix{
X \ar^-{\pi}[r] \ar^{g}[d] & [X/G] \ar^{f}[d] \\
\pt \ar^-{\sigma}[r] & \B G
}
\]

We have
\begin{align*}
(p\circ f)_{\blacktriangle}\cF &\cong p_{\blacktriangle} (f_*\cF) \\
&\cong p_!(\cL_\Delta\otimes f_*\cF)[-\dim G],
\end{align*}
where we have used that $f$ is schematic quasi-compact in the first line and the description of $p_\blacktriangle$ in terms of $B_G$ in the second line. We have
\[\sigma^! f_*\cF[-\dim G]\cong g_*\pi^!\cF[-\dim G].\]
Since $\cF$ is perverse, $\pi^!\cF[-\dim G]$ is perverse. Since $X$ is affine, $g_*$ is right t-exact with respect to the perverse t-structure. Thus, $\sigma^! f_*\cF[-\dim G]$ is connective. Therefore, we have
\begin{align*}
\rH^0_{\blacktriangle}([X/G], \cF)&\cong \rH^0_\mathrm{c}(\B G, \cL_\Delta\otimes f_*\cF[-\dim G])\\
&\cong \rH^0(\sigma^! f_*\cF[-\dim G])_{\pi_0(G), \Delta} \\
&\cong \rH^0(X, \pi^*\cF[\dim G])_{\pi_0(G), \Delta}.
\end{align*}
\end{proof}

For a complex analytic space $X$ we denote $\Dbc(X;R)\subset \Shv(X; R)$ the subcategory of analytically constructible sheaves and $\Perv(X; R)\subset \Dbc(X; R)$ the subcategory of perverse sheaves. Note that if $X$ is a separated scheme of finite type, $\Dbc(X; R)\subset \Dbc(X^{\an}; R)$ and $\Perv(X; R)\subset \Perv(X^{\an}; R)$.

\subsection{Sheaves of vanishing cycles}

Let $U$ be a complex manifold and $f\colon U\rightarrow \C$ a holomorphic function. We have the following two sheaves associated to this data:
\begin{enumerate}
    \item The \defterm{twisted de Rham complex}
    \[\DR_{U, f} = (\Omega^\bullet_U(\!(\hbar)\!), \hbar \ddr + \ddr f)|_{f^{-1}(0)}[\dim U]\in\Shv(f^{-1}(0); \C(\!(\hbar)\!)),\]
    where $\Omega^p_U$ denotes the sheaf of holomorphic differential forms.
    \item The \defterm{sheaf of vanishing cycles} $\varphi_f\in\Perv(f^{-1}(0); \C)$ of the shifted constant sheaf $\C_U[\dim U]$. The sheaf $\varphi_f$ is supported on the critical locus $\Crit(f)\cap f^{-1}(0)$.
\end{enumerate}

The following is \cite[Corollary 5.11]{GS} and \cite[Proposition 9.20]{Schefers} which is an upgrade of the isomorphism from \cite{Sabbah,SabbahSaito} on the level of cohomology sheaves.

\begin{prop}
There is an isomorphism $\DR_{U, f}\cong \varphi_f\otimes_\C\C(\!(\hbar)\!)$ in $\Shv(f^{-1}(0); \C(\!(\hbar)\!))$.
\end{prop}

\begin{remark}
In particular, $\DR_{U, f}$ is a perverse sheaf of $\C(\!(\hbar)\!)$-vector spaces.
\end{remark}

Now suppose $U$ is a smooth algebraic variety and $f\colon U\rightarrow \bA^1$ an algebraic function. Then we may also consider the algebraic twisted de Rham complex
\[\DR_{U, f} = (\Omega^\bullet_U(\!(\hbar)\!), \hbar \ddr + \ddr f)|_{f^{-1}(0)}[\dim U]\in\Shv(f^{-1}(0); \C(\!(\hbar)\!)).\]
Here $\Omega^p_U$ is the sheaf of algebraic differential forms and we consider complexes of sheaves of $\C(\!(\hbar)\!)$-vector spaces on $f^{-1}(0)$ in the Zariski topology. Let $\tau\colon U^{\an}\rightarrow U$ be the analytification map. We have a natural morphism
\[\DR_{U, f}\longrightarrow \tau_* \DR_{U^{\an}, f}\]
in $\Shv(f^{-1}(0); \C(\!(\hbar)\!))$ given by mapping algebraic differential forms to analytic differential forms. Note that the above definitions of algebraic and analytic twisted de Rham complexes also work when $U$ is a smooth formal scheme. We have the following GAGA result for the twisted de Rham complex.

\begin{prop}\label{prop:DRGAGA}
Let $U$ be a smooth formal scheme and $f\colon U\rightarrow \bA^1$ a function with $\Crit(f)$ a scheme. Then the natural morphism
\[\DR_{U, f}\rightarrow \tau_* \DR_{U^{\an}, f}\]
is an isomorphism.
\end{prop}
\begin{proof}
The twisted de Rham complexes $\DR_{U, f}$ and $\DR_{U^{\an}, f}$ are supported on the critical locus $\Crit(f)$. Let $\widehat{U}$ be the completion of $U$ along $\Crit(f)$. Using \cref{prop:quantizedintersectioncomplete} we get that the vertical restriction morphisms
\[
\xymatrix{
\DR_{U, f}|_{\widehat{U}} \ar[r] \ar[d] & \tau_* \DR_{U^{\an}, f}|_{\widehat{U}} \ar[d] \\
\DR_{\widehat{U}, f} \ar[r] & \tau_* \DR_{\widehat{U}^{\an}, f}
}
\]
are isomorphisms. Therefore, it is enough to prove the claim when $U$ is formally complete along $\Crit(f)$. By \cite[Proposition 6.1.6]{HHR} $(U, f)$ is \'etale locally algebraizable, i.e. \'etale locally on $U$ there is a smooth scheme $V$ together with a function $g\colon V\rightarrow \bA^1$ together with an isomorphism $(\widehat{V}_{\Crit(g)}, g)\cong (U, f)$. Since the claim is \'etale local, we may thus replace $(U, f)$ by $(\widehat{V}_{\Crit(g)}, g)$. Repeating the argument at the beginning of the proof in reverse we are reduced to proving the claim for pairs $(U, f)$, where $U$ is a smooth scheme. This is shown in \cite[Proposition 9.8]{Schefers} following related claims in \cite{Sabbah,SabbahSaito}.
\end{proof}

The construction of the sheaf of vanishing cycles has been globalized in \cite{BBDJS,JoycedCrit} as follows:
\begin{itemize}
    \item For a complex analytic space $X$ see \cite{JoycedCrit} for the definition of a \defterm{d-critical structure} $s\in\cS^0_X$.
    \item For instance, if $f\colon U\rightarrow \C$ is a holomorphic function on a complex manifold $U$, there is a natural d-critical structure $s_f$ on the critical locus $\Crit(f)$.
    \item We call the pair $(X, s)$ a \defterm{d-critical locus} if $(X, s)$ is locally isomorphic to $(\Crit(f), s_f)$.
    \item For a d-critical locus $(X, s)$ we have the \defterm{virtual canonical bundle} $K^{\vir}_X$ which is a line bundle on $X^{\red}$.
    \item An \defterm{orientation} $o$ of $(X, s)$ is the choice of the square root line bundle for $K^{\vir}_X$.
\end{itemize}

For an oriented d-critical locus $(X, s, o)$ \cite{BBDJS} introduce a perverse sheaf
\[\varphi_X\in\Perv(X; \C)\]
which we call the \defterm{DT sheaf}, which has the following property. Under the local isomorphism $(\Crit(f), s_f)\cong (X, s)$, where $f\colon U\rightarrow \C$ is a holomorphic function on complex manifold $U$ which has $0$ as the only critical value, the sheaf $\varphi_X$ is isomorphic to a twist of the sheaf of vanishing cycles $\varphi_f$ by a $\mu_2$-torsor.

The definitions of d-critical structures and orientations work verbatim for complex schemes instead of complex analytic spaces. Moreover, if $(X, s)$ is an algebraic d-critical locus, then there is a d-critical structure $s^{\an}$ on the analytification $X^{\an}$. Moreover, an orientation of $(X, s)$ is the same as an orientation of $(X^{\an}, s^{\an})$. The main source of d-critical structures for us will be the following. Consider a complex $(-1)$-shifted symplectic scheme $(\cX, \omega)$. Then its classical truncation $X=\cX^{\cl}$ together with the restriction $s=\omega|_X$ is a d-critical locus. Moreover, in this case $K^{\vir}_X\cong K_{\cX}|_{X^{\red}}$.

\subsection{From deformation quantizations to DT sheaves}\label{sect:DQDT}

In this section we relate deformation quantization modules in the algebraic context to the DT sheaf. The constructions from \cref{sect:DQ} work completely analogously in the complex analytic context. We refer to \cite{BanicaStanasila,Bingener} for systematic studies of formal completions in complex analytic geometry. In particular, the proofs involving the approach to formal geometry via Harish-Chandra torsors carry over verbatim. (Note that there is an easier approach in the holomorphic setting via the Dolbeault resolution as in \cite{NestTsygan}.)

An advantage of the complex analytic setting over the complex algebraic setting is that the Darboux theorem works for analytic open subsets, which allows one to construct quantizations via a \v{C}ech-type data. The canonical constructions produce a DQ algebroid; to stay in the world of DQ algebras, we will assume that the complex manifolds are Stein, so that $\rH^2(\cO)$ vanishes. We have the following relevant constructions:
\begin{itemize}
    \item For a holomorphic symplectic manifold $S$ which is Stein there is a canonical antiinvolutive DQ algebra $\sfW_S(0)$ defined in \cite{PoleselloSchapira}. We denote $\sfW_S = \sfW_S(0)[\hbar^{-1}]$.
    \item For a holomorphic Lagrangian submanifold $L\subset S$ equipped with a square root line bundle $K_L^{1/2}$ there is a canonical self-dual DQ module $\sfM_L(0)$ over $\sfW_S(0)$ simple along $L$ defined in \cite{DAgnoloSchapira}. We denote by $\sfM_L = \sfM_L(0)[\hbar^{-1}]$ the corresponding $\sfW_S$-module.
    \item Given two holomorphic Lagrangian submanifolds $L, M\subset S$ their intersection $L\cap M$ carries a canonical d-critical structure with $K^{\vir}_{L\cap M}\cong K_L|_{(L\cap M)^{\red}}\otimes K_M|_{(L\cap M)^{\red}}$ \cite{Bussi}. In particular, the choice of square root line bundles $K_L^{1/2}$ and $K_M^{1/2}$ induces an orientation of $L\cap M$.
\end{itemize}

We will use computations of periods of $\sfW_S(0)$ and $\sfM_L(0)$.

\begin{prop}\label{prop:Wcanonical}
Let $S$ be a holomorphic symplectic manifold which is Stein. Then
\[\Per(\sfW_S(0)) = [\omega].\]
Given holomorphic Lagrangian submanifolds $L, M\subset S$ equipped with square root line bundles $K_L^{1/2}, K_M^{1/2}$ we have
\[\Per_{\cap}(\sfW_S(0), \sfM_L(0), \sfM_M(0)) = 0.\]
\end{prop}
\begin{proof}
Using the description of the DQ algebroid $\sfW_S(0)$ given in \cite[Appendix A]{DAgnoloKashiwara} as well as the vanishing of $\rH^2(S, \cO_S)$ we get that there is a cover $\{U_i\}$ of $S$ with the following property:
\begin{itemize}
    \item The restriction $\sfW_S(0)|_{U_i}$ carries an $\hbar$-connection $D_i$.
    \item There are elements $P_{ij}\in\sfW_S(0)|_{U_{ij}}$ such that $D_i - D_j = \frac{1}{\hbar}[P_{ij}, -]$.
    \item The sum $c_{ijk} = P_{ij} + P_{jk} + P_{ki}$ on $U_{ijk}$ lies in constants $\C\subset \C[\![\hbar]\!]$.
\end{itemize}
Since $\sfW_S(0)$ is antiinvolutive, $\Per(\sfW_S(0))\in \rH^2_{\dR}(S)[\![\hbar^2]\!]$. Using \cref{cor:hbarconnectionDL} we further get that $(1-\hbar\partial_\hbar)\Per(\sfW_S(0))$ coincides with the \v{C}ech cohomology class of $c_{ijk}$; thus, $\Per(\sfW_S(0))$ is constant which proves the first claim.

Possibly restricting $S, L, M$ to open neighborhoods of $L\cap M$, by \cite[Proposition 2.5.3]{DAgnoloKashiwara} we may assume that there is a contactification $\rho\colon Y\rightarrow S$ together with holomorphic Legendrian submanifolds $\Lambda_L, \Lambda_M\subset Y$ such that $\rho\colon \Lambda_L\rightarrow L$ and $\rho\colon \Lambda_M\rightarrow M$ are holomorphic isomorphisms and $\rho\colon \Lambda_L\cup \Lambda_M\rightarrow L\cup M$ is a homeomorphism. By Siu's theorem \cite{Siu}, we may further restrict $S, L, M$ to a smaller open neighborhood of $L\cap M$, so that $S$ is Stein (and hence so are $L$ and $M$). Since $\rho\colon Y\rightarrow S$ is a principal bundle with a Stein structure group over a Stein base, by \cite[Th\'eor\`eme 4]{MatsushimaMorimoto} we get that $Y$ is Stein (and hence so are $\Lambda_L$ and $\Lambda_M$). In this case we have the following structures:
\begin{itemize}
    \item There is a filtered algebra $\sfE_Y$ on $Y$ constructed in \cite{KashiwaraContact} providing a deformation quantization of $Y$ in the sense that the filtration $\sfE_Y = \cup_{n\in\Z} \sfE_Y(n)$ is complete and there is an isomorphism of commutative algebras $\gr \sfE_Y\cong \oplus_{n\in\Z}\cO_Y$ compatibly with the Poisson structures.
    \item There is a global section $\hbar\in \sfE_Y(-1)$ and an identification of $\sfW_S(0)$ with the commutant of $\hbar$ in $\rho_* \sfE_Y(0)$.
    \item There is a lift of $\sfW_S(0)$-modules $\sfM_L(0)$ and $\sfM_M(0)$ to $\sfE_Y(0)$-modules simple along $\Lambda_L$ and $\Lambda_M$ (constructed in \cite{DAgnoloKashiwara}) which we denote by the same symbols.
\end{itemize}
We may then find a cover $\{V_i\}$ of $S$ with the following properties:
\begin{itemize}
    \item There are elements $t^L_i$ and $t^M_i$ of $\sfE_Y(0)|_{\rho^{-1}(V_i)}$ such that $[\hbar^{-1}, t^L_i] = [\hbar^{-1}, t^M_i] = 1$ and such that the symbol $\sigma(t^L_i)$ vanishes on $\Lambda_L$ and $\sigma(t^M_i)$ vanishes on $\Lambda_M$. Then
    \[D^L_i = [\hbar^{-1} t^L_i, -]\colon \sfW_S(0)|_{V_i}\longrightarrow \sfW_S(0)|_{V_i},\qquad \hbar^{-1} t^L_i\colon \sfM_L(0)|_{V_i}\longrightarrow \sfM_L(0)|_{V_i}\]
    define an $\hbar$-connection on $(\sfW_S(0), \sfM_L(0))|_{V_i}$, where we use the assumption on the symbol of $t^L_i$ to see that the multiplication by $\hbar^{-1} t^L_i$ preserves $\sfM_L(0)$. Similarly,
    \[D^M_i = [\hbar^{-1} t^M_i, -]\colon \sfW_S(0)|_{V_i}\longrightarrow \sfW_S(0)|_{V_i},\qquad \hbar^{-1} t^M_i\colon \sfM_M(0)|_{V_i}\longrightarrow \sfM_M(0)|_{V_i}\]
    define an $\hbar$-connection on $(\sfW_S(0), \sfM_M(0))|_{V_i}$.
    \item Setting $P^L_{ij} = t^L_i - t^L_j\in\sfW_S(0)|_{V_{ij}}$ and $P^M_{ij} = t^M_i - t^M_j\in\sfW_S(0)|_{V_{ij}}$ we get
    \[D^L_i - D^L_j = \frac{1}{\hbar} [P^L_{ij}, -],\qquad D^M_i - D^M_j = \frac{1}{\hbar}[P^M_{ij}, -].\]
\end{itemize}
Thus, $D^L = (D^L_i, P^L_{ij})$ provides an $\hbar$-connection on $\sfW_S(0)$ compatible with the DQ module $\sfM_L(0)$ and $D^M = (D^M_i, P^M_{ij})$ provides an $\hbar$-connection on $\sfW_S(0)$ compatible with the DQ module $\sfM_M(0)$. Let
\[t_i = t^M_i - t^L_i \in \sfW_S(0)|_{V_i}.\]
Then $\{t_i\}$ provide a trivialization of the derivation $D^M - D^L\in\Der_{\C[\![\hbar]\!]}(\sfW_S(0))$. Using \cref{prop:periodquantizedLagrangianintersection} we get that $\Per_{\cap}(\sfW_S(0), \sfM_L(0), \sfM_M(0)) = 0$.
\end{proof}

In the context of holomorphic DQ modules, a connection between quantized Lagrangian intersections and the DT sheaf was established in \cite[Theorem 7.1]{GS}, which states the following.

\begin{thm}\label{thm:DQDTanalytic}
Let $S$ be a holomorphic symplectic manifold and $L,M\subset S$ holomorphic Lagrangian submanifolds equipped with square root line bundles $K_L^{1/2}, K_M^{1/2}$. Then there is an isomorphism
\[\sfM_L\otimes^\bL_{\sfW_S}\sfM_M\cong \varphi_{L\cap M}(\!(\hbar)\!),\]
where the orientation of $L\cap M$ is induced by the choices of the square root line bundles $K_L^{1/2}$ and $K_M^{1/2}$.
\end{thm}

Now suppose $S$ is a smooth symplectic scheme equipped with a DQ algebra $\cA_S$. Then its analytification $S^{\an}$ carries a natural DQ algebra $\cA_{S^{\an}}$: locally $\cA_S$ is defined by a star product algebra defined by a sequence of algebraic bidifferential operators $\{P_i(-, -)\}_{i\geq 0}$ which can be applied to holomorphic functions as well. Similarly, given a DQ module $\cM_L$ simple along a smooth Lagrangian subvariety $L\subset S$ we have a natural DQ module $\cM_{L^{\an}}$ over $\cA_{S^{\an}}$. Moreover, the analytification construction is compatible with self-duality: if $\cA_S$ is antiinvolutive, so is $\cA_{S^{\an}}$ and if $\cM_L$ is self-dual, then so is $\cM_{L^{\an}}$. We have the following GAGA result for a class of DQ modules.

\begin{thm}\label{thm:DQGAGA}
Let $\cA_S$ be an antiinvolutive DQ algebra defined on a smooth complex symplectic scheme $S$, $\cM_L$ a self-dual DQ module simple along a smooth Lagrangian subvariety $L\subset S$ and $\cM_M$ a self-dual DQ module simple along a smooth Lagrangian subvariety $M\subset S$. Suppose $\Per_\cap(\cA_S, \cM_L, \cM_M) = 0$. Let $\tau\colon L^{\an}\cap M^{\an}\rightarrow L\cap M$ be the natural morphism. Then the analytification map
\[(\cM_L\otimes^{\bL}_{\cA_S}\cM_M)[\hbar^{-1}]\longrightarrow \tau_*(\cM_{L^{\an}}\otimes^{\bL}_{\cA_{S^{\an}}} \cM_{M^{\an}})[\hbar^{-1}]\]
is an isomorphism.
\end{thm}
\begin{proof}
Let $\cL_L = \cM_L/\hbar$ and $\cL_M = \cM_M/\hbar$ which carry canonical isomorphisms $\cL_L^{\otimes 2}\cong K_L$ and $\cL_M^{\otimes 2}\cong K_M$.

By \cref{prop:quantizedintersectioncomplete} it is enough to replace $S, L, M$ by their completions along $L\cap M$. The claim is \'etale local on $L\cap M$, so we may assume by \cref{prop:simpleDQclassification}(2) that we are in the following local model:
\begin{itemize}
    \item $L$ is a smooth affine formal scheme, $S=\widehat{\T}^* L$ and $\cA_S = \widehat{\rD}^{\cL_L}_{L, \hbar}$.
    \item $\cM_L = \cL_L[\![\hbar]\!]$ with the obvious $\cA_S$-module structure, which is a self-dual DQ module simple along the zero section $L\subset \widehat{\T}^* L$.
    \item We have the following data: $f\in\cO(L)$ is a function with $f|_{L^{\red}} = 0$ and $\ddr f|_{L^{\red}} = 0$ and $\alpha = \sum_{n\geq 1} \alpha_{2n}\hbar^{2n}$ for some sequence of closed one-forms $\{\alpha_{2n}\}_{n\geq 1}$ on $L$.
    \item $\cM_M = \cL_M[\![\hbar]\!]$ with the $\cA_S$-module structure described in \cref{ex:graphDQmodule} using $(f, \alpha)$. It is a self-dual DQ module simple along $M = \Gamma_{\ddr f}\subset \widehat{\T}^* L$.
\end{itemize}
Computing the relative tensor products using the Spencer resolution we have to show that the natural analytification morphism
\[(\Omega^\bullet_L(\!(\hbar)\!), \hbar \ddr + \ddr f + \alpha)\longrightarrow \tau_*(\Omega^\bullet_{L^{\an}}(\!(\hbar)\!), \hbar \ddr + \ddr f + \alpha)\]
is an isomorphism. By \cref{prop:periodlocalmodel} we get
\[[\alpha]|_{L\cap M} = 0\in\rH^1_{\dR}(L\cap M)[\![\hbar^2]\!].\]
Since $L$ is complete along $L\cap M$ we also get $[\alpha] = 0$ in $\rH^1_{\dR}(L)[\![\hbar^2]\!]$. Since $L$ is formal affine, we get that $\alpha$ is exact, i.e. there are functions $\{f_{2n}\in\cO(L)\}_{n\geq 1}$ such that $\ddr f_{2n} = \alpha_{2n}$. Conjugating the de Rham complexes by $\exp\left(\sum_{n\geq 1} f_{2n} \hbar^{2n-1}\right)$ we are reduced to showing the claim for $\alpha = 0$ which is \cref{prop:DRGAGA}.
\end{proof}

\begin{remark}
Note that we do not assume that $S$ is projective. In the latter case we do not need the assumptions of self-duality and triviality of the period: the claim simply follows from the general result of \cite{ChenGAGA}.
\end{remark}

\begin{remark}
It is possible that the assumption $\Per_\cap(\cA_S, \cM_L, \cM_M) = 0$ is not needed. This would follow from the following generalization of \cref{prop:DRGAGA}: if $U$ is a smooth formal scheme and $\alpha = \sum_{n=0}^\infty \alpha_n \hbar^n$ is a closed one-form with $\alpha_1 = 0$ and $\alpha_0^{-1}(0)$ a scheme, then the morphism
\[(\Omega^\bullet_U(\!(\hbar)\!), \hbar \ddr + \alpha)\longrightarrow \tau_* (\Omega^\bullet_{U^{\an}}(\!(\hbar)\!), \hbar \ddr + \alpha)\]
is an isomorphism.
\end{remark}

\begin{example}\label{ex:GAGAfails}
The statement of \cref{thm:DQGAGA} is no longer true if we drop the assumptions of self-duality. Namely, let $S = \T^* \bA^1$ with $L=M\subset S$ the zero section. We have a deformation quantization of $S$ given by the $\hbar$-Weyl algebra with generators $x, y$ and the relation $[y, x] = \hbar$. Let $\cA_S$ be the corresponding DQ algebra on $S$. Consider the right $\cA_S$-module $\cM_L = K_{\bA^1}[\![\hbar]\!]$ equipped with the obvious right action of $\cA_S$ and the left $\cA_S$-module $\cM_M = \cO_{\bA^1}[\![\hbar]\!]$ equipped with the left action of $\cA_S$ where $x$ acts by multiplication and $y$ acts by $\hbar\partial_x + \hbar$. The DQ module $\cM_L$ is self-dual, but $\cM_M$ is not. Then the analytification map becomes
\[(\Omega^\bullet(\bA^1)(\!(\hbar)\!), \ddr + \ddr x)[1]\longrightarrow (\Omega^\bullet(\C)(\!(\hbar)\!), \ddr + \ddr x)[1],\]
where on the left we consider the algebraic twisted de Rham complex and on the right analytic twisted de Rham complex. In this case the cohomology in degree $-1$ on the left vanishes, but on the right it is one-dimensional spanned by $\exp(-x)$.
\end{example}

We will now combine the previous results to give a description of quantized Lagrangian intersections.

\begin{thm}\label{thm:DQDT}
Let $\cA_S$ be an antiinvolutive DQ algebra defined on a smooth complex symplectic scheme $S$, $\cM_L$ a self-dual DQ module simple along a smooth Lagrangian subvariety $L\subset S$ and $\cM_M$ a self-dual DQ module simple along a smooth Lagrangian subvariety $M\subset S$. Consider the isomorphisms $(\cM_L/\hbar)^{\otimes 2}\cong K_L$ and $(\cM_M/\hbar)^{\otimes 2}\cong K_M$ from \eqref{eq:simpleDQmoduleorientation2}. Suppose $\Per_\cap(\cA_S, \cM_L, \cM_M) = 0$ and $L\cap M$ is affine. Let $\tau\colon L^{\an}\cap M^{\an}\rightarrow L\cap M$ be the natural morphism. Then there is an isomorphism
\[(\cM_L\otimes^{\bL}_{\cA_S}\cM_M)[\hbar^{-1}]\cong \tau_*\varphi_{L\cap M}(\!(\hbar)\!),\]
where the orientation of $L\cap M$ is induced by the choices of the square root line bundles $K_L^{1/2}=\cM_L/\hbar$ and $K_M^{1/2}=\cM_M/\hbar$.
\end{thm}
\begin{proof}
Let $X = L\cap M$. Using \cref{thm:DQGAGA} we are reduced to constructing an isomorphism
\[(\cM_{L^{\an}}\otimes^{\bL}_{\cA_{S^{\an}}} \cM_{M^{\an}})[\hbar^{-1}]\cong \varphi_{X^{\an}}(\!(\hbar)\!).\]
From now on, to simplify the notation we denote by $L, M, S, X$ the corresponding analytifications. Since $X$ is Stein, by \cite[Theorem 3.1]{Mihalache} we may find an open Stein neighborhood of $X$ in $M$ which deformation retracts onto $X$. It can further be extended to an open Stein neighborhood of $X$ in $S$ by \cite{Siu}. Thus, we may assume that $S$ is a Stein manifold and $M$ deformation retracts onto $X$. As in \cref{prop:simpleDQclassification}(2) we identify
\[(\cA_S, \cM_L, \cM_M)\cong (\sfW_S, \sfM_L, \cL_\alpha\otimes \sfM_M),\]
where $\alpha\in\hbar\Omega^{1, \cl}(M)[\![\hbar^2]\!]$ defines a Hermitian line bundle $(\cO_M[\![\hbar]\!], \ddr + \alpha)$ on $M$. Using \cref{prop:Wcanonical} and \cref{lm:periodshift} we get
\[\Per_{\cap}(\cA_S, \cM_L, \cM_M) = \hbar[\alpha]|_X.\]
Since the restriction map $\rH^1_{\dR}(M)\rightarrow \rH^1_{\dR}(X)$ is an isomorphism and $M$ is Stein, the assumption on $\Per_{\cap}(\cA_S, \cM_L, \cM_M)$ implies that $\alpha$ is exact. Therefore, $\cL_\alpha$ is trivial. The claim then follows from \cref{thm:DQDTanalytic}.
\end{proof}

\section{Quantum differential operators}

\subsection{Quasi-Poisson structures}

Let $G$ be an affine algebraic group with Lie algebra $\fg$ and an element $\phi\in\wedge^3(\fg)^G$. Recall from \cite{AKSM} the following notion.

\begin{defn}
A \defterm{quasi-Poisson $G_\phi$-space} is a smooth scheme $X$ equipped with a $G$-action and a bivector $\pi$ which is $G$-invariant and which satisfies
\[[\pi, \pi] = a(\phi),\]
where $a\colon \fg\rightarrow \Gamma(X, \T_X)$ is the infinitesimal action map. It is \defterm{nondegenerate} if the map
\[a\oplus \pi^\sharp\colon \fg\oplus \T^*_X\longrightarrow \T_X\]
is surjective.
\end{defn}

We have the following notion of coisotropic subgroups of quasi-Poisson groups (see e.g. \cite[Section 2.3]{SafronovPoissonLie}).

\begin{defn}
Let $(G, \phi)$ be as above. A closed subgroup $H\subset G$ with Lie algebra $\fh$ is \defterm{quasi-coisotropic} if the image of $\phi$ under $\wedge^3(\fg)^G\rightarrow \wedge^3(\fg/\fh)^H$ is zero.
\end{defn}

This notion allows us to define coisotropic subschemes in quasi-Poisson geometry.

\begin{defn}
Let $(G, \phi)$ be as above, $(X, \pi_\phi)$ a quasi-Poisson $G_\phi$-space and $H\subset G_\phi$ a quasi-coisotropic subgroup. A \defterm{quasi-coisotropic $H$-space} is a closed subscheme $C\subset X$ such that the $G$-action on $X$ restricts to an $H$-action on $C$ and such that the image of $\pi|_C$ under $\Gamma(C, \wedge^2 \T_X|_C)\rightarrow \Gamma(C, \wedge^2 \rN_{C/X})$ is zero.
\end{defn}

Let us explain a connection between quasi-Poisson and ordinary Poisson structures. Let $t\in\wedge^2(\fg)$ be an element (known as a \defterm{classical twist}) satisfying
\[[t, t] = -\phi.\]
Then $\pi_{\Sk} = t^L - t^R$ (the difference between the left-invariant and right-invariant extensions of $t$) defines a Poisson-Lie structure on $G$ known as the Sklyanin Poisson structure. If $(X, \pi)$ is a quasi-Poisson $G_\phi$-space, then
\[\pi' = \pi - a(t)\]
defines a Poisson structure on $X$ which makes it into a Poisson $(G, \pi_{Sk})$-space.

\begin{lm}\label{lm:quasicoisotropic}
Let $(G, \phi)$ be as above, $(X, \pi)$ a quasi-Poisson $G_\phi$-space, $H\subset G_\phi$ a quasi-coisotropic subgroup and $C$ a quasi-coisotropic $H$-space. Let $t\in\wedge^2(\fg)$ be a classical twist whose image in $\wedge^2(\fg/\fh)$ is zero. Then:
\begin{enumerate}
    \item $H\subset (G, \pi_{\Sk})$ is coisotropic.
    \item $C\subset (X, \pi')$ is coisotropic.
\end{enumerate}
\end{lm}
\begin{proof}
Since the left and right $G$-actions on itself restrict to the left and right $H$-actions on itself, we get a morphism of short exact sequences
\[
\xymatrix{
0 \ar[r] & \fh\oplus \fh \ar[r] \ar[d] & \fg\oplus \fg \ar[r] \ar[d] & \fg/\fh\oplus \fg/\fh \ar[r] \ar[d] & 0 \\
0 \ar[r] & \Gamma(H, \T_H) \ar[r] & \Gamma(H, \T_G|_H) \ar[r] & \Gamma(H, \rN_{H/G}) \ar[r] & 0 \\
}
\]
where the vertical maps are given by infinitesimal left and right actions. Therefore, the image of $\pi_{\Sk}|_H$ in $\Gamma(H, \wedge^2 \rN_{H/G})$ is given by $\overline{t}^L - \overline{t}^R$, where $\overline{t}\in\wedge^2(\fg/\fh)$ is the image of $t$ under $\wedge^2(\fg)\rightarrow \wedge^2(\fg/\fh)$. Since $\overline{t}$ is assumed to be zero, we get the first statement.

The second claim is proven analogously using the morphism of short exact sequences
\[
\xymatrix{
0 \ar[r] & \fh \ar[r] \ar[d] & \fg \ar[r] \ar[d] & \fg/\fh \ar[r] \ar[d] & 0 \\
0 \ar[r] & \Gamma(C, \T_C) \ar[r] & \Gamma(C, \T_X|_C) \ar[r] & \Gamma(C, \rN_{C/X}) \ar[r] & 0 \\
}
\]
\end{proof}

We will also need to use a symplectic version of quasi-Poisson spaces introduced in \cite{AMM}. Choose a nondegenerate $G$-invariant symmetric bilinear form $(-, -)$ on $\fg$. Let $\theta,\overline{\theta}\in\Omega^1(G; \fg)$ be the left and right Maurer--Cartan forms and
\begin{equation}\label{eq:Cartan}
\eta = \frac{1}{12}(\theta, [\theta, \theta])
\end{equation}
the Cartan 3-form on $G$.

\begin{defn}\label{def:quasiHamiltonian}
A \defterm{quasi-Hamiltonian $G$-space} is a smooth scheme $X$ equipped with a $G$-action, a $G$-equivariant moment map $\mu\colon X\rightarrow G$ and a $G$-invariant two-form $\omega$ which satisfy the following properties:
\begin{enumerate}
    \item $\ddr \omega = \mu^* \eta$.
    \item For all $v\in\fg$ we have $\iota_{a(v)}\omega = \frac{1}{2}\mu^*(\theta + \overline{\theta}, v)$.
    \item For all $x\in X$ we have
    \[\ker\omega_x = \{a(v)\mid v\in\ker(\Ad_{\mu(x)}+1)\}.\]
\end{enumerate}
\end{defn}

Note that while $\omega$ is not closed, its restriction to the derived fiber $\mu^{-1}(1)$ is canonically closed since $\eta$ has a canonical trivialization after the pullback along the unit $\pt\rightarrow G$. We also have the following notion of Lagrangians in quasi-Hamiltonian geometry.

\begin{defn}
Let $(X, \mu, \omega)$ be a quasi-Hamiltonian $G$-space. A \defterm{quasi-Lagrangian $G$-subspace} is a smooth closed subvariety $L\subset X$ which is $G$-invariant and which satisfies the following properties:
\begin{enumerate}
    \item $L$ factors through $\mu^{-1}(1)\subset X$.
    \item $\omega|_L = 0$.
    \item $2\dim L = \dim X$.
\end{enumerate}
\end{defn}

We have the following connection between quasi-Hamiltonian geometry and shifted symplectic structures.

\begin{prop}\label{prop:quasiHamiltonianreduction}
Let $(X, \mu, \omega)$ be a quasi-Hamiltonian $G$-space.
\begin{enumerate}
    \item $[\mu^{-1}(1) / G]$ has a natural structure of a $0$-shifted symplectic stack.
    \item If $L\subset X$ is a quasi-Lagrangian $G$-subspace, then $[L/G]\rightarrow [\mu^{-1}(1) / G]$ has a unique $0$-shifted Lagrangian structure.
    \item If $L_1, L_2\subset X$ are quasi-Lagrangian $G$-subspaces, then
    \[[L_1/G]\times^\R_{[\mu^{-1}(1)/G]} [L_2/G]\longleftarrow L_1\times^\R_{\mu^{-1}(1)} L_2\longrightarrow L_1\times^\R_X L_2\]
    carries a canonical structure of a $(-1)$-shifted Lagrangian correspondence, where the $(-1)$-shifted symplectic structure on the left is given by the Lagrangian intersection of the $0$-shifted Lagrangian structures from (2) and the $(-1)$-shifted symplectic structure on the right is given by the difference of the two natural homotopies of $\omega$ restricted to $L_1$ and $L_2$.
\end{enumerate}
\end{prop}
\begin{proof}
It is shown in \cite{CalaqueLagrangian, SafronovCS} that there is a natural 1-shifted symplectic structure on $[G/G]$. Moreover, the two-form $\omega$ on $X$ defines a Lagrangian structure on $\mu\colon [X/G]\rightarrow [G/G]$. The inclusion of the unit $\B G\rightarrow [G/G]$ has a unique Lagrangian structure, so we obtain a $0$-shifted symplectic structure on the intersection
\[[\mu^{-1}(1) / G]\cong [X/G]\times^\R_{[G/G]} \B G,\]
which proves the first claim.

Since $L$ factors through $\mu^{-1}(1)\subset X$, we get a morphism
\[[L/G]\rightarrow [\mu^{-1}(1)/G].\]
The condition $\omega|_L = 0$ induces a natural isotropic structure on this morphism. Any two isotropic structures on this morphism differ by a closed two-form on $[L/G]$ of degree $-1$. Since $L$ is smooth, the space of such is zero. Nondegeneracy of this isotropic structure boils down to the fact that
\[0\longrightarrow \T_L\longrightarrow \T_X|_L\longrightarrow \T^*_L\longrightarrow 0\]
is an exact sequence. Since $\omega$ is nondegenerate on $\T_X|_L$, this condition is equivalent to $2\dim L = \dim X$, which proves the second claim.

To prove the third claim, it will be convenient to use the $(\infty, 2)$-category $\Lag_2^n$ constructed in \cite{CHS} whose objects are $n$-shifted symplectic stacks, 1-morphisms are Lagrangian correspondences and 2-morphisms are iterated Lagrangian correspondences. For instance, we have objects $\pt,[G/G]\in\Lag_2^1$, 1-morphisms $\B G,[X/G]\colon \pt\rightarrow [G/G]$ and 2-morphisms $[L_1/G],[L_2/G]$ between these 1-morphisms. Composing the two 2-morphisms using the diagram
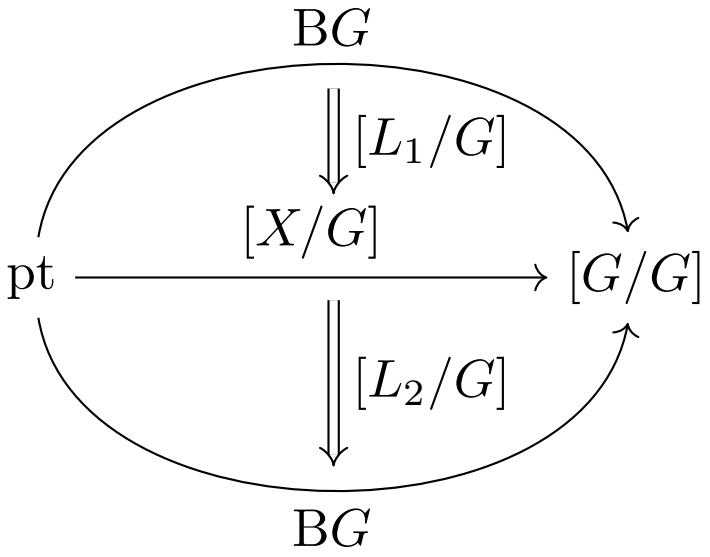
\[
\begin{tikzpicture}
  \node (A) at (0,0) {$\pt$};
  \node (B) at (4,0) {$[G/G]$};

  \draw[->] (A) to[bend left=80] node[above] {$\B G$} (B);
  \draw[->] (A) to node[above] {$[X/G]$} (B);
  \draw[->] (A) to[bend right=80] node[below] {$\B G$} (B);

  \draw[double, double equal sign distance, -Implies] (2,1.25) -- node[right] {$[L_1/G]$} (2,0.55);
  \draw[double, double equal sign distance, -Implies] (2,-0.15) -- node[right] {$[L_2/G]$} (2,-1.25);
\end{tikzpicture}
\]
we obtain a natural $(-1)$-shifted Lagrangian structure
\[[(L_1\times^\R_X L_2)/G]\longrightarrow \R\Loc_G(S^2),\]
where we consider the natural $0$-shifted symplectic structure on the Lagrangian intersection
\[\R\Loc_G(S^2) = \B G\times^\R_{[G/G]} \B G.\]
Let us explicitly identify $\R\Loc_G(S^2)$. First, recall from \cite[Section 2.2]{SafronovCS} the standard 1-shifted symplectic structure on $[\fg/G]\cong \T^*[1](\B G)$, where the isomorphism uses the nondegenerate pairing on $\fg$. Consider the formal exponential map
\[\exp\colon [\hat{\fg}/G]\longrightarrow [\hat{G}/G].\]
By \cite[Theorem 3.13]{ABM} (see also \cite[Lemma 3.3]{AMM}) there is a two-form $\varpi$ on $[\hat{\fg}/G]$ which witnesses the homotopy between the pullback 1-shifted symplectic structure from $[\hat{G}/G]$ and the 1-shifted symplectic structure on $[\hat{\fg}/G]$. Thus,
\[\R\Loc_G(S^2)\cong \B G\times^\R_{\T^*[1](\B G)}\B G\cong \T^*(\B G)\]
compatibly with the 0-shifted symplectic structure. In particular, we have the following $0$-shifted Lagrangian morphisms:
\begin{itemize}
    \item The zero section $\B G\rightarrow \T^*(\B G)$ which corresponds to the diagonal morphism $\B G\rightarrow \R\Loc_G(S^2)$.
    \item The cotangent fiber $\fg^*[-1]\rightarrow \T^*(\B G)$ which corresponds to the natural projection $\pt\times^\R_G \pt\rightarrow \R\Loc_G(S^2)$.
\end{itemize}
The intersection of the above $0$-shifted Lagrangian morphisms is isomorphic to the point, which carries a canonical $(-1)$-shifted Lagrangian morphism $\pt\rightarrow \pt$. Now consider the following diagram in $\Lag_2^0$:
\[
\begin{tikzpicture}
  \node (A) at (0,0) {$\pt$};
  \node (B) at (4,0) {$\R\Loc_G(S^2)$};
  \node (C) at (8, 0) {$\pt$};

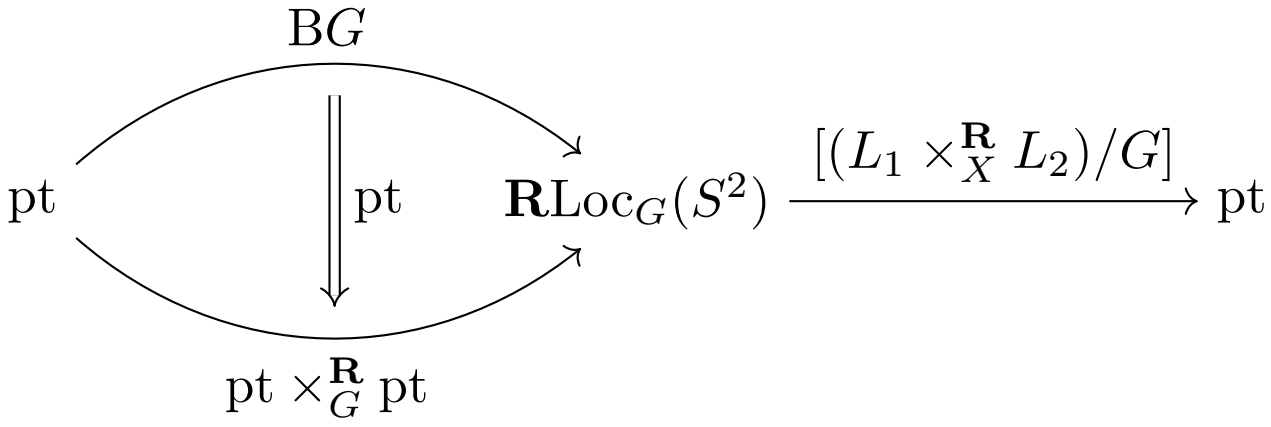
  \draw[->] (A) to[bend left=40] node[above] {$\B G$} (B);
  \draw[->] (A) to[bend right=40] node[below] {$\pt\times^\R_G \pt$} (B);
  \draw[->] (B) to node[above] {$[(L_1\times^\R_X L_2)/G]$} (C);

  \draw[double, double equal sign distance, -Implies] (2,0.7) -- node[right] {$\pt$} (2,-0.7);
\end{tikzpicture}
\]
Considering the whiskering, we obtain the $(-1)$-shifted Lagrangian correspondence
\[[L_1/G]\times^\R_{[\mu^{-1}(1)/G]} [L_2/G]\longleftarrow L_1\times^\R_{\mu^{-1}(1)} L_2\longrightarrow L_1\times^\R_X L_2\]
\end{proof}

Let us also recall a connection between quasi-Hamiltonian geometry and quasi-Poisson structures. Denote by $c_G\in\Sym^2(\fg)^G$ the inverse of the pairing $(-, -)$ on $\fg$ and by $\phi\in\wedge^3(\fg)^G$ the image of $-\frac{1}{3}[(c_G)_{12}, (c_G)_{23}]$ under the projection $\fg^{\otimes 3}\rightarrow \wedge^3(\fg)$. Explicitly, if $\{e_i\}$ is a basis of $\fg$ with $[e_i, e_j] = \sum_k f^k_{ij} e_k$ and $c_G = \frac{1}{2}\sum_{i, j} c^{ij} e_i\otimes e_j$, then
\[\phi = \frac{1}{12}\sum_{i,j,k,l,m} c^{ij}c^{kl}f^m_{jk} e_m\wedge e_i\wedge e_l.\]

\begin{prop}\label{prop:AKSMinversion}
Let $(X, \mu, \omega)$ be a quasi-Hamiltonian $G$-space. Then:
\begin{enumerate}
    \item There is a unique nondegenerate quasi-Poisson $G_\phi$-structure $\pi$ on $X$ which satisfies
    \begin{equation}\label{eq:AKSZcompatibility}
    \pi^\sharp(\iota_v \omega) = v - \frac{1}{4}\sum_{i,j} c^{ij}a(e_i) \iota_v\mu^*(\theta-\overline{\theta}, e_j).
    \end{equation}
    \item If $L\subset X$ is a quasi-Lagrangian $G$-subspace with respect to $\omega$, then it is a quasi-coisotropic $G$-subspace with respect to $\pi$.
\end{enumerate}
\end{prop}
\begin{proof}
The first statement is \cite[Theorem 10.3]{AKSM}, so it remains to prove the second statement. Now suppose $L\subset X$ is a quasi-Lagrangian $G$-subspace. In particular, $\omega^\sharp\colon \T_L\rightarrow \rN^*_{L/X}$ is an isomorphism. Therefore, \eqref{eq:AKSZcompatibility} implies that $\pi^\sharp\colon \rN^*_{L/X}\rightarrow \T_X|_L$ factors through $\T_L\subset \T_X|_L$.
\end{proof}

\subsection{Poisson structures on the double}\label{sect:Poissondouble}

From now on we fix a connected reductive group $G$ together with a choice of a Borel subgroup $B\subset G$ as well as a maximal torus $T\subset B$ and a choice of a nondegenerate $G$-invariant symmetric bilinear form $(-, -)$ on $\fg$. In particular, we have a canonical choice of the opposite Borel $B_-\subset G$. We denote by $\fg, \fb, \ft$ the Lie algebras of $G,B,T$. Let $r_G$ be the standard classical $r$-matrix on $\fg$ whose symmetric part is $c_G$ (see \cite[Section 2]{GaJS}). Let
\[t_G = \frac{r_G - c_G}{2},\]
so that
\[[t_G, t_G] = -\phi.\]

Denote by $v^L, v^R$ the left-invariant and right-invariant vector fields generated by $v\in\fg$. Then the bivector
\[\pi_{\STS, \phi} = \frac{1}{2} \sum_{i, j} c^{ij}_G e^R_i\wedge e^L_j\]
on $G$ defines the structure of a quasi-Poisson $G_\phi$-space on $G$, where we consider the conjugation action (see \cite[Proposition 3.1]{AKSM}). For an integer $g$ applying the fusion operation from \cite[Section 5]{AKSM} to $(G, \pi_{\STS, \phi})$ we obtain a bivector $\pi_{\STS, \phi, g}$ which defines the structure of a quasi-Poisson $G_\phi$-space on $G^g$. Twisting $\pi_{\STS, \phi, g}$ by $t_G$ we obtain a Poisson structure $\pi_{\STS, g}$ on $G^g$. It has the following explicit description. Let
\begin{equation}\label{eq:psi}
\psi = \frac{1}{2}\sum_{i, j} r^{ij}_G e_i^1\wedge e_j^2\in\wedge^2(\fg\oplus \fg).
\end{equation}
Then
\begin{equation}\label{eq:STSfusion}
\pi_{\STS, g} = \sum_{i=1}^g \pi^i_{\STS} - \sum_{i<j} \psi^{ij},
\end{equation}
where $\pi^i_{\STS}$ is $\pi_{\STS}$ on the $i$-th factor and $\psi^{ij}$ is the image of $\psi$ with respect to the action on the $i$-th and $j$-th factors.

\begin{lm}\label{lm:STSisotropy}
The Poisson structure $\pi_{\STS, g}$ vanishes at the unit $1\in G^g$ and its isotropy Lie algebra is
\[\T^*_{G^g, 1}\cong \fg^{\oplus g}.\]
\end{lm}
\begin{proof}
Since conjugation preserves the unit $1\in G^g$, twisting by $t_G$ does not change the isotropy Lie algebra. Therefore, it is sufficient to compute the linearization of $\pi_{\STS, \phi, g}$ at the unit $1\in G^g$. For the same reason, the bivector defining fusion in \cite[Proposition 5.1]{AKSM} vanishes to the second order. Therefore,
\[\T^*_{G^g, 1}\cong (\T^*_{G, 1})^{\oplus g}.\]
It remains to compute the linearization of $\pi_{\STS, \phi}$ at the unit. Under the formal exponential map $\exp\colon \widehat{\fg}\rightarrow \widehat{G}$ the vector fields $v^L, v^R$ on $\widehat{G}$ (for $v\in\fg$) pull back to the vector fields
\[v^L = v + \frac{1}{2}[x, v] + \dots, \qquad v^R = v - \frac{1}{2}[x, v] + \dots\]
on $\widehat{\fg}$, where we trivialize the tangent bundle of $\fg$ using the vector space structure and where we omit terms which are at least quadratic in $x\in\widehat{\fg}$. Therefore, the linearization of $\pi_{\STS, \phi}$ at the unit is the map $\fg\rightarrow \wedge^2\fg$ given by
\[x\mapsto \frac{1}{2}\sum_{i, j} c^{ij}_G e_i\wedge [x, e_j].\]
Applying the isomorphism $\fg\cong \fg^*$ determined by the bilinear form $(-, -)$ this expression goes to the standard Lie bracket on $\fg$.
\end{proof}

\begin{defn}
Let $G$ be a connected reductive group. A \defterm{Haar volume form} is a $G$-biinvariant volume form on $G$.
\end{defn}

Consider the scheme $\bD(G) = G\times G$ equipped with a $G$-action given by simultaneous conjugation on both factors. We have the following geometric structures on $\bD(G)$:
\begin{enumerate}
    \item A moment map
    \[\mu\colon \bD(G)\longrightarrow G\]
    given by $\mu(x, y) = xyx^{-1}y^{-1}$.
    \item A 2-form
    \[\omega^{\AMM}_{\bD(G)} = -\frac{1}{2}(x^* \theta, y^*\overline{\theta}) - \frac{1}{2}(x^*\overline{\theta}, y^*\theta) - \frac{1}{2}((xy)^*\theta, (x^{-1}y^{-1})^*\overline{\theta})\]
    which, together with the moment map $\mu$, defines the structure of a quasi-Hamiltonian $G$-space on $\bD(G)$ (see \cite[Example 6.1]{AMM}).
    \item Let $\pi_{\bD(G), \phi}$ be the nondegenerate quasi-Poisson $G_\phi$-structure obtained from $\omega^{\AMM}_{\bD(G)}$ via \cref{prop:AKSMinversion} (see \cite[Example 5.4]{AKSM}).
    \item Let $\pi_{\bD(G)} = \pi_{\bD(G), \phi} - a(t_G)$ be the twist of $\pi_{\bD(G), \phi}$ with respect to $t_G$, which defines the structure of a Poisson $G$-space on $\bD(G)$. This is precisely the Poisson structure defined in \cite[Proposition 6]{STS}.
    \item The choice of a Haar volume form $\vol_G$ on $G$ induces the product volume form $\vol_{\bD(G)}$ on $\bD(G)$.
\end{enumerate}

\begin{example}
Let $G=T=\Gm$ and denote the coordinates on $\bD(\Gm)=\Gm\times \Gm$ as $(x, y)$. In this case $\bD(\Gm)$ is symplectic and the Poisson structure $\pi_{\bD(\Gm)}$ has the associated bracket
\[\{x, y\} = xy.\]
\end{example}

For a natural number $g$ we also get the following induced geometric structures on $\bD(G)^g$:
\begin{enumerate}
    \item A moment map
    \[\mu_g\colon \bD(G)^g\longrightarrow G\]
    given by
    \begin{equation}\label{eq:momentmap}
    \mu_g(x_1, y_1, \dots, x_g, y_g) = \prod_{i=1}^g x_iy_ix_i^{-1}y_i^{-1}.
    \end{equation}
    Note that for any isogeny $\pi\colon \tilde{G}\rightarrow G$ we may canonically lift $\mu_g$ to a map
    \[\tilde{\mu}_g\colon \bD(G)^g\longrightarrow \tilde{G}\]
    so that $\bD(\tilde{G})^g\rightarrow \bD(G)^g\xrightarrow{\tilde{\mu}_g} \tilde{G}$ is the moment map for $\tilde{G}$.
    \item Applying the fusion operation from \cite[Section 6]{AMM} to $(\bD(G), \mu, \omega^{\AMM}_{\bD(G)})$ we obtain a two-form $\omega^{\AMM}_{\bD(G), g}$ which defines the structure of a quasi-Hamiltonian $G$-space on $\bD(G)^g$.
    \item Applying the fusion operation from \cite[Section 5]{AKSM} to $(\bD(G), \pi_{\bD(G), \phi})$ we obtain a bivector $\pi_{\bD(G), \phi, g}$ which defines the structure of a quasi-Poisson $G_\phi$-space on $\bD(G)^g$.
    \item Twisting $\pi_{\bD(G), \phi, g}$ by $t_G$ we obtain a Poisson structure $\pi_{\bD(G), g}$ on $\bD(G)^g$. Explicitly, it is given by
    \begin{equation}
    \pi_{\bD(G), g} = \sum_{i=1}^g \pi^i_{\bD(G)} - \sum_{i<j} \psi^{ij},
    \end{equation}
    where $\pi^i_{\bD(G)}$ is $\pi_{\bD(G)}$ on the $i$-th factor and $\psi^{ij}$ is the image of $\psi$ defined in \eqref{eq:psi} with respect to the action on the $i$-th and $j$-th factors.
    \item The choice of a Haar volume form $\vol_G$ on $G$ induces the product volume form $\vol_{\bD(G)^g}$ on $\bD(G)^g$.
\end{enumerate}

Let $G^\circ\subset G$ be the open subset $B B_-\subset G$ (a translate of the big Bruhat cell), so that the multiplication map
\begin{equation}\label{eq:Gaussdecomposition}
N\times T\times N_-\longrightarrow G^\circ
\end{equation}
is an isomorphism. Consider the weight
\[2\rho = \sum_{\alpha\in \Phi_+} \alpha\colon T\rightarrow \Gm\]
given by the sum of positive roots. We have the following well-known fact.

\begin{lm}\label{lm:rho}
The weight $2\rho\colon T\rightarrow \Gm$ admits a square root $\rho\colon T\rightarrow \Gm$ if, and only if, the adjoint representation $G\rightarrow \SO(\fg)$ factors through $\Spin(\fg)$.
\end{lm}
\begin{proof}
The obstruction to the existence of a spin structure is a class in $\rH^2(\B G; \mu_2)$. Since the restriction map
\[\rH^2(\B G; \mu_2)\longrightarrow \rH^2(\B T; \mu_2)\]
is injective, $\fg$ admits a spin structure as a $G$-representation if, and only if, $\fg$ admits a spin structure as a $T$-representation. Let $\fn\subset \fb$ be the Lie algebra of the unipotent radical of $B$. Decompose
\[\fg = \ft\oplus (\fn\oplus \fn^*)\]
as a $T$-representation, where the symmetric bilinear pairing on $\ft$ is obtained by a restriction from the pairing on $\fg$ and the pairing on $\fn\oplus \fn^*$ is hyperbolic.

The summand $\ft$ always admits a spin structure as the ground field $\C$ is algebraically closed. The hyperbolic summand $\fn\oplus \fn_-\cong \fn\oplus \fn^*$ admits a spin structure if, and only if, $\det(\fn)$ as a $T$-representation admits a square root. But $\det(\fn)$ is a $T$-representation of weight $2\rho$.
\end{proof}

\begin{remark}
It is well-known that if the derived subgroup of $G$ is simply-connected, then $\rho$ is a weight for $T$.
\end{remark}

\begin{prop}\label{prop:AMMGausstwist}
We have the following:
\begin{enumerate}
    \item The Poisson bivector $\pi_{\bD(G), g}$ is nondegenerate on the open subset
    \[S_{G, g}=\mu_g^{-1}(G^\circ)\subset \bD(G)^g.\]
    \item The underlying symplectic structure on $S_{G, g}$ is given by
    \[\omega_{G, g} = \omega^{\AMM}_{\bD(G), g}|_{S_{G, g}} - \mu_g^* \omega_{G^\circ}\]
    for a two-form $\omega_{G^\circ}$ on $G^\circ$ satisfying $\ddr \omega_{G^\circ} = \eta|_{G^\circ}$.
    \item Let $\pi\colon \tilde{G}\rightarrow G$ be an isogeny such that $\rho$ is a weight for the maximal torus $\tilde{T}\subset \tilde{G}$. Then there is a Haar volume form $\vol_G$ on $G$, such that
    \[\frac{\omega_{G, g}^{(g\dim G)}}{(g\dim G)!}\tilde{\mu}_g^*\rho = \vol_{\bD(G)^g}|_{S_{G, g}}.\]
\end{enumerate}
\end{prop}
\begin{proof}
Let $X = \bD(G)^g$ and $X^\circ = S_{G, g}$. The first statement follows from \cite[Theorem 2.14, Proposition 4.3]{GaJS}.

To prove the formula for $\omega_{G, g}$, we will use the correspondence between quasi-Hamiltonian and Dirac structures described in \cite{BC1,ABM,BC2}. Consider the vector bundle $\T_G\oplus \T^*_G$ equipped with the $\eta$-twisted Courant bracket, where $\eta$ is the Cartan 3-form \eqref{eq:Cartan}. Let $E_G\subset \T_G\oplus \T^*_G$ be the Cartan--Dirac structure and $F_G\subset \T_G\oplus \T^*_G$ its antidiagonal splitting, see \cite[Section 3.3]{ABM} for more details. By \cite[Theorem 5.2]{ABM}, given a quasi-Hamiltonian $G$-space $(X, \mu_g, \omega^{\AMM}_{\bD(G), g})$ we get a strong Dirac morphism
\[(\mu_g, \omega^{\AMM}_{\bD(G), g})\colon (X, \T_X)\longrightarrow (G, E_G),\]
where $\T_X\subset \T_X\oplus \T^*_X$ embedded as $v\mapsto (v, 0)$ is the standard Dirac structure. Let $\hat{F}_G\subset \T_G\oplus \T^*_G$ be the Gauss--Dirac structure described in \cite[Section 3.6]{ABM}. Using \cite[Equation (14)]{ABM} a transitive Dirac structure $E\subset \T_X\oplus \T^*_X$ defines a 2-form $\omega_E$ and, given a Lagrangian splitting $E\oplus F$ of $\T_X\oplus \T^*_X$, we obtain a bivector $\wedge^2 E$ by \cite[Section 1.8]{ABM}. For instance, the Lagrangian splitting $(\T_X, \hat{F}_G\circ \Gamma_{(\mu_g, \omega^{\AMM}_{\bD(G), g})})$ of $\T_X\oplus \T^*_X$ defines the bivector $\pi_{\bD(G), g}$.

The Lie algebroid $\hat{F}_G$ is transitive on $G^\circ$ and the corresponding two-form $\omega_{G^\circ}$ on $G^\circ$ is computed in \cite[Proposition 3.15]{ABM}. Using \cite[Proposition 1.17]{ABM} we get
\[\omega_{G, g} = \omega^{\AMM}_{\bD(G), g}|_{S_{G, g}} - \mu_g^* \omega_{G^\circ},\]
which proves the second claim.

Now suppose $\pi\colon \tilde{G}\rightarrow G$ is an isogeny so that $\rho$ is a weight for the maximal torus $\tilde{T} = \pi^{-1}(T)\subset \tilde{G}$. Then the adjoint representation $\fg$ of $\tilde{G}$ admits a spin structure by \cref{lm:rho}. As described in \cite[Section 4]{ABM} we obtain pure spinors $\psi_G,\hat{\psi}_G$ defining Lagrangian subbundles $F_G, \hat{F}_G\subset \T_G\oplus \T^*_G$. Let $\mu_X$ be the volume form on $X$ obtained as the top component of
\[\exp(\omega^{\AMM}_{\bD(G), g})\wedge\tilde{\mu}_g^* \psi_G,\]
see \cite[Theorem 5.8]{ABM}. By \cite[Proposition 5.15 and Example 5.16]{ABM} there is a Haar volume form $\vol_G$ on $G$ such that
\[\mu_X = \vol_{\bD(G)^g}.\]
As explained in \cite[Section 5.3]{ABM} $\mu_X$ is also the top component of
\[\exp(\omega^{\AMM}_{\bD(G), g})\wedge \tilde{\mu}_g^* \hat{\psi}_G.\]
By \cite[Proposition 4.14]{ABM} we have
\[\hat{\psi}_G|_{\tilde{G}^\circ} = (\rho) \exp(-\omega_{G^\circ}).\]
Since $\pi^{-1}(G^\circ) = \tilde{G}^\circ$, we have $\tilde{\mu}_g^{-1}(\tilde{G}^\circ) = \mu_g^{-1}(G^\circ)$. Therefore, $\mu_X|_{S_{G, g}}$ is the top component of
\[(\tilde{\mu}_g^* \rho)\exp(\omega^{\AMM}_{\bD(G), g} - \mu_g^* \omega_{G^\circ}) = (\tilde{\mu}_g^* \rho)\exp(\omega_{G, g}).\]
\end{proof}

\begin{cor}\label{cor:symplecticHaarDG}
The ratio of the symplectic volume form $\frac{\omega_{G, g}^{(g\dim G)}}{(g\dim G)!}$ on $S_{G, g}$ to a Haar volume form on $S_{G, g}\subset G^{2g}$ admits a square root on the formal completion $\widehat{S_{G, g}}_{\mu_g^{-1}(1)}$.
\end{cor}
\begin{proof}
Since $\C$ is algebraically closed, the ratio of any two Haar volume forms on $G^{2g}$ is a square of a function. The claim then follows from \cref{prop:AMMGausstwist}(3): the ratio is given by a pullback of an invertible function on $\widehat{G}_1$ which admits a square root since $\C$ is algebraically closed.
\end{proof}

Since the image of $B^{2g}\subset G^{2g}$ under $\mu_g$ lies in $B\subset G^\circ$, we obtain a correspondence
\[
\xymatrix{
& B^{2g} \ar[dl] \ar[dr] & \\
S_{T, g} && S_{G, g}.
}
\]

Let $(-, -)$ be the unique nondegenerate symmetric bilinear form on $\ft$ such that the two symmetric bilinear pairings on $\fb$ restricted from $\fg$ and $\ft$ coincide (for the existence and uniqueness see \cite[Proposition 3.1]{SafronovImplosion}). Let $c_T\in\Sym^2(\ft)$ be the inverse of the pairing on $\ft$.

\begin{prop}
The subset $B^{2g}\subset S_{G, g}\times S_{T, g}$ is Lagrangian with respect to the Poisson structure $\pi_{\bD(G), g}\boxplus (-\pi_{\bD(T), g})$.
\end{prop}
\begin{proof}
Since $2\dim B = \dim G + \dim T$, it is enough to show that $B^{2g}\subset S_{G, g}\times S_{T, g}$ is coisotropic. The image of $c_G\boxplus (-c_T)$ under $\Sym^2(\fg\oplus \ft)\rightarrow \Sym^2((\fg\oplus \ft) / \fb)$ is zero. Thus, $B\subset G_{\phi}\times T$ is a quasi-coisotropic subgroup. Moreover, the image of the twist $t_G$ under $\wedge^2(\fg)\rightarrow \wedge^2(\fg/\fb)$ is zero, so by \cref{lm:quasicoisotropic} we have to show that $B^{2g}\subset \bD(G)^g\times \bD(T)^g$ is a quasi-coisotropic $B$-space. The explicit formula for the quasi-Poisson structure on $\bD(G)$ from \cite[Proposition 5.1 and Example 5.3]{AKSM} is
\[\pi_{\bD(G), \phi} = \sum_{a,b} c^{ab} \left(e_a^{1, L}\wedge e_b^{2, R} + e_a^{1, R}\wedge e_b^{2, L} - e_a^{1, \ad}\wedge e_b^{2, \ad}\right),\]
where the superscripts denote the vector field on the appropriate factor given by the left, right or the adjoint action. Therefore, the fact that $B^{2g}\subset \bD(G)^g\times \bD(T)^g$ is quasi-coisotropic follows from the fact that $\fb\subset \fg\oplus \ft$ is Lagrangian.
\end{proof}

\subsection{Bar categories}

We will use a categorical approach to construct antiinvolutive DQ algebras. Let us recall the notion of a bar category from \cite[Definition 2.1]{BeggsMajid} (all bar categories are implicitly assumed to be strong in the sense of Beggs and Majid). For a monoidal category $\cC$ we denote by $\cC^{\mop}$ the same category with the opposite monoidal structure.

\begin{defn}
Let $R$ be a commutative ring equipped with an involution. A \defterm{bar category} is given by the following data:
\begin{enumerate}
    \item An $R$-linear monoidal category $\cC$ equipped with an $R$-semilinear functor $\cC\rightarrow \cC$ written as $x\mapsto \overline{x}$.
    \item A natural isomorphism $\bb_x\colon x\rightarrow \overline{\overline{x}}$ for $x\in\cC$.
    \item An isomorphism $\mathrm{bu}\colon \bu_\cC\rightarrow \overline{\bu_\cC}$.
    \item A natural isomorphism $\Upsilon_{x, y}\colon \overline{x}\otimes \overline{y}\rightarrow \overline{y\otimes x}$.
\end{enumerate}
These are required to satisfy the following axioms:
\begin{enumerate}
    \item The bar involution together with the isomorphisms $(\Upsilon,\mathrm{bu})$ assembles into a monoidal functor $\psi\colon \cC\rightarrow \cC^{\mop}$.
    \item The natural isomorphism $\bb$ defines a monoidal natural isomorphism $\psi^2\cong \id$.
    \item We have an equality $\overline{\bb_x} = \bb_{\overline{x}}\colon \overline{x}\rightarrow \overline{\overline{\overline{x}}}$.
\end{enumerate}
\end{defn}

\begin{remark}
There are natural $\Z/2\Z$-actions on the bicategory of monoidal $R$-linear categories given by passing to the opposite monoidal category and given by applying the involution on $R$. A bar structure on a monoidal category is a $\Z/2\Z$-fixed point with respect to the diagonal $\Z/2\Z$-action.
\end{remark}

There is also a natural notion of a bar structure on a (lax) monoidal functor.

\begin{defn}
Let $\cC$ and $\cD$ be bar categories. A (lax) \defterm{bar functor} $F\colon \cC\rightarrow \cD$ is a (lax) monoidal functor equipped with a monoidal natural isomorphism $\zeta_x\colon F(\overline{x})\rightarrow \overline{F(x)}$ such that the diagram
\[
\xymatrix@C=2cm{
F(x) \ar^{\bb_{F(x)}}[r] \ar^{F(\bb_x)}[d] & \overline{\overline{F(x)}} \\
F(\overline{\overline{x}}) \ar^{\zeta_{\overline{x}}}[r] & \overline{F(\overline{x})} \ar_{\overline{\zeta_x}}[u]
}
\]
commutes for all $x\in\cC$ and the diagram
\[
\xymatrix@C=2cm{
F(\overline{x})\otimes F(\overline{y}) \ar[r] \ar^{\zeta_x\otimes \zeta_y}[d] & F(\overline{x}\otimes \overline{y}) \ar^{F(\Upsilon_{x, y})}[r] & F(\overline{y\otimes x}) \ar^{\zeta_{y\otimes x}}[d] \\
\overline{F(x)} \otimes \overline{F(y)} \ar^{\Upsilon_{F(x), F(y)}}[r] & \overline{F(y)\otimes F(x)} \ar[r] & \overline{F(y\otimes x)}
}
\]
commutes for all $x,y\in\cC$.
\end{defn}

We will be interested in antiinvolutive algebras in bar categories.

\begin{defn}
Let $\cC$ be a bar category. A \defterm{$\ast$-algebra} is an algebra $(A, m, u)\in\cC$ equipped with an isomorphism $\ast\colon A\rightarrow \overline{A}$ satisfying the following properties:
\begin{enumerate}
    \item $\overline{\ast}\circ \ast = \bb_A$.
    \item The diagram
    \[
    \xymatrix{
    A\otimes A \ar^{m}[r] \ar^{\ast\otimes \ast}[d] & A \ar^{\ast}[dr] \\
    \overline{A}\otimes \overline{A} \ar_{\Upsilon}[r] & \overline{A\otimes A} \ar_{\overline{m}}[r] & \overline{A}
    }
    \]
    commutes.
    \item The diagram
    \[
    \xymatrix{
    \bu \ar^{\mathrm{bu}}[r] \ar^{u}[d] & \overline{\bu} \ar^{\overline{u}}[d] \\
    A \ar^{\ast}[r] & \overline{A}
    }
    \]
    commutes.
\end{enumerate}
\end{defn}

\begin{example}
The unit $\bu\in\cC$ in a bar category is a $\ast$-algebra.
\end{example}

\begin{example}
If $A\in\cC$ is a $\ast$-algebra and $F\colon \cC\rightarrow \cD$ is a lax bar functor, then $F(A)$ is a $\ast$-algebra.
\end{example}

Recall that if $\cC$ is a monoidal category and $A_1, A_2\in\cC$ are algebras equipped with a distributive law $\tau\colon A_2\otimes A_1\rightarrow A_1\otimes A_2$ satisfying natural axioms, then the tensor product $A_1\otimes A_2$ is equipped with an algebra structure.

\begin{prop}\label{prop:distributivestar}
Let $\cC$ be a bar category and $A_1, A_2\in\cC$ $\ast$-algebras. Consider a distributive law
\[\tau\colon A_2\otimes A_1\longrightarrow A_1\otimes A_2\]
endowing $A = A_1\otimes A_2$ with an algebra structure. Suppose the diagram
\[
\xymatrix{
A_2\otimes A_1 \ar^{\tau}[r] \ar^{\ast\otimes \ast}[d] & A_1\otimes A_2 \ar^{\ast\otimes \ast}[r] & \overline{A_1}\otimes \overline{A_2} \ar^{\Upsilon}[d] \\
\overline{A_2}\otimes \overline{A_1} \ar^{\Upsilon}[r] & \overline{A_1\otimes A_2} & \overline{A_2\otimes A_1} \ar_{\overline{\tau}}[l]
}
\]
commutes. Then the composite
\[A_1\otimes A_2\xrightarrow{\ast\otimes \ast} \overline{A_1}\otimes \overline{A_2}\xrightarrow{\Upsilon} \overline{A_2\otimes A_1} \xrightarrow{\overline{\tau}} \overline{A_1\otimes A_2}\]
defines a $\ast$-algebra structure on $A$.
\end{prop}
\begin{proof}
The proof is straightforward and we omit it.
\end{proof}

There is also the following compatibility between the braiding and the bar structure.

\begin{defn}
Let $\cC$ be a bar category. A braiding $\sigma$ on $\cC$ is \defterm{antireal} if the diagram
\[
\xymatrix@C=2cm{
\overline{x}\otimes \overline{y} \ar^{\sigma_{\overline{x}, \overline{y}}}[r] \ar^{\Upsilon}[d] & \overline{y}\otimes \overline{x}\ar^{\Upsilon}[d] \\
\overline{y\otimes x} \ar^-{\overline{\sigma_{x, y}}^{-1}}[r] & \overline{x\otimes y} 
}
\]
commutes for all $x,y\in\cC$. A balancing $\theta$ on a bar category $\cC$ equipped with an antireal braiding $\sigma$ is \defterm{antireal} if
\[\overline{\theta_{\overline{x}}} = \theta_x^{-1}\]
for all $x\in\cC$.
\end{defn}

\begin{example}
Suppose $\cC$ is a bar category equipped with an antireal braiding. Given two $\ast$-algebras $A_1, A_2\in\cC$, their braided tensor product $A_1\otimes A_2$ is again a $\ast$-algebra by \cref{prop:distributivestar}.
\end{example}

If $\cC$ is a bar category equipped with antireal braiding and balancing, then the bar structure defines an $R$-antilinear equivalence
\[\cC\longrightarrow \cC^{\sigma\op},\]
where $\cC^{\sigma\op}$ denotes the same monoidal category equipped with the opposite braiding and inverse balancing, where the monoidal structure is given by composing $\Upsilon$ and the braiding.

Recall from \cite{Walker,JohnsonFreyd,Cooke,GJS} that to an $R$-linear ribbon category $\cC$ we can associate the following structures:
\begin{itemize}
    \item For an oriented surface $\Sigma$ we have the $R$-linear \defterm{skein category} $\SkCat_\cC(\Sigma)$ which is functorial for embeddings of surfaces and comes with a distinguished object $\bu\in\SkCat_\cC(\Sigma)$. Its objects are given by $\cC$-labelings of $\Sigma$ and the $\Hom$ module is the module spanned by $\cC$-labeled ribbon graphs in $\Sigma\times [0, 1]$ ending on the given $\cC$-labelings on the two boundaries $\Sigma\times \{0\}$ and $\Sigma\times\{1\}$, modulo skein relations.
    \item Given an oriented surface $\Sigma$ together with an embedding $\overline{\bbD}\hookrightarrow \Sigma$ of a closed disk with $\Sigma^\ast = \Sigma\setminus \overline{\bbD}$ we have the \defterm{internal skein algebra}
    \[\SkAlgint_\cC(\Sigma^\ast)\in\Fun(\cC^{\op}, \Mod_R)\]
    given as follows. There is a natural embedding $i\colon \bbD\hookrightarrow \Sigma^\ast$ of the disk near the boundary which gives rise to a functor
    \[F\colon \cC\longrightarrow \SkCat_\cC(\Sigma).\]
    Then
    \[\SkAlgint_\cC(\Sigma^\ast)(V) = \Hom_{\SkCat_\cC(\Sigma^\ast)}(F(V), \bu),\]
    i.e. $\SkAlgint_\cC(\Sigma^\ast)(V)$ is given by $\cC$-labeled ribbon graphs in $\Sigma^\ast\times [0, 1]$ which end on $i(\bbD)\times \{0\}$ with label $V$, modulo skein relations.
\end{itemize}

Suppose that $\cC$ carries a bar structure, such that the braiding and balancing are antireal. Then we have the following:
\begin{itemize}
    \item There is an $R$-antilinear equivalence
    \begin{equation}\label{eq:SkCatantiinvolution}
    \SkCat_\cC(\Sigma)\longrightarrow \SkCat_\cC(\Sigma)^{\op}
    \end{equation}
    given on objects by sending disjoint disk embeddings $x_1, \dots, x_n\colon \bbD\hookrightarrow \Sigma$ labeled by $V_1, \dots, V_n$ to the same disk embeddings labeled by $\overline{V}^\vee_1, \dots, \overline{V}^\vee_n$ and on morphisms by sending a $\cC$-labeled ribbon graph in $\Sigma\times [0, 1]$ to its mirror reflection under $t\mapsto 1-t$, where $t$ is the coordinate on $[0, 1]$.
    \item There is an induced antiinvolution
    \begin{equation}\label{eq:SkAlgantiinvolution}
    \SkAlgint_\cC(\Sigma^\ast)\longrightarrow \overline{\SkAlgint_\cC(\Sigma^\ast)}
    \end{equation}
    in $\Fun(\cC^{\op}, \Mod_R)$ given, for every $V\in\cC$, by the morphism
    \[\SkAlgint_\cC(\Sigma^\ast)(V)\longrightarrow \SkAlgint_\cC(\Sigma^\ast)(\overline{V})\]
    which is given as follows:
    \begin{enumerate}
        \item Send a $\cC$-labeled ribbon graph in $\Sigma^\ast\times [0, 1]$ which ends on $i(\bbD)\times \{0\}$ to its image under $\Sigma^\ast\times [0, 1]\rightarrow \Sigma^\ast\times [0, 1]$ given by $(x, t)\mapsto (x, 1-t)$, so that it now ends on $i(\bbD)\times \{1\}$.
        \item Apply the bar structure to each strand.
        \item Slide it down along $i(\bbD)\times [0, 1]$, so that it now ends on $i(\bbD)\times \{0\}$.
    \end{enumerate}
\end{itemize}

\begin{remark}
Without a bar structure an analog of \eqref{eq:SkCatantiinvolution} is the equivalence $\SkCat_\cC(\overline{\Sigma})\rightarrow \SkCat_\cC(\Sigma)^{\op}$ from \cite[Lemma 2.4]{GJS}, where $\overline{\Sigma}$ is the same surface with the opposite orientation.
\end{remark}

\subsection{Quantum groups}\label{sect:quantumgroups}

In this section we work over the base ring $R=\C[\![\hbar]\!]$. We set $q=\exp(\hbar)$. As before, $G$ is a connected reductive group with chosen subgroups $T\subset B\subset G$. Let $\Lambda=\Hom(T, \Gm)$ be the weight lattice of $G$. Let $(-, -)$ be a nondegenerate $G$-invariant symmetric bilinear form on $\fg$; we denote by the same symbol the corresponding symmetric bilinear form on $\Lambda$. Choose an element $z\in\rZ(G)$ satisfying $z^2=1$.

Let $\Uh(\fg)$ and $\Uh(\fb)$ be the corresponding quantum groups defined over $R$ as in \cite[Chapter 6.5]{ChariPressley}. We denote by $\Rep_q(G)$ the category of representations of the quantum group over $R$: it is the category of $\Lambda$-graded $\hbar$-complete $R$-modules equipped with a compatible $\Uh(\fg)$-module structure. We denote by $\Rep^{\fd}_q(G)\subset \Rep_q(G)$ the full subcategory consisting of representations which are free of finite rank over $R$. The categories $\Rep_q(B)$ and $\Rep^{\fd}_q(B)$ are defined analogously. These categories have the following structures:
\begin{enumerate}
    \item $\Rep_q(G)$ and $\Rep_q(B)$ have a tensor structure given by the completed tensor product over $R$. We denote by $\bu\in\Rep_q(G), \Rep_q(B)$ the trivial one-dimensional representation.
    \item $\Rep_q(G)$ has a braiding determined by the universal $R$-matrix as in \cite[Chapter 8.3C]{ChariPressley} and \cite[Chapter 32]{Lusztig}. For $V, W\in\Rep_q(G)$ we denote the braiding by
    \[\sigma_{V, W}\colon V\otimes W\xrightarrow{\sim} W\otimes V\]
    and it satisfies the property that at $\hbar=0$ it is given by the usual swap. Explicitly, it is given by $\sigma = \Theta \circ \Pi\circ \flip$, where $\flip\colon V\otimes W\rightarrow W\otimes V$ is the tensor flip, $\Pi(w\otimes v) = q^{-(\lambda, \mu)} w\otimes v$ for $w\in W$ of weight $\mu$ and $v\in V$ of weight $\lambda$ and $\Theta$ is the quasi $R$-matrix.
    \item $\Rep_q(G)$ has a balancing $\theta_V\colon V\rightarrow V$ uniquely determined by the condition that modulo $\hbar$ it is the action of $z$. In particular, $\Rep^{\fd}_q(G)$ is a ribbon category.
    \item The objects of $\Rep_q(B)$ carry half-braidings with respect to objects of $\Rep_q(G)$. Namely, considering the same universal $R$-matrix, for $V\in\Rep_q(B)$ and $W\in\Rep_q(G)$ we have a half-braiding $\sigma_{V, W}\colon V\otimes W\xrightarrow{\sim} W\otimes V$ compatible with the braiding on $\Rep_q(G)$.
\end{enumerate}

Let $\Mod^{\cpl}_R$ be the category of $\hbar$-complete $R$-modules. Then we may identify
\[\Rep_q(G)\cong \Fun_{\Mod^{\cpl}_R}(\Rep^{\fd}_q(G), \Mod^{\cpl}_R),\]
so $\Rep_q(G)$ is a locally presentable $\Mod^{\cpl}_R$-enriched category in the sense of \cite[Section 3.3]{KKMP}. We denote by $\otimes$ the tensor product of locally presentable $\Mod^{\cpl}_R$-enriched categories. Let
\[T\colon \Rep_q(G)\otimes \Rep_q(G)\longrightarrow \Rep_q(G)\]
be the tensor product functor which admits a right adjoint
\[T^\rR\colon \Rep_q(G)\longrightarrow \Rep_q(G)\otimes \Rep_q(G)\]
given by the coend
\[T^\rR(x) = \int^{V\in\Rep^{\fd}_q(G)} (x\otimes V^\vee)\boxtimes V.\]
We denote
\[\cO_q(G) = TT^\rR(\bu)\in\Rep_q(G)\]
the quantized algebra of functions and similarly for $\cO_q(B)\in\Rep_q(B)$. In particular, for $V\in\Rep^{\fd}_q(G)$ there are morphisms $\pi_V\colon V^\vee\otimes V\rightarrow \cO_q(G)$. We denote by $\epsilon\colon \cO_q(G)\rightarrow \bu$ the augmentation given by the counit $TT^\rR\rightarrow \id$.

Let
\[\cO_q(G^g) = \cO_q(G)^{\otimes g}\in\Rep_q(G)\]
equipped with the algebra structure defined using the braiding on $\Rep_q(G)$.

\begin{prop}\label{prop:OqGfree}
We have the following facts:
\begin{enumerate}
    \item The algebra $\cO_q(G^g)$ is a deformation quantization of the Poisson variety $(G^g, \pi_{\STS, g})$.
    \item The $\C[\![\hbar]\!]$-module $\cO_q(B)$ is topologically free.
\end{enumerate}
\end{prop}
\begin{proof}
For $g=1$ the first claim is shown in \cite[Proposition 5.1]{DoninMudrov} and for any $g$ it is shown in \cite[Theorem 7.3]{BZBJ}.

Consider the forgetful functors $\Rep_q(B)\xrightarrow{\oblv_B^T} \Rep_q(T)\xrightarrow{\oblv_T} \Mod^{\cpl}_{\C[\![\hbar]\!]}$. Then
\[\cO_q(B)\cong (\oblv_T\circ\oblv_B^T\circ (\oblv_B^T)^{\rR}\circ \oblv_T^{\rR})(\C[\![\hbar]\!]).\]
The object $\oblv^\rR_T(\C[\![\hbar]\!])\cong \cO_q(T)\in\Rep_q(T)$ is topologically free. Thus, the claim follows from the fact that the right adjoint $(\oblv_B^T)^{\rR}$ preserves topologically free modules. By \cite[Lemma 4.3.5]{GaitsgoryKL} we have
\[(\oblv_B^T)^{\rR}(V)\cong V\otimes (\Uh(\fn))^\vee,\]
where $(\Uh(\fn))^\vee$ is the graded dual taken in $\Rep_q(T)$. By the PBW theorem for $\Uh(\fn)$ (see \cite[Chapter 14]{Lusztig}), the graded components of $\Uh(\fn)$ are free of finite rank over $\C[\![\hbar]\!]$. Therefore, $(\oblv_B^T)^{\rR}(V)$ is topologically free if $V$ is.
\end{proof}

The functor $T$ admits a natural monoidal structure with
\[(x_1\otimes x_2)\otimes (y_1\otimes y_2)\cong T(x_1\boxtimes x_2)\otimes T(y_1\boxtimes y_2) \longrightarrow T((x_1\boxtimes x_2)\otimes (y_1\boxtimes y_2))\cong (x_1\otimes y_1)\otimes (x_2\otimes y_2)\]
given by the braiding $\sigma_{x_2, y_1}\colon x_2\otimes y_1\rightarrow y_1\otimes x_2$. Then $T^\rR$ inherits a lax monoidal structure and hence $\cO_q(G)$ is an algebra. Explicitly, the algebra structure is given on the coend components $V_1,V_2\in\Rep^{\fd}_q(G)$ by
\[V_1^\vee\otimes V_1\otimes V_2^\vee\otimes V_2\xrightarrow{\sigma_{V_1^\vee\otimes V_1, V_2^\vee}\otimes \id} V_2^\vee\otimes V_1^\vee\otimes V_1\otimes V_2 \cong (V_1\otimes V_2)^\vee\otimes V_1\otimes V_2\xrightarrow{\pi_{V_1\otimes V_2}} \cO_q(G)\]
and unit given by $\pi_\bu$. We illustrate the multiplication in \cref{fig:OGmultiplication}, where the diagram is read from bottom to top. The same formulas for $V_1\in\Rep^{\fd}_q(B)$ define a right $\cO_q(G)$-module structure on $\cO_q(B)$. The augmentation $\epsilon$ is given on the coend component $V\in\Rep^{\fd}_q(G)$ by
\[V^\vee\otimes V\xrightarrow{\ev} \bu.\]

\begin{figure}[h]
\begin{center}
\begin{tikzpicture}[thick]
\pic[braid/.cd, crossing convention=under,number of strands=4,name=a] at (0, 0) {braid={s_1s_2}};
\node[anchor=north] at (a-2-e) {$V_1^\vee$};
\node[anchor=north] at (a-3-e) {$V_1$};
\node[anchor=north] at (a-1-e) {$V_2^\vee$};
\node[anchor=north] at (a-4-e) {$V_2$};
\draw[-{Latex[length=2mm]}] ($(a-1-e)+(0,0.15)$) -- ($(a-1-e)+(0,0.10)$);
\draw[-{Latex[length=2mm]}] ($(a-2-e)+(0,0.15)$) -- ($(a-2-e)+(0,0.10)$);
\draw[-{Latex[length=2mm]}] ($(a-3-e)+(0,0.30)$) -- ($(a-3-e)+(0,0.35)$);
\draw[-{Latex[length=2mm]}] ($(a-4-e)+(0,0.30)$) -- ($(a-4-e)+(0,0.35)$);
\end{tikzpicture}
\end{center}
\caption{Multiplication on $\cO_q(G)$.}
\label{fig:OGmultiplication}
\end{figure}

We will now define a bar structure on  $\Rep_q(G)$ using the bar involution as in \cite[Section 3.1.12]{Lusztig}, which is a $\C$-linear homomorphism $\Uh(\fg)\rightarrow \Uh(\fg)$ which satisfies
\[\overline{E_i} = E_i,\qquad \overline{F_i} = F_i,\qquad \overline{K_\mu} = K_{-\mu},\qquad \overline{\hbar} = -\hbar.\]
By construction the bar involution restricts to the identity modulo $\hbar=0$.

\begin{prop}
Consider the braided monoidal category $\Rep_q(G)$ defined previously.
\begin{enumerate}
    \item There is a bar structure on $\Rep_q(G)$ with the functor $V\in\Rep_q(G)\mapsto \overline{V}\in\Rep_q(G)$ given by twisting the $\Uh(\fg)$-action by the bar involution. With respect to this bar structure the braiding and the balancing are antireal.
    \item The functor $T\colon \Rep_q(G)\otimes \Rep_q(G)\rightarrow \Rep_q(G)$ is a bar functor, where the bar structure on $\Rep_q(G)\otimes \Rep_q(G)$ is given by $V\boxtimes W\mapsto \overline{V}\boxtimes \overline{W}$.
    \item The functor $T^\rR\colon \Rep_q(G)\rightarrow \Rep_q(G)\otimes \Rep_q(G)$ is a lax bar functor.
    \item The forgetful functor $\oblv\colon \Rep_q(G)\rightarrow \Mod^{\cpl}_{\C[\![\hbar]\!]}$ is a bar functor.
\end{enumerate}
\end{prop}
\begin{proof}
We begin by defining the bar structure on $\Rep_q(G)$. We let the natural isomorphism $\bb_V\colon V\rightarrow \overline{\overline{V}}$ be the identity and the isomorphism $\mathrm{bu}\colon \bu\rightarrow \overline{\bu}$ be the unique $\C[\![\hbar]\!]$-semilinear map which sends $1\mapsto 1$. We let
\[\Upsilon_{V, W}\colon \overline{V}\otimes \overline{W}\longrightarrow \overline{W\otimes V}\]
be the map which sends $\overline{v}\otimes \overline{w}\mapsto q^{-(\lambda, \mu)}\overline{w\otimes v}$, where $v\in V$ has weight $\lambda$ and $w\in W$ has weight $\mu$. As usual, let $\Pi\in\Uh(\fg)\widehat{\otimes} \Uh(\fg)$ be the element which acts as $\Pi(v\otimes w) = q^{-(\lambda, \mu)} v\otimes w$. Then the axioms of the bar category follow from the following equations shown in \cite[Chapter 32]{Lusztig}:
\begin{enumerate}
    \item The fact that $\Upsilon$ is a map of $\Uh(\fg)$-modules follows from
    \[\overline{\Delta(h)} \Pi = \Pi\Delta^{\op}(\overline{h})\]
    for every $h\in\Uh(\fg)$.
    \item The fact that the resulting functor $\Rep_q(G)\rightarrow \Rep_q(G)^{\mop}$ is monoidal follows from
    \[(\id\otimes\Delta)(\Pi) \Pi_{23} = (\Delta\otimes \id)(\Pi) \Pi_{12},\qquad (\epsilon\otimes \id)\Pi = 1,\qquad (\id\otimes \epsilon)\Pi = 1.\]
    \item The fact that the previous monoidal functor is an involution follows from
    \[\overline{\Pi} = \Pi^{-1}.\]
\end{enumerate}

The antireality property of the braiding follows from $\overline{\Theta} = \Theta^{-1}$ (see \cite[Corollary 4.1.3]{Lusztig}). The fact that the balancing is antireal follows from the fact that a balancing on $\Rep_q(G)$, compatible with the given braiding, is uniquely determined by its value for $\hbar=0$. This finishes the proof of the first claim.

Define the bar structure on the functor $T$ by
\begin{equation}\label{eq:Tbar}
\overline{V}\otimes \overline{W}\xrightarrow{\Upsilon_{V, W}} \overline{W\otimes V}\xrightarrow{\overline{\sigma_{W, V}}} \overline{V\otimes W}.
\end{equation}
Then the antireality property of the braiding implies the two axioms of the bar functor, which proves the second claim.

A bar structure $\overline{V}\otimes \overline{W}\xrightarrow{\sim} \overline{V\otimes W}$ on $T$ induces, by passing to its mate, a bar structure $\overline{T^\rR(V)}\xrightarrow{\sim} T^\rR(\overline{V})$ on $V$ which implies the third claim.

Define the bar structure on the forgetful functor to be the map $\overline{V}\rightarrow \overline{V}$ which sends
\[\overline{v}\mapsto q^{(\lambda, \lambda)/2} \overline{v},\]
where $v$ has weight $\lambda$. The first axiom of a bar functor follows from the identity $\overline{q^{(\lambda, \lambda)/2}} q^{(\lambda, \lambda)/2} = 1$. The second axiom of a bar functor follows from the fact that $q^{(\lambda, \lambda)/2}$ is a quadratic refinement of $q^{(\lambda, \mu)}$. This finishes the proof of the fourth claim.
\end{proof}

The bar structure on $T^\rR$ is given explicitly as follows. First, for $V\in\Rep^{\fd}_q(G)$ there is a natural isomorphism
\begin{equation}\label{eq:bardual}
\overline{V^\vee}\cong \overline{V}^\vee,
\end{equation}
under which the evaluation pairing on $\overline{V}$ becomes
\[\overline{V^\vee}\otimes \overline{V}\xrightarrow{\eqref{eq:Tbar}} \overline{V^\vee\otimes V}\xrightarrow{\ev_V} \bu.\]
Then the bar structure $\overline{T^\rR(V)}\rightarrow T^\rR(\overline{V})$ on $T^\rR$ is given on the coend component $W\in\Rep^{\fd}_q(G)$ by the composite
\[\overline{V\otimes W^\vee}\boxtimes \overline{W} \xrightarrow{\Upsilon^{-1}} \overline{W^\vee}\otimes \overline{V}\boxtimes \overline{W}
\xrightarrow{\sigma} \overline{V}\otimes \overline{W^\vee}\boxtimes \overline{W}
\xrightarrow{\eqref{eq:bardual}} \overline{V}\otimes \overline{W}^\vee\boxtimes \overline{W} 
\rightarrow T^{\rR}(\overline{V}).
\]

Since $T$ and $T^\rR$ are (lax) bar functors, we obtain a $\ast$-structure on $\cO_q(G)\in\Rep_q(G)$ and since $\oblv$ is a bar functor, we get that the $\C[\![\hbar]\!]$-algebra
\[\oblv(TT^\rR(\bu))\in\Mod^{\cpl}_{\C[\![\hbar]\!]}\]
carries a $\C$-linear antiinvolution $\ast$ with $\hbar^\ast = -\hbar$ and which is the identity modulo $\hbar$. Explicitly, the antiinvolution $\ast$ on $\cO_q(G)\in\Rep_q(G)$ is given on the coend component $\overline{V}\in\Rep^{\fd}_q(G)$ by the composite
\[\overline{V}^\vee\otimes \overline{V}\xrightarrow{\eqref{eq:bardual}\otimes \id}\overline{V^\vee}\otimes \overline{V}\xrightarrow{\eqref{eq:Tbar}} \overline{V^\vee\otimes V}\xrightarrow{\overline{\pi_V}} \overline{\cO_q(G)}.\]

\begin{example}\label{ex:OqGtorus}
Let $G=T$ be a torus with the weight lattice $\Lambda$. For $\lambda_1, \lambda_2\in\Lambda$ let $(\lambda_1, \lambda_2)\in \C$ be the chosen pairing $c_G$. The braiding on $\Rep_q(T)$ of two representations of weight $\lambda$ and $\mu$ is given by the usual tensor flip multiplied by $q^{-(\lambda, \mu)}$. We may identify $\cO_q(T)\cong \C[\Lambda][\![\hbar]\!]$ with the topological $\C[\![\hbar]\!]$-basis $\{B_\nu\}_{\nu\in\Lambda}$ and the commutative multiplication $B_{\nu_1} B_{\nu_2} = B_{\nu_1+\nu_2}$, the antiinvolution $B_{\nu}^\ast = B_{\nu}$ and the augmentation $\epsilon(B_\nu) = 1$.
\end{example}

Let $\cM^g_\epsilon=\C[\![\hbar]\!]$ equipped with the left $\cO_q(G^g)$-module structure determined by the augmentation $\epsilon\colon \cO_q(G^g)\rightarrow \bu$. Let $\bbD_{\cO_q(G^g)}$ be the duality functor on the derived category of $\cO_q(G^g)$-modules. By \cref{prop:simpledualsimple} $\bbD_{\cO_q(G^g)}(\cM_\epsilon)$ has cohomology concentrated in degree $g\dim G$.

\begin{prop}\label{prop:Mepsselfdual}
Consider an integer $g$. The module $\cM^g_\epsilon$ admits the structure of a self-dual DQ module over $\cO_q(G^g)$. Namely, there is a quasi-isomorphism
\[\bbD_{\cO_q(G^g)}(\cM^g_\epsilon)\cong \cM^g_\epsilon[-g\dim G]\]
satisfying the conditions of \cref{def:sdDQmodule}.
\end{prop}
\begin{proof}
Let $[G, G]\subset G$ be the derived subgroup. By \cite[\S14.2]{Borel} the morphism $G\rightarrow G/[G, G]\times G/\rZ(G)$ is an isogeny, where $G/[G, G]$ is a torus and $G/\rZ(G)$ is semisimple. Since the claim is functorial for isogenies, it is enough to prove it separately for $G$ a torus and $G$ semisimple. We will first prove that there is a quasi-isomorphism $\bbD_{\cO_q(G^g)}(\cM^g_\epsilon)\cong \cM^g_\epsilon[-g\dim G]$ not necessarily squaring to the identity.

For $G$ a torus $\cO_q(G^g)\cong \cO(G^g)[\![\hbar]\!]$ with the undeformed multiplication and $\epsilon$ the extension of the evaluation $\cO(G^g)\rightarrow \C$ at the unit. In this case the existence of the isomorphism $\bbD_{\cO_q(G^g)}(\cM^g_\epsilon)\cong \cM^g_\epsilon[-g\dim G]$ follows from the standard Koszul resolution of the augmentation module.

Next, suppose $G$ is semisimple. By \cref{prop:simpledualsimple} $\bbD_{\cO_q(G^g)}(\cM^g_\epsilon)\cong \cM'_\epsilon[-g\dim G]$ for a DQ module $\cM'_\epsilon$ simple along $\{1\}\subset G^g$. By \cref{lm:STSisotropy} the isotropy Lie algebra $\T^*_{G^g, 1}$ is isomorphic to $\fg^{\oplus g}$ which is semisimple. Therefore, by \cref{prop:uniquepointquantization} there is an isomorphism $\cM'_\epsilon\cong \cM^g_\epsilon$.

Now choose an isomorphism $f\colon \bbD_{\cO_q(G^g)}(\cM^g_\epsilon)\cong \cM^g_\epsilon[-g\dim G]$ constructed previously. Arguing as in the proof of \cref{prop:simpleDQmodulesdstructure}(2) (which only used that endomorphisms of the DQ modules are given by scalars) we can adjust it to satisfy the conditions of \cref{def:sdDQmodule}.
\end{proof}

Denote the skein categories and internal skein algebras for $\Rep^{\fd}_q(G)$ as follows:
\[\SkCat_G(\Sigma) = \SkCat_{\Rep^{\fd}_q(G)}(\Sigma),\qquad \SkAlgint_G(\Sigma^\ast) = \SkAlgint_{\Rep^{\fd}_q(G)}(\Sigma^\ast)\in\Rep_q(G).\]

\begin{remark}
By \cite[Proposition 2.20]{GJS} the internal skein algebra $\SkAlgint_G(\Sigma^\ast)$ is isomorphic to the moduli algebra from \cite[Definition 5.3]{BZBJ} whose definition goes back to \cite{AGS}.
\end{remark}

We will be particularly interested in the case when $\Sigma=\bbD$ is the disk, so that $\Sigma^\ast = \Ann$ is the annulus. From the description of the internal skein algebra of the annulus given in \cite{GJS} we get the following.

\begin{prop}\label{prop:OqGannulus}
The isomorphism $\cO_q(G)\rightarrow \SkAlgint_G(\Ann)$ from \cite[Proposition 2.27]{GJS} is compatible with antiinvolutions.
\end{prop}

\subsection{Quantum differential operators}\label{sect:QDO}

In this section we define the algebra of \defterm{quantum differential operators}. As a representation of the quantum group it is
\[\rD_q(G) = \cO_q(G)\otimes \cO_q(G)\in\Rep_q(G).\]
The multiplication is given by the distributive law
\[\tau\colon \cO_q(G)\otimes \cO_q(G)\longrightarrow \cO_q(G)\otimes \cO_q(G)\]
determined on the coend components $V,W\in\Rep^{\fd}_q(G)$ by
\begin{align*}
V^\vee\otimes V\otimes W^\vee\otimes W &\xrightarrow{\id\otimes \sigma_{V, W^\vee\otimes W}} V^\vee\otimes W^\vee\otimes W\otimes V \\
&\xrightarrow{\sigma_{V^\vee, W^\vee}\otimes \id} W^\vee\otimes V^\vee\otimes W\otimes V \\
&\xrightarrow{\id\otimes \sigma^{-1}_{W, V^\vee}\otimes \id} W^\vee\otimes W\otimes V^\vee\otimes V \\
&\xrightarrow{\pi_W\otimes \pi_V} \cO_q(G)\otimes \cO_q(G).
\end{align*}

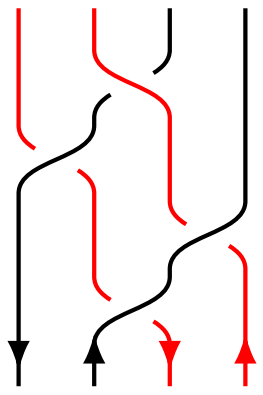
\begin{figure}[h]
\begin{center}
\begin{tikzpicture}[thick]
\pic[braid/.cd,number of strands=4,name=a,width=0.5cm,gap=0.2,height=0.5cm,strand 3/.style={red},strand 4/.style={red}] at (0, 0) {braid={s_2s_3s_1s_2^{-1}}};
\draw[-{Latex[length=2mm]}] ($(a-1-s)+(0,0.15)$) -- ($(a-1-s)+(0,0.10)$);
\draw[-{Latex[length=2mm]}] ($(a-2-s)+(0,0.30)$) -- ($(a-2-s)+(0,0.35)$);
\draw[red,-{Latex[length=2mm]}] ($(a-3-s)+(0,0.15)$) -- ($(a-3-s)+(0,0.10)$);
\draw[red,-{Latex[length=2mm]}] ($(a-4-s)+(0,0.30)$) -- ($(a-4-s)+(0,0.35)$);
\end{tikzpicture}
\end{center}
\caption{Distributive law $\tau$.}
\end{figure}

We have algebra maps
\[f_1, f_2\colon \cO_q(G)\longrightarrow \rD_q(G)\]
given by $x\mapsto x\otimes 1$ and $x\mapsto 1\otimes x$.

\begin{prop}
The algebra $\rD_q(G)\in\Rep_q(G)$ carries a unique $\ast$-structure restricting via $f_1$ and $f_2$ to the $\ast$-structure on $\cO_q(G)$ defined in \cref{sect:quantumgroups}.
\end{prop}
\begin{proof}
By \cref{prop:distributivestar} we have to check that the diagram
\[
\xymatrix{
\cO_q(G)\otimes \cO_q(G) \ar^{\tau}[r] \ar^{\ast\otimes \ast}[d] & \cO_q(G)\otimes \cO_q(G) \ar^{\ast\otimes \ast}[r] & \overline{\cO_q(G)}\otimes \overline{\cO_q(G)} \ar^{\Upsilon}[d] \\
\overline{\cO_q(G)}\otimes \overline{\cO_q(G)} \ar^{\Upsilon}[r] & \overline{\cO_q(G)\otimes \cO_q(G)} & \overline{\cO_q(G)\otimes \cO_q(G)} \ar_{\overline{\tau}}[l]
}
\]
commutes. This boils down to the braid equation shown in \cref{fig:taustar}.

\begin{figure}[h]
\begin{center}
\begin{tikzpicture}[thick]
\pic[braid/.cd,number of strands=4,name=a,width=0.5cm,gap=0.2,height=0.5cm,strand 3/.style={red},strand 4/.style={red}] at (0, 0) {braid={s_2s_3s_1s_2^{-1}s_1^{-1}s_3^{-1}s_2^{-1}s_1^{-1}s_3^{-1}s_2}};
\draw[-{Latex[length=2mm]}] ($(a-1-s)+(0,0.15)$) -- ($(a-1-s)+(0,0.10)$);
\draw[-{Latex[length=2mm]}] ($(a-2-s)+(0,0.30)$) -- ($(a-2-s)+(0,0.35)$);
\draw[red,-{Latex[length=2mm]}] ($(a-3-s)+(0,0.15)$) -- ($(a-3-s)+(0,0.10)$);
\draw[red,-{Latex[length=2mm]}] ($(a-4-s)+(0,0.30)$) -- ($(a-4-s)+(0,0.35)$);
\draw[dashed] (-0.2, -0.2) rectangle (1.7, 2.3);
\draw[dashed] (-0.2, 3.2) rectangle (1.7, 5.7);
\node at (-0.5, 1.1) {$\tau$};
\node at (-0.5, 4.3) {$\overline{\tau}$};
\node at (2, 2.5) {$=$};
\pic[braid/.cd,number of strands=4,name=b,width=0.5cm,gap=0.2,height=0.5cm,strand 3/.style={red},strand 4/.style={red}] at (2.6, 1.8) {braid={s_1^{-1}s_3^{-1}}};
\draw[-{Latex[length=2mm]}] ($(b-1-s)+(0,0.15)$) -- ($(b-1-s)+(0,0.10)$);
\draw[-{Latex[length=2mm]}] ($(b-2-s)+(0,0.30)$) -- ($(b-2-s)+(0,0.35)$);
\draw[red,-{Latex[length=2mm]}] ($(b-3-s)+(0,0.15)$) -- ($(b-3-s)+(0,0.10)$);
\draw[red,-{Latex[length=2mm]}] ($(b-4-s)+(0,0.30)$) -- ($(b-4-s)+(0,0.35)$);
\end{tikzpicture}
\end{center}
\caption{Compatibility of $\tau$ and the $\ast$ structures.}
\label{fig:taustar}
\end{figure}
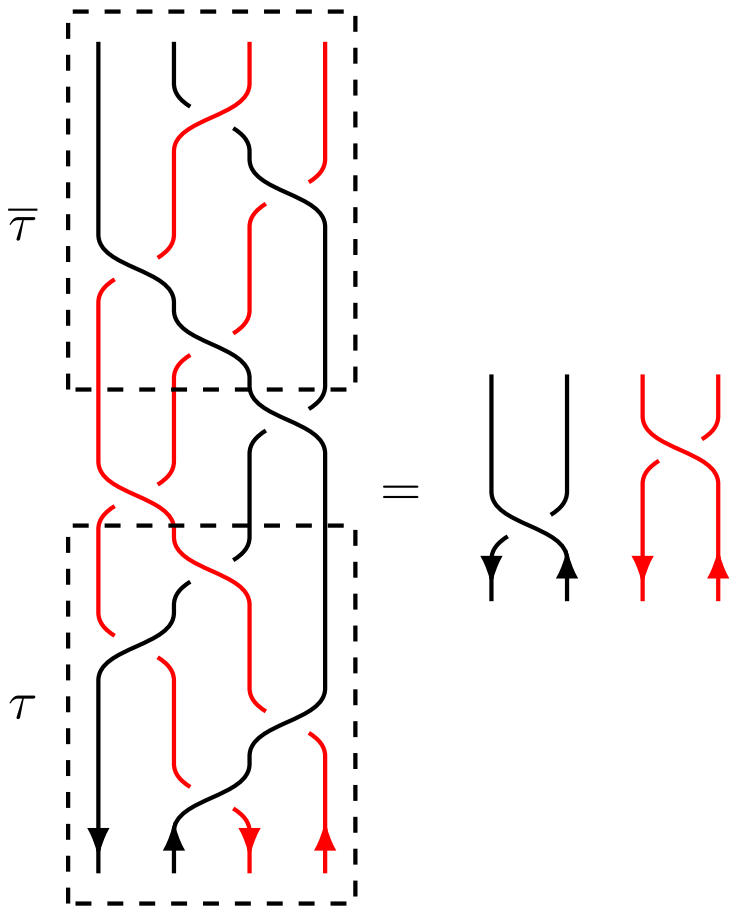
\end{proof}

As a corollary, the $\C[\![\hbar]\!]$-algebra
\[\rD_q(G)\in\Mod^{\cpl}_{\C[\![\hbar]\!]}\]
carries a $\C$-linear antiinvolution $\ast$ with $\hbar^\ast = -\hbar$.

Identify
\[\cO_q(G)\cong \rD_q(G)\otimes_{\cO_q(G)} \bu,\qquad \cO_q(G)\cong \bu\otimes_{\cO_q(G)} \rD_q(G),\]
where the $\cO_q(G)$-action on $\rD_q(G)$ is via $f_2$ and the $\cO_q(G)$-action on $\bu$ is via the augmentation $\epsilon$. This defines left and right $\rD_q(G)$-module structures on $\cO_q(G)$.

\begin{example}\label{ex:quantumtorus}
Let $G=T$ be a torus and recall \cref{ex:OqGtorus}. The distributive law is
\[\tau(B_\lambda\otimes B_\mu) = q^{-2(\lambda, \mu)}B_\mu\otimes B_\lambda.\]
Then $\rD_q(T)\cong \C[\Lambda\oplus\Lambda][\![\hbar]\!]$ is the quantum torus: it has a natural topological $\C[\![\hbar]\!]$-basis $\{A_{\lambda, \mu}=q^{-(\lambda, \mu)} B_\lambda\otimes B_\mu\}_{\lambda,\mu\in\Lambda}$ with the star product
\[A_{\lambda_1, \mu_1}\cdot A_{\lambda_2, \mu_2} = q^{(\lambda_1, \mu_2) - (\lambda_2, \mu_1)} A_{\lambda_1+\lambda_2, \mu_1+\mu_2}\]
and the antiinvolution $A_{\lambda, \mu}^* = A_{\lambda, \mu}$. The left action of $\rD_q(T)$ on $\cO_q(T)$ is given by
\[A_{\lambda, \mu} \cdot B_\nu = q^{-(\lambda+2\nu, \mu)} B_{\lambda + \nu}\]
and the right action of $\rD_q(T)$ on $\cO_q(T)$ is given by
\[B_\nu\cdot A_{\lambda, \mu} = q^{(\lambda+2\nu, \mu)} B_{\lambda + \nu}.\]
\end{example}

We will now define a $\rD_q(G)$-module coming from the Borel subgroup $B$. For this, we use the following trick. Consider the isomorphism
\[\cO_q(G)\otimes \cO_q(G)=\rD_q(G)\longrightarrow \int^{V, W\in\Rep^{\fd}_q(G)} V^\vee\otimes W^\vee\otimes V\otimes W\in\Rep_q(G)\]
given on the coend components $V,W\in\Rep^{\fd}_q(G)$ by
\[V^\vee\otimes V\otimes W^\vee\otimes W\xrightarrow{\id\otimes\sigma_{V, W^\vee}\otimes \id} V^\vee\otimes W^\vee\otimes V\otimes W\xrightarrow{\pi_{V, W}}\rD_q(G).\]
Then the induced multiplication on the right-hand side is shown in \cref{fig:DqGmultiplication}. In particular, it only involves positive braidings. Thus, setting
\[\rM_q(B) = \int^{V, W\in\Rep^{\fd}_q(B)} V^\vee\otimes W^\vee\otimes V\otimes W\in\Rep_q(B)\]
using the half-braiding on $\Rep_q(B)$ with respect to $\Rep_q(G)$ we obtain a right $\rD_q(G)$-module structure on $\rM_q(B)$.

%\begin{align*}
%V_1^\vee\otimes W_1^\vee\otimes V_1\otimes W_1\otimes V_2^\vee\otimes W_2^\vee\otimes V_2\otimes W_2 &\xrightarrow{\id\otimes \sigma_{W_1, V_2^\vee\otimes W_2^\vee\otimes V_2}\otimes \id} V_1^\vee\otimes W_1^\vee\otimes V_1\otimes V_2^\vee\otimes W_2^\vee\otimes V_2\otimes W_1\otimes W_2 \\
%&\xrightarrow{\id\otimes \sigma_{V_1, V_2^\vee\otimes W_2^\vee}\otimes \id} V_1^\vee\otimes W_1^\vee\otimes V_2^\vee\otimes W_2^\vee\otimes V_1\otimes V_2\otimes W_1\otimes W_2 \\
%&\xrightarrow{\id\otimes \sigma_{W_1^\vee, V_2^\vee\otimes W_2^\vee}\otimes \id} V_1^\vee\otimes V_2^\vee\otimes W_2^\vee\otimes W_1^\vee\otimes V_1\otimes V_2\otimes W_1\otimes W_2 \\
%&\xrightarrow{\sigma_{V_1^\vee, V_2^\vee}\otimes \id} V_2^\vee\otimes V_1^\vee\otimes W_2^\vee\otimes W_1^\vee\otimes V_1\otimes V_2\otimes W_1\otimes W_2 \\
%&\cong (V_1\otimes V_2)^\vee\otimes (W_1\otimes W_2)^\vee\otimes (V_1\otimes V_2)\otimes (W_1\otimes W_2) \\
%&\xrightarrow{\pi_{V_1\otimes V_2, W_1\otimes W_2}} \rD_q(G).
%\end{align*}

\begin{figure}[h]
\begin{center}
\begin{tikzpicture}[thick]
\pic[braid/.cd,number of strands=8,name=a,width=0.5cm,gap=0.2,height=0.5cm,strand 1/.style={red},strand 3/.style={red},strand 5/.style={blue},strand 7/.style={blue},strand 6/.style={green},strand 8/.style={green}] at (0, 0) {braid={s_4s_5s_6s_3s_4s_2s_3s_1}};
\draw[red,-{Latex[length=2mm]}] ($(a-1-s)+(0,0.15)$) -- ($(a-1-s)+(0,0.10)$);
\draw[-{Latex[length=2mm]}] ($(a-2-s)+(0,0.15)$) -- ($(a-2-s)+(0,0.10)$);
\draw[red,-{Latex[length=2mm]}] ($(a-3-s)+(0,0.30)$) -- ($(a-3-s)+(0,0.35)$);
\draw[-{Latex[length=2mm]}] ($(a-4-s)+(0,0.30)$) -- ($(a-4-s)+(0,0.35)$);
\draw[blue,-{Latex[length=2mm]}] ($(a-5-s)+(0,0.15)$) -- ($(a-5-s)+(0,0.10)$);
\draw[green,-{Latex[length=2mm]}] ($(a-6-s)+(0,0.15)$) -- ($(a-6-s)+(0,0.10)$);
\draw[blue,-{Latex[length=2mm]}] ($(a-7-s)+(0,0.30)$) -- ($(a-7-s)+(0,0.35)$);
\draw[green,-{Latex[length=2mm]}] ($(a-8-s)+(0,0.30)$) -- ($(a-8-s)+(0,0.35)$);
\end{tikzpicture}
\end{center}
\caption{Multiplication on $\rD_q(G)$.}
\label{fig:DqGmultiplication}
\end{figure}

\begin{remark}
The semiclassical analog of $\rD_q(G)$ is the algebra of differential operators $\rD(G)$. The semiclassical analog of $\rM_q(B)$ is the pushforward $(B\rightarrow G)_* K_B$ of the right $\rD(B)$-module given by the canonical bundle $K_B$ and the semiclassical analog of $\cO_q(G)$ is $\cO(G)$.
\end{remark}

We denote
\[\rD_q(G^g)=\rD_q(G)^{\otimes g}\in\Rep_q(G),\qquad \rM_q(B^g) = \rM_q(B)^{\otimes g}\in\Rep_q(B)\]
with the multiplication on $\rD_q(G^g)$ and the $\rD_q(G^g)$-module structure on $\cO_q(G^g)$ given by the braiding in $\Rep_q(G)$ and the $\rD_q(G^g)$-module structure on $\rM_q(B^g)$ using the half-braiding.

The braided monoidal functor $\Rep_q(G)\rightarrow \ZDr(\Rep_q(B))$ defining the half-braiding $\sigma_{V, W}\colon V\otimes W\xrightarrow{\sim} W\otimes V$ for $V\in\Rep_q(B)$ and $W\in\Rep_q(G)$ lifts to a braided monoidal functor $\Rep_q(G)\otimes \Rep_q(T)^{\sigma\op}\rightarrow \ZDr(\Rep_q(B))$. Therefore, repeating the above procedure we get that $\rM_q(B^g)$ is a $(\rD_q(T^g), \rD_q(G^g))$-bimodule.

\begin{prop}\label{prop:DqGproperties}
The following claims hold:
\begin{enumerate}
    \item The algebra of quantum differential operators $\rD_q(G^g)$ is isomorphic, compatibly with the antiinvolution, to the internal skein algebra $\SkAlgint_G(\Sigma^\ast)$ associated to a closed oriented surface $\Sigma$ of genus $g$.
    \item $\rD_q(G^g)$ is a deformation quantization of $(\bD(G)^g, \pi_{\bD(G), g})$.
    \item $\cO_q(G^g)$ is a DQ module simple along the Lagrangian subvariety $G^g\subset G^{2g}$ given by $(a_1, \dots, a_g)\mapsto (a_1, 1, a_2, 1, \dots, a_g, 1)$.
    \item $\rM_q(B^g)$ is a DQ module simple along the Lagrangian subvariety $B^{2g}\subset G^{2g}\times T^{2g}$.
\end{enumerate}
\end{prop}
\begin{proof}
The product on $\cO_q(G)$ coincides with the product defined in \cite[Section 4.3]{BZBJ}. The punctured torus can be constructed using the gluing pattern described in \cite[Section 6.5]{BZBJ} which identifies $\SkAlgint_G(\Sigma^\ast)\cong \cO_q(G)\otimes \cO_q(G)$, where the cross relations are given by the ``linked crossing'' relation in \cite[Definition 5.8]{BZBJ} which coincides with the distributive law $\tau$. The antiinvolution on $\rD_q(G^g)$ is uniquely determined by its value on the individual $\cO_q(G)$ tensor factors, so the compatibility of the isomorphism $\rD_q(G^g)\cong \SkAlgint_G(\Sigma^\ast)$ with antiinvolutions follows from the compatibility of the isomorphism $\cO_q(G)\cong \SkAlgint_G(\Ann)$ with antiinvolutions from \cref{prop:OqGannulus}. This finishes the proof of the first claim.

The Poisson structure $\pi_{\bD(G), g}$ on $\bD(G)^g$ coincides with the Fock--Rosly \cite{FockRosly} Poisson structure, so the second claim follows from the first claim and \cite[Theorem 7.3]{BZBJ}.

By \cref{prop:OqGfree} $\cO_q(G^g)$ is topologically free. Setting $\hbar=0$ the augmentation $\epsilon\colon \cO_q(G)\rightarrow \bu$ reduces to the evaluation at $1\in G$ and the maps $f_1, f_2\colon \cO_q(G)\rightarrow \rD_q(G)$ reduce to the projections $G\times G\rightarrow G$ onto the two factors. This proves the third claim.

The $\C[\![\hbar]\!]$-module underlying $\rM_q(B^g)$ is isomorphic to $\cO_q(B)^{\otimes 2g}$, so it is topologically free by \cref{prop:OqGfree}(2). Setting $\hbar=0$ the $(\cO_q(T), \cO_q(G))$-bimodule structure on $\cO_q(B)$ becomes the usual $(\cO(T), \cO(G))$-bimodule structure on $\cO(B)$ induced by the embedding $B\subset G\times T$. The same assertion holds for the $(\rD_q(T^g), \rD_q(G^g))$-bimodule $\rM_q(B^g)$.
\end{proof}

Let $\bbD_{\rD_q(G^g)}$ be the duality functor on the derived category of $\rD_q(G^g)$-modules.

\begin{prop}\label{prop:OqGselfudal}
Consider $\cO_q(G^g)$ as a DQ module over $\rD_q(G^g)$. Then it is a self-dual DQ module, i.e. there is a quasi-isomorphism
\[\bbD_{\rD_q(G^g)}(\cO_q(G^g))\cong \cO_q(G^g)[-g\dim G].\]
\end{prop}
\begin{proof}
Let $\cM_\epsilon$ be the left $\cO_q(G^g)$-module defined by the augmentation $\epsilon$. Since $\rD_q(G^g)$ is flat as a right $\cO_q(G^g)$-module, we have
\[\bbD_{\rD_q(G^g)}(\cO_q(G^g))\cong \bbD_{\cO_q(G^g)}(\cM_\epsilon)\otimes \cO_q(G^g)\cong \cO_q(G^g)[-g\dim G],\]
where we have used \cref{prop:Mepsselfdual}.
\end{proof}

\section{Quantum character varieties}

\subsection{Skein modules}\label{sect:skein}

Throughout this section we fix a connected reductive group $G$ together with the chosen subgroups $T\subset B\subset G$, a pairing $(-, -)$ on $\fg$ and a 2-torsion element $z\in\rZ(G)$ as in \cref{sect:quantumgroups}. In particular, we have a $\C[\![\hbar]\!]$-linear ribbon category $\Rep^{\fd}_q(G)$ associated to this data. For an oriented 3-manifold $M$ we denote by $\Sk_G(M)$ the skein module of $M$ built using the ribbon category $\Rep^{\fd}_q(G)$ as in \cite{GJS}. Briefly, $\Sk_G(M)$ is the $\C[\![\hbar]\!]$-module spanned by ribbon graphs whose edges are labeled by objects of $\Rep^{\fd}_q(G)$ and vertices by morphisms of $\Rep^{\fd}_q(G)$ with relations coming from the ribbon structure; see \cite[Section 2.1]{GJS} for more details. Let $\widehat{\Sk}_G(M)$ be the $\hbar$-completion of $\Sk_G(M)$. Let
\[\widehat{\Sk}^{\gen}_G(M) = \widehat{\Sk}_G(M)[\hbar^{-1}]\]
be the completed skein module for generic quantum parameters.

\begin{example}
The Kauffman bracket skein module $\Sk(M)$ \cite{Przytycki,Turaev} is the $\C[A, A^{-1}]$-module spanned by framed links in $M$ modulo isotopy and the linear relations
\begin{align*}
\left\langle L\cup\KPA\right\rangle&=(-A^{2}-A^{-2})\langle L\rangle \\
\left\langle\KPB\right\rangle &= A\left\langle\KPC\right\rangle + A^{-1} \left\langle \KPD \right\rangle,
\end{align*}
As explained e.g. in \cite[Appendix H]{Ohtsuki} and \cite{SnyderTingley}, we have an isomorphism $\Sk(M)\otimes_{\C[A, A^{-1}]} \C[\![\hbar]\!]\cong \Sk_{\SL_2}(M)$, where $A = -\exp(\hbar/2)$ and $z=-1$.
\end{example}

\begin{remark}
It is shown in \cite{BFKB} that for a closed oriented surface $\Sigma$ the $\C[\![\hbar]\!]$-module $\widehat{\Sk}_{\SL_2}(\Sigma\times (0, 1))$ with the algebra structure given by stacking along the interval direction is a deformation quantization of the natural Poisson structure on $\cO(\Loc_{\SL_2}(\Sigma))$.
\end{remark}

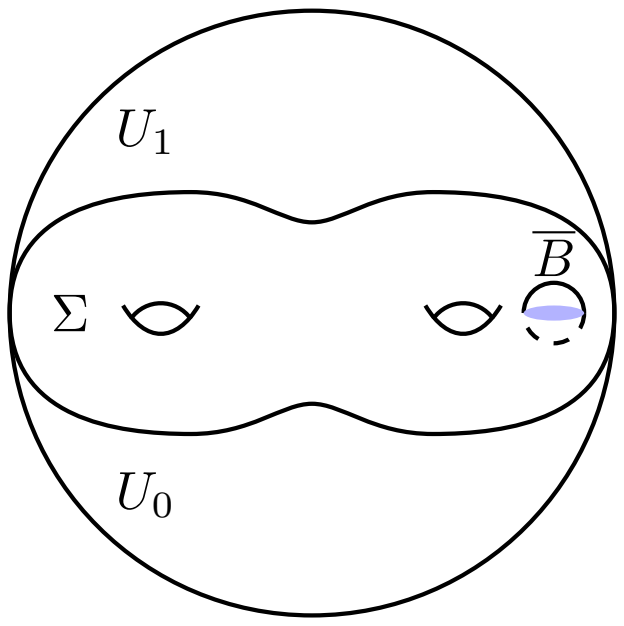
\begin{figure}[h]
\begin{tikzpicture}[thick]
  \draw
    (-2,0)
    .. controls (-2,0.7) and (-1.3,0.8) .. (-0.8,0.8)
    .. controls (-0.4,0.8) and (-0.2,0.6) .. (0,0.6)
    .. controls (0.2,0.6) and (0.4,0.8) .. (0.8,0.8)
    .. controls (1.3,0.8) and (2,0.7) .. (2,0)
    .. controls (2,-0.7) and (1.3,-0.8) .. (0.8,-0.8)
    .. controls (0.4,-0.8) and (0.2,-0.6) .. (0,-0.6)
    .. controls (-0.2,-0.6) and (-0.4,-0.8) .. (-0.8,-0.8)
    .. controls (-1.3,-0.8) and (-2,-0.7) .. (-2,0)
    -- cycle;

  \draw (-1.25,0.05) .. controls (-1.1,-0.2) and (-0.9,-0.2) .. (-0.75,0.05);
  \draw (-1.2,-0.04) .. controls (-1.1,0.1) and (-0.9,0.1) .. (-0.8,-0.04);
  \draw (0.75,0.05) .. controls (0.9,-0.2) and (1.1,-0.2) .. (1.25,0.05);
  \draw (0.8,-0.04) .. controls (0.9,0.1) and (1.1,0.1) .. (1.2,-0.04);

  \draw (1.8, 0) arc (0:180:0.2);
  \draw[dashed] (1.8, 0) arc (0:-180:0.2);
  \fill[blue!30] (1.6, 0) ellipse (0.2 and 0.05);
  \draw (0, 0) circle (2);

  \draw (-1.6, 0) node {$\Sigma$};
  \draw (-1.1,-1.2) node {$U_0$};
  \draw (-1.1,1.2) node {$U_1$};
  \draw (1.6, 0.4) node {$\overline{B}$};
\end{tikzpicture}
\caption{Heegaard splitting.}
\label{fig:heegaard}
\end{figure}

Now consider a closed oriented 3-manifold $M$ equipped with a Heegaard splitting (see \cref{fig:heegaard}): we have a connected closed oriented surface $\Sigma$ of genus $g$, two handlebodies $U_0$ and $U_1$ together with an orientation-preserving diffeomorphism $\partial U_i\cong \Sigma$ and an identification
\begin{equation}\label{eq:Heegaard}
M\cong \overline{U_1}\coprod_\Sigma U_0.
\end{equation}
We may choose an isomorphism $U_0\cong U_1$, so that the two identifications $\partial U_i\cong \Sigma$ differ by an orientation-preserving diffeomorphism $\sigma\colon \Sigma\rightarrow \Sigma$.

In addition, choose a closed 3-ball $\overline{B}\subset M$ intersecting $\Sigma$ along a closed disk $\overline{\bbD}\subset \Sigma$. Possibly adjusting $\sigma$ by an isotopy, we may assume that it preserves the disk $\overline{\bbD}$. Let
\[\Sigma^\ast = \Sigma\setminus \overline{\bbD}, U_i^\ast = U_i\setminus \overline{B}.\]
By assumption on $\sigma$ it restricts to an orientation-preserving diffeomorphism of $\Sigma^\ast$. By \cref{prop:DqGproperties}(1) we may identify $\rD_q(G^g)\cong \SkAlgint_G(\Sigma^\ast)$ with the internal skein algebra. In particular, $\sigma$ descends to an automorphism of $\rD_q(G^g)$. We let $\sigma(\cO_q(G^g))$ be the module $\cO_q(G^g)$ twisted by this automorphism. For $V\in\Rep_q(G)$ let $V^G=\Hom_{\Rep_q(G)}(\bu, V)$ be the functor of $G$-invariants.

\begin{remark}\label{rmk:Heegaardstabilization}
Applying stabilization to the chosen Heegaard splitting we are free to take $g$ as large as we want.
\end{remark}

The following claim is shown in \cite[Section 4]{GJS}.

\begin{prop}\label{prop:skeinDQ}
There is an isomorphism of $\C(\!(\hbar)\!)$-vector spaces
\[\widehat{\Sk}^{\gen}_G(M)\cong \left(\sigma(\cO_q(G^g))\otimes_{\rD_q(G^g)}\cO_q(G^g)\right)[\hbar^{-1}].\]
\end{prop}

\subsection{Cohomological DT invariants of 3-manifolds}

For a connected manifold $M$ we denote by
\[\Loc_G(M) = \Hom(\pi_1(M), G) / G\]
the character stack of $M$, which we view as a classical Artin stack, and by
\[\Loc^{\fr}_G(M) = \Hom(\pi_1(M), G)\]
the representation scheme. They admit natural derived enhancements given by the derived mapping stacks
\[\R\Loc_G(M) = \Map(M_\B, \B G),\qquad \R\Loc^{\fr}_G(M) = \R\Loc_G(M)\times^\R_{\B G}\pt\]
where $M_\B$ is the constant stack with value the homotopy type of $M$.

\begin{prop}\label{prop:LocGoriented}
Let $M$ be a closed oriented 3-manifold. Then:
\begin{enumerate}
    \item $\R\Loc_G(M)$ carries a natural $(-1)$-shifted symplectic structure.
    \item There is a canonical trivialization of the canonical bundle $K_{\R\Loc_G(M)} = \det(\bbL_{\R\Loc_G(M)})$.
\end{enumerate}
In particular, $\Loc_G(M)$ carries a natural structure of an oriented d-critical stack.
\end{prop}
\begin{proof}
The first claim follows from \cite{PTVV}: the nondegenerate pairing on $(-, -)$ on $\fg$ gives rise to a 2-shifted symplectic structure on $\B G$, the fundamental class on $M$ defines an $\cO$-orientation of $M_\B$ of degree $3$ and hence the AKSZ construction \cite[Theorem 2.5]{PTVV} gives rise to a $(-1)$-shifted symplectic structure on $\R\Loc_G(M)$.

The second claim is shown in \cite[Proposition 3.41]{NaefSafronov}: using unimodularity of $G$ as well as the trivialization of the determinant line $\det\rH_\bullet(M; \C)$ provided by the Poincar\'e duality, the adjoint Reidemeister torsion provides a trivialization of $K_{\R\Loc_G(M)}$.
\end{proof}

Since the natural projection $\pi\colon \Loc_G^{\fr}(M)\rightarrow \Loc_G(M)$ is smooth, we may pullback the oriented d-critical structure on $\Loc_G(M)$ to $\Loc_G^{\fr}(M)$ (see \cite[Lemma 2.58]{JoycedCrit}). Thus, both $\Loc^{\fr}_G(M)$ and $\Loc_G(M)$ carry DT sheaves which are related by an isomorphism
\[\pi^* \varphi_{\Loc_G(M)}[\dim G]\cong \varphi_{\Loc^{\fr}_G(M)}.\]
In particular, from \cref{prop:zerothrenormalizedcohomology} we obtain the following statement.

\begin{prop}\label{prop:DTcohomologyLocstackscheme}
There is an isomorphism
\[\rH^0(\Loc^{\fr}_G(M), \varphi_{\Loc^{\fr}_G(M)})\cong \rH^0_{\blacktriangle}(\Loc_G(M), \varphi_{\Loc_G(M)}).\]
\end{prop}

Let us now give a more concrete presentation of the d-critical scheme $\Loc^{\fr}_G(M)$. Choose a Heegaard splitting of $M$ as in \eqref{eq:Heegaard}. Then the representation variety $\Hom(\pi_1(\Sigma^\ast), G)\cong G^{2g}=\bD(G)^g$ carries a Poisson structure described in \cref{sect:Poissondouble}. Moreover, 
\[L_i = G^g\cong \Hom(\pi_1(U_i^\ast), G)\subset \Hom(\pi_1(\Sigma^\ast), G)\]
are smooth Lagrangian subvarieties. Choose a Haar volume form $\vol_G$ on $G$. We get the induced product volume form on $L_i$ and hence we obtain square root line bundles $K^{1/2}_{L_i}$. Therefore, we obtain an orientation of the d-critical structure on the Lagrangian intersection
\[L_0\cap L_1\]
in $S_{G, g}\subset\bD(G)^g$.

\begin{prop}\label{prop:LocGfrintersection}
There is an isomorphism
\[\Loc_G^{\fr}(M)\cong L_0\cap L_1\]
compatible with oriented d-critical structures, where the oriented d-critical structure on the left is pulled back from the oriented d-critical structure on $\Loc_G(M)$ defined in \cref{prop:LocGoriented}.
\end{prop}
\begin{proof}
Consider the $(-1)$-shifted symplectic stack $\R\Loc_G(M)$. Using the Heegaard splitting we present it as a derived Lagrangian intersection
\[\R\Loc_G(M)\cong \R\Loc_G(U_0)\times^\R_{\R\Loc_G(\Sigma)} \R\Loc_G(U_1).\]
By \cite{SafronovCS} the natural $0$-shifted symplectic structure on $\R\Loc_G(\Sigma)$ is obtained from the quasi-Hamiltonian space $(G^{2g}, \mu_g, \omega^{\AMM}_{\bD(G), g})$ by a quasi-Hamiltonian reduction, i.e. \cref{prop:quasiHamiltonianreduction}(1). Here we have identified $\Hom(\pi_1(\Sigma^\ast), G)\cong G^{2g}$. The subvarieties $L_i=\Hom(\pi_1(U_i^\ast), G)\subset \Hom(\pi_1(\Sigma^\ast), G)$, i.e. $G^g\subset G^{2g}$, are quasi-Lagrangian $G$-subspaces. Therefore, using \cref{prop:quasiHamiltonianreduction} we obtain a $(-1)$-shifted Lagrangian correspondence
\begin{equation}\label{eq:LocGLagrangiancorrespondence}
\R\Loc_G(M)\xleftarrow{p} \R\Loc^{\fr}_G(M)\xrightarrow{i} L_0\times^\R_{\bD(G)^g} L_1,
\end{equation}
where the $(-1)$-shifted symplectic structure on the right arises from the intersection of the quasi-Lagrangian $G$-subspaces $L_i\subset \bD(G)^g$. Since $S_{G, g}\subset \bD(G)^g$ is an open immersion, we get an isomorphism
\[L_0\times^\R_{\bD(G)^g} L_1\cong L_0\times^\R_{S_{G, g}} L_1.\]
Moreover, by \cref{prop:AMMGausstwist} this isomorphism is compatible with $(-1)$-shifted symplectic structures, where we use the $(-1)$-shifted symplectic structure on the right arising from the intersection of the smooth Lagrangian subvarieties $L_i\subset S_{G, g}$.

The morphism $p$ in \eqref{eq:LocGLagrangiancorrespondence} is smooth and the morphism $i$ is an isomorphism on classical truncations. Therefore, passing to classical truncations we get a correspondence
\[\Loc_G(M)\xleftarrow{p} \Loc^{\fr}_G(M)\xrightarrow[\sim]{i} L_0\cap L_1\]
so that the pullbacks of the two d-critical structures to $\Loc^{\fr}_G(M)$ coincide.

It remains to compare the two induced orientations. By construction the orientation of $\Loc_G(M)$ is defined in terms of the torsion volume form on $\R\Loc_G(M)$ which we now describe. Choose a Haar volume form $\vol_G$ with the following property: the trivialization of $\det(\fg)$ given by the restriction $\vol_G|_e$ to the unit has norm $1$ with respect to the nondegenerate pairing $(-, -)$. By \cite[Example 3.27]{NaefSafronov} the torsion volume form on $\R\Loc_G(M)\cong \R\Loc_G(U_0)\times^\R_{\R\Loc_G(\Sigma)} \R\Loc_G(U_1)$ is glued (in the sense of \cite[Section 2.2]{NaefSafronov}) from the following volume forms on the individual factors:
\begin{itemize}
    \item From $\vol_G$ we get the product volume form $\vol_{G^g}$ on $G^g$ which descends to a volume form on $\R\Loc_G(U_0)\cong [G^g/G]$.
    \item From $\vol_G$ we get the product volume form $\vol_{G^{2g}}$ on $G^{2g}$ which descends to a volume form on $\mu_g^{-1}(1) = G^{2g}\times^\R_G \pt$ and hence a volume form on $\R\Loc_G(\Sigma)$.
\end{itemize}

The isomorphism $\bT_p\cong \bbL_i[-2]$ induced by the $(-1)$-shifted Lagrangian structure on \eqref{eq:LocGLagrangiancorrespondence} boils down to an isomorphism $\fg\cong \fg^*$ induced by the pairing $(-, -)$ on $\fg$. Therefore, we have to compare the orientations of $\Hom(\pi_1(U_0^\ast), G)\times_{\Hom(\pi_1(\Sigma^\ast), G)} \Hom(\pi_1(U_1^\ast), G)$ induced by the following two volume forms:
\begin{itemize}
    \item The volume form glued from the Haar volume forms on $L_i$ and the Haar volume form on $\bD(G)^g$.
    \item The volume form glued from the Haar volume forms on $L_i$ and the symplectic volume form on $S_{G, g}$.
\end{itemize}

The map $L_i\rightarrow \bD(G)^g$ factors through the formal completion $\widehat{S_{G, g}}_{\mu_g^{-1}(1)}$ along $\mu_g^{-1}(1)$. The two orientations of $\R\Loc_G^{\fr}(M)$ coincide by \cref{cor:symplecticHaarDG}.
\end{proof}

Let $G=\SL_2$. We will now explain a relationship between $\Loc_G^{\fr}(M)$ and the construction of the framed character variety in \cite[Section 3.2]{AbouzaidManolescu}. Let
\[M^\sharp = M\sharp (T^2\times [0, 1])\]
be a compact oriented 3-manifold with two $T^2$ boundaries. From the Heegaard splitting of $M$ along $\Sigma$ we obtain a Heegaard splitting of $M^\sharp$ along $\Sigma^\sharp = \Sigma\sharp T^2$ with two compression bodies $U_0^\sharp$ and $U_1^\sharp$. Choose a point $w\in T^2$ away from the connected sum region and let $\ell_0 = \{w\}\times [0, 1/2]$ and $\ell_1 = \{w\}\times [1/2, 1]$ be the corresponding intervals in $M^\sharp$ which intersect the boundary tori.

\begin{figure}[h]
\begin{tikzpicture}[thick]
  \draw
    (-2,0)
    .. controls (-2,0.7) and (-1.3,0.8) .. (-0.8,0.8)
    .. controls (-0.4,0.8) and (-0.2,0.6) .. (0,0.6)
    .. controls (0.2,0.6) and (0.4,0.8) .. (0.8,0.8)
    .. controls (1.2,0.8) and (1.4,0.6) .. (1.6,0.6)
    .. controls (1.8,0.6) and (2,0.8) .. (2.4,0.8)
    .. controls (3.3,0.8) and (3.6,0.7) .. (3.6,0)
    .. controls (3.6,-0.7) and (3.3,-0.8) .. (2.4,-0.8)
    .. controls (2,-0.8) and (1.8,-0.6) .. (1.6,-0.6)
    .. controls (1.4,-0.6) and (1.2,-0.8) .. (0.8,-0.8)
    .. controls (0.4,-0.8) and (0.2,-0.6) .. (0,-0.6)
    .. controls (-0.2,-0.6) and (-0.4,-0.8) .. (-0.8,-0.8)
    .. controls (-1.3,-0.8) and (-2,-0.7) .. (-2,0)
    -- cycle;

  \draw (-1.25,0.05) .. controls (-1.1,-0.2) and (-0.9,-0.2) .. (-0.75,0.05);
  \draw (-1.2,-0.04) .. controls (-1.1,0.1) and (-0.9,0.1) .. (-0.8,-0.04);
  \draw (0.55,0.05) .. controls (0.7,-0.2) and (0.9,-0.2) .. (1.05,0.05);
  \draw (0.6,-0.04) .. controls (0.7,0.1) and (0.9,0.1) .. (1,-0.04);
  \draw (2.55,0.05) .. controls (2.7,-0.2) and (2.9,-0.2) .. (3.05,0.05);
  \draw (2.6,-0.04) .. controls (2.7,0.1) and (2.9,0.1) .. (3,-0.04);

  \draw (1.18, 1.2) arc (40:320:1.8);
  \draw (1.18, 1.2) arc (225:360:0.5);
  \draw (2.03, 1.5) -- (2.03, 2.2);
  \draw (1.18, -1.1) arc (135:0:0.5);
  \draw (2.03, -1.4) -- (2.03, -2.2);

  \draw (2.83, 2.2) ellipse (0.8 and 0.3);
  \draw (2.83, -2.2) ellipse (0.8 and 0.3);
  \draw (3.63, 2.2) -- (3.63, -2.2);
  \draw (2.55,2.25) .. controls (2.7,2) and (2.9,2) .. (3.05,2.25);
  \draw (2.6,2.16) .. controls (2.7,2.3) and (2.9,2.3) .. (3,2.16);
  \draw (2.55,-2.15) .. controls (2.7,-2.4) and (2.9,-2.4) .. (3.05,-2.15);
  \draw (2.6,-2.24) .. controls (2.7,-2.1) and (2.9,-2.1) .. (3,-2.24);
  \draw[dashed] (3.3, 2.2) -- (3.3, 1.95);
  \draw (3.3, 1.95) -- (3.3, 0);
  \draw[dashed] (3.3, 0) -- (3.3, -0.7);
  \draw (3.3, -0.7) -- (3.3, -2.2);
  \filldraw[black] (3.3, 0) circle (1pt);

  \draw (-1.6, 0) node {$\Sigma^\sharp$};
  \draw (-1.1,-1.2) node {$U_0^\sharp$};
  \draw (-1.1,1.2) node {$U_1^\sharp$};
  \draw (3.1, -1.4) node {$\ell_0$};
  \draw (3.1, 1.4) node {$\ell_1$};
  \draw (3.1, -0.2) node {$w$};
\end{tikzpicture}
\caption{The 3-manifold $M^\sharp$.}
\end{figure}
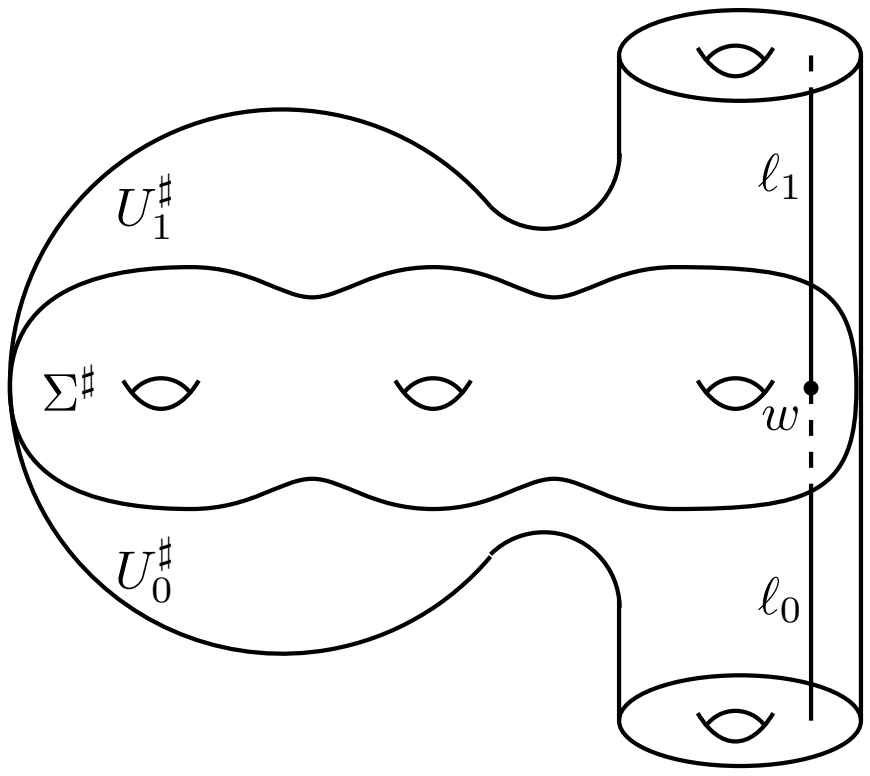

Consider the following varieties:
\begin{itemize}
    \item Let $R_{\tw}(\Sigma^\sharp)\subset \Hom(\pi_1(\Sigma^\sharp\setminus \{w\}), \SL_2)$ be the twisted representation scheme of $\Sigma^\sharp$, where we consider representations which send a loop around $w$ to $-1\in\SL_2$. Let
    \[X_{\tw}(\Sigma^\sharp)= R_{\tw}(\Sigma^\sharp) \sslash \SL_2\]
    be the twisted character scheme obtained as a GIT quotient by the conjugation action.
    \item Let $R_{\tw}(U_i^\sharp) \subset \Hom(\pi_1(U_i^\sharp\setminus \ell_i), \SL_2)$ be the twisted representation scheme of $U_i^\sharp$, where again we consider representations which send a loop around $\ell_i$ to $-1\in\SL_2$. Let
    \[L_i^\sharp = R_{\tw}(U_i^\sharp) \sslash \SL_2\]
    be the twisted character scheme of $U_i^\sharp$.
\end{itemize}

As explained in \cite[Section 3.2]{AbouzaidManolescu}, all three varieties $X_{\tw}(\Sigma^\sharp)$ and $L_i^\sharp$ are smooth, $X_{\tw}(\Sigma^\sharp)$ has a natural symplectic structure given by the Atiyah--Bott--Goldman construction and $L_i^\sharp\subset X_{\tw}(\Sigma^\sharp)$ are smooth Lagrangian subvarieties. We may identify $L_i^\sharp\cong \SL_2^g$. Since $\SL_2$ is simply-connected, we get that $L_i^\sharp$ admit canonical square roots $K^{1/2}_{L_i^\sharp}$. In particular, the Lagrangian intersection
\[X_{\tw}(M^\sharp) = L_0^\sharp\cap L_1^\sharp\]
carries an oriented d-critical structure and thus the DT sheaf $\varphi_{X_{\tw}(M^\sharp)}$.

\begin{defn}\label{def:AMcohomology}
The \defterm{framed sheaf-theoretic $\SL_2(\C)$ Floer cohomology of $M$} is
\[\HP^\bullet_\sharp(M) = \rH^\bullet(X_{\tw}(M^\sharp), \varphi_{X_{\tw}(M^\sharp)}).\]
\end{defn}

\begin{prop}\label{prop:twistedLocidentification}
There is an isomorphism of oriented d-critical schemes
\[\Loc_{\SL_2}^{\fr}(M)\cong X_{\tw}(M^\sharp).\]
\end{prop}
\begin{proof}
Let $G = \SL_2$. Using \cref{prop:LocGfrintersection} to show the claim we have to construct an isomorphism of oriented $(-1)$-shifted symplectic schemes
\[L_0^\sharp\times^\R_{X_{\tw}(\Sigma^\sharp)} L_1^\sharp\cong L_0\times^\R_{S_{G, g}} L_1.\]
Let $c\colon G^2\rightarrow G$ be the map
\[c(a, b) = -bab^{-1}a^{-1}.\]
Then we may identify
\[R_{\tw}(\Sigma^\sharp)\cong \{s\in \bD(G)^g, x_{g+1}, y_{g+1}\in G\mid \mu_g(s) = c(x_{g+1}, y_{g+1})\}.\]
Let
\[\pi\colon R_{\tw}(\Sigma^\sharp)\longrightarrow G^2\]
be given by $(s, x_{g+1}, y_{g+1})\mapsto (x_{g+1}, y_{g+1})$. Let $(G^2)^{\irr}\subset G^2$ be the open subset of irreducible pairs; equivalently, it is the subset of GIT stable points for the $G$-action on $G^2$ by conjugation. Consider the pair $(A, B)\in (G^2)^{\irr}$ given by
\[A = \begin{pmatrix}i & 0 \\ 0 & -i\end{pmatrix},\qquad B = \begin{pmatrix}0 & 1 \\ -1 & 0\end{pmatrix}.\]

By Luna's slice theorem (see \cite[Theorem 5.3]{DrezetLuna}) we may find an \'etale slice through $(A, B)$ in $G^2$, i.e. a locally closed subset $V\subset (G^2)^{\irr}$ containing $(A, B)$ such that the action map $\psi\colon \PGL_2\times V\rightarrow G^2$ is \'etale. In particular, the composite
\[\T_{(A, B)} V\rightarrow \T_{(A, B)} G^2\xrightarrow{dc} \T_1 G\]
is an isomorphism. Possibly shrinking $V$ we may assume that the composite $V\subset G^2\xrightarrow{c} G$ is \'etale. Let $U=\pi^{-1}(V)$. By the Hilbert--Mumford criterion (see \cite[Theorem 3.8]{FlorentinoCasimiro}), since $V$ lies in the stable locus of $G^2$, $U$ lies in the stable locus of $R_{\tw}(\Sigma^\sharp)$. Thus, we obtain a diagram
\[
\xymatrix{
\bD(G)^g \ar^{\mu}[r] & G \\
U \ar^{\pi}[r] \ar[u] \ar[d] & V \ar^{c}[u] \ar[d] \\
X_{\tw}(\Sigma^\sharp) \ar^{\overline{\pi}}[r] & G^2\sslash G
}
\]
with vertical morphisms \'etale. At $(A, B)\in V$ the left vertical morphisms restrict to
\[Z = \overline{\pi}^{-1}(A, B)\longleftarrow \pi^{-1}(A, B)\longrightarrow \mu^{-1}(1).\]
By the definition of $R_{\tw}(\Sigma^\sharp)$, $\pi^{-1}(A, B)\rightarrow \mu^{-1}(1)$ is an isomorphism. Since the orbit $G(A, B)\subset G^2$ is closed and the stabilizer of $(A, B)$ is the center, the composite
\[\pi^{-1}(A, B)\longrightarrow \pi^{-1}(G(A, B))\longrightarrow \pi^{-1}(G(A, B))\sslash G\cong \overline{\pi}^{-1}(A, B)\]
is an isomorphism. Thus, we obtain an isomorphism of schemes
\begin{equation}\label{eq:framedzeromomentmap}
\mu^{-1}(1)\cong Z
\end{equation}
as well as an isomorphism of the formal completions of $S_{G, g}$ and $X_{\tw}(\Sigma^\sharp)$ along them:
\begin{equation}\label{eq:framedsymplectic}
\widehat{S} = \widehat{S_{G, g}}_{\mu^{-1}(1)}\cong\widehat{X_{\tw}(\Sigma^\sharp)}_Z.
\end{equation}
By \cite[Lemma 3.2]{AbouzaidManolescu} under the isomorphism \eqref{eq:framedzeromomentmap} $L_i\subset \mu^{-1}(1)$ is sent to $L^\sharp_i\subset Z$. Thus, it remains to show that the isomorphism \eqref{eq:framedsymplectic} can be adjusted to be a symplectomorphism
\[(\widehat{S_{G, g}}_{\mu^{-1}(1)}, \omega_{S_{G, g}})\cong (\widehat{X_{\tw}(\Sigma^\sharp)}_Z, \omega_{X_{\tw}})\]
preserving $Z\cong \mu^{-1}(1)$.

Let $\omega_0$ be the symplectic structure on $\widehat{S}$ given by the restriction of $\omega_{S_{G, g}}$, which by \cref{prop:AMMGausstwist}(2) is equal to $\omega^{\AMM}_{\bD(G), g}|_{S_{G, g}} - \mu^*_g \omega_{G^\circ}$. The quasi-Hamiltonian structure $\omega^{\AMM}_{\bD(G), g+1}$ on $\bD(G)^{g+1} = \bD(G)^g\times G^2$ is given by the fusion (in the sense of \cite[Theorem 6.1]{AMM}) of the quasi-Hamiltonian structure $(\bD(G)^g, \omega^{\AMM}_{\bD(G), g})$ and the quasi-Hamiltonian structure $(\bD(G), \omega^{\AMM}_{\bD(G), 1})$. We have
\[\omega_{X_{\tw}}|_U = \omega^{\AMM}_{\bD(G), g+1} |_U.\]
Under the isomorphism \eqref{eq:framedsymplectic} the symplectic structure $\omega_{X_{\tw}}$ goes to a symplectic structure $\omega_1$ on $\widehat{S}$. With respect to the formal moment map $\mu_g\colon \widehat{S}\rightarrow \widehat{G}$ we have
\[\omega_1 - \omega_0 = \mu_g^* \beta\]
for a closed two-form $\beta$ on $\widehat{G}$. Let
\[\omega_t = \omega_0 + t\mu_g^*\beta.\]
The moment map condition implies that $\omega_t$ is nondegenerate along $\mu^{-1}(1)$ and hence on $\widehat{S}$. We may find a one-form $\alpha$ on $\widehat{G}$ such that $\alpha|_1 = 0$ and $\ddr \alpha = \beta$. We will now apply Moser's trick. The equation
\[\iota_{v_t} \omega_t = -\mu_g^*\alpha\]
uniquely determines a time-dependent vector field $v_t$ which vanishes on $\mu^{-1}(1)$. Let $\cI$ be the ideal sheaf of $\mu^{-1}(1)\subset \widehat{S}$. Let us now show that $v_t$ acts by zero on the conormal sheaf $\cI/\cI^2$ of $\mu^{-1}(1)\subset \widehat{S}$. The ideal $\cI$ is generated by $\mu^* f$ for $f\in\cO_{\widehat{G}}$ vanishing at $1\in G$. Using the moment map equation as in \cite[Definition 2.5]{GaJS} we have to show that for every $\xi\in\fg$ the function
\[\iota_{a(\xi)}\iota_{v_t}\omega_0 = -\iota_{a(\xi)} \mu_g^* \alpha - t \iota_{a(\xi)} \iota_{v_t} \mu_g^*\beta\]
vanishes to second order along $\mu^{-1}(1)$. Indeed, this follows from the following facts:
\begin{enumerate}
    \item The pushforward of the action vector field $a(\xi)$ under $\mu$ is the action vector field which vanishes at $1\in G$ since it is the fixed point under conjugation.
    \item $\alpha$ vanishes at $1\in G$ by construction.
    \item $v_t$ vanishes along $\mu^{-1}(1)$.
\end{enumerate}
We are in the situation of \cref{prop:formalautomorphisms} and thus we may integrate $v_t$ to its flow $\rho_t\colon \widehat{S}\rightarrow \widehat{S}$. The flow preserves $\mu^{-1}(1)$ since $v_t$ vanishes along $\mu^{-1}(1)$. Moreover,
\[\frac{d(\rho_t^* \omega_t)}{dt} = \rho_t^*\left(\cL_{v_t} \omega_t+ \frac{d\omega_t}{dt}\right) = 0\]
which implies that $\rho_t^*\omega_t = \const$. In particular, $\rho_1^*\omega_1 = \omega_0$, i.e. $\rho_1\colon (\widehat{S}, \omega_0)\rightarrow (\widehat{S}, \omega_1)$ is a symplectomorphism which preserves $\mu^{-1}(1)$ as required.
\end{proof}

Combining \cref{prop:twistedLocidentification} and \cref{prop:DTcohomologyLocstackscheme} we get the following.

\begin{cor}\label{cor:HPsharp}
There is an isomorphism
\[\rH^\bullet(\Loc_{\SL_2}^{\fr}(M), \varphi_{\Loc_{\SL_2}^{\fr}(M)})\cong \HP^\bullet_\sharp(M).\]
In particular, there is an isomorphism
\[\rH^0_{\blacktriangle}(\Loc_{\SL_2}(M), \varphi_{\Loc_{\SL_2}(M)})\cong \HP^0_\sharp(M).\]
\end{cor}

\subsection{Period in the abelian case}\label{sect:obsabelian}

Continue with the notation from \cref{sect:skein}. In particular, we have a deformation quantization $\rD_q(G^g)$ of $(\bD(G)^g, \pi_{\bD(G), g})$, a Poisson automorphism $\sigma\colon \bD(G)^g\rightarrow \bD(G)^g$ together with its quantization $\sigma\colon \rD_q(G^g)\rightarrow \rD_q(G^g)$, a left $\rD_q(G^g)$-module $\cO_q(G^g)$ which is a deformation quantization of the smooth Lagrangian subvariety $L_0=G^g\subset G^{2g}$ and a right $\rD_q(G^g)$-module $\sigma(\cO_q(G^g))$ which is a deformation quantization of the smooth Lagrangian subvariety $L_1=\sigma(G^g)\subset G^{2g}$.

Let $\cA_S$ be the antiinvolutive DQ algebra on $S=S_{G, g}\subset \bD(G)^g$ obtained by localizing $\rD_q(G^g)$, $\cM_0$ the self-dual left $\cA_S$-module given by $\cO_q(G^g)$ and $\cM_1$ the right $\cA_S$-module given by $\sigma(\cO_q(G^g))$. By construction the diffeomorphism $\sigma\colon \Sigma\rightarrow \Sigma$ induces an isomorphism $\SkAlgint_G(\Sigma^\ast)\rightarrow \SkAlgint_G(\Sigma^\ast)$ compatible with antiinvolutions. Therefore, by \cref{prop:DqGproperties}(1) we get that $\sigma\colon \rD_q(G^g)\rightarrow \rD_q(G^g)$ is compatible with antiinvolutions and hence $\cM_1$ is a self-dual $\cA_S$-module. In particular, we are in the setting of \cref{sect:DQ}. Thus, we obtain the period of the quantized Lagrangian intersection
\[\Per(G) = \Per_{\cap}(\cA_S, \cM_0, \cM_1)\in\rH^1_{\dR}(\Loc^{\fr}_G(M))[\![\hbar^2]\!].\]

In this section we set $G=T$ a torus and our goal is to compute the class $\Per(T)$. Recall from \cite{GrothendieckDR,HartshorneDR} that for any complex scheme $X$ of finite type and its analytification $X^{\an}$ the natural morphism $\rH^p_{\dR}(X)\rightarrow \rH^p_{\dR}(X^{\an})$ is an isomorphism. In particular, it is enough to compute the period $\Per(T)$ by working with complex analytic spaces.

Recall from \cref{ex:quantumtorus} that for $G=T$ the algebra $\rD_q(T^g)$ is a quantum torus; as a first step, we compute its period.

\begin{prop}\label{prop:quantumtorusperiod}
The period $\Per(\cA_S)$ is constant, i.e. the quantum torus $\rD_q(T^g)$ is a canonical DQ algebra.
\end{prop}
\begin{proof}
As in \cref{ex:quantumtorus} the DQ algebra $\cA_S=\rD_q(T^g)$ is $\C[\rH_1(\Sigma; \Lambda)][\![\hbar]\!]$ with a topological $\C[\![\hbar]\!]$-basis $A_\gamma$ for $\gamma\in\rH_1(\Sigma;\Lambda)$ and the star product
\[A_{\gamma_1}\cdot A_{\gamma_2} = \exp(\hbar \langle \gamma_1, \gamma_2\rangle) A_{\gamma_1+\gamma_2},\]
where $\langle -, -\rangle$ is the natural pairing on $\rH_1(\Sigma; \Lambda)$ which combines the intersection pairing and the pairing $(-, -)$ on $\Lambda$.

Consider the map $\exp\colon \C\rightarrow \C^\times$ whose kernel is $2\pi i\Z$. Then we have the universal cover
\[\exp\colon \widetilde{S} = \rH^1(\Sigma; \Lambda^\vee\otimes_\Z\C)\longrightarrow S=\rH^1(\Sigma; \Lambda^\vee\otimes_\Z\C^\times)\]
with $\Gamma=\rH^1(\Sigma; \Lambda^\vee)$ the group of deck transformations which we identify with $\rH_1(\Sigma; \Lambda^\vee)$ using the intersection pairing. Since $\rH^2_{\dR}(\widetilde{S}) = 0$, we get
\[\rH^2_{\dR}(S)[\![\hbar]\!]\cong \rH^2(\Gamma; \C[\![\hbar]\!]).\]
Thus, to compute the period $\Per(\cA_S)$ of the quantization of $S$ we have to compute the $\Gamma$-equivariant period of the quantization of $\widetilde{S}$.

For $\gamma\in\rH_1(\Sigma; \Lambda)$ let $a_\gamma$ be the corresponding linear function on $\widetilde{S}$. Then we have $\exp^* A_\gamma = \exp(a_\gamma)$. The induced star product of two holomorphic functions $f,g$ on $\widetilde{S}$ is thus given by the Moyal formula
\[f\cdot g = m(\exp(\hbar\pi)(f\otimes g)),\]
where $\pi$ is the Poisson structure on $\widetilde{S}$ and $m$ the usual product of functions. We have an $\hbar$-connection on this DQ algebra given by setting
\[D_\cA(a_\gamma) = a_\gamma/2,\qquad D_\cA(\hbar) = \hbar.\]
For $\alpha\in\rH_1(\Sigma; \Lambda^\vee)$ consider the corresponding translation operator $\tau_\alpha\colon \widetilde{S}\rightarrow \widetilde{S}$ satisfying
\[\tau_\alpha^*(a_\gamma) = a_\gamma + 2\pi i\langle \alpha, \gamma\rangle.\]
Then
\[(\tau_\alpha^*)^{-1} D_\cA \tau^*_\alpha - D_\cA = \frac{1}{\hbar}[P_\alpha, -],\qquad P_\alpha = -\frac{\pi i a_\alpha}{2}.\]
If we define $c(\alpha, \beta) = P_{\alpha+\beta}-P_\beta-(\tau^*_{\beta})^{-1}(P_\alpha)$, then we have
\[c(\alpha, \beta) = \pi^2 \langle \beta, \alpha\rangle\]
which defines a group 2-cocycle representing the obstruction class for a $\Gamma$-equivariant $\hbar$-connection on $\widetilde{S}$. From \cref{cor:hbarconnectionDL} and the above formula we deduce that $(1-\hbar\partial_\hbar) \Per(\cA_S)$ is constant. But since $\cA_S$ has an antiinvolution with $A_\gamma^* = A_\gamma$, by \cref{prop:periodproperties1}(2) we get that $\Per(\cA_S)$ is a power series in $\hbar^2$. Combining the two claims, we get that $\Per(\cA_S)$ is constant.
\end{proof}

\begin{remark}
The computation of the period of the quantum torus given above is essentially the same as in \cite{BSY}. It was previously computed in \cite[Proposition 3.5]{RocheSzenes} using the canonical trace and in \cite[Theorem 6.9]{LindbergPym} using Hodge theory.
\end{remark}

\begin{prop}\label{prop:obsGm}
We have $\Per(T) = 0$.
\end{prop}
\begin{proof}
Consider a Lagrangian decomposition
\[\rH_1(\Sigma; \Lambda)\cong \rH_1(U_i; \Lambda)\oplus \rH_1(U_i; \Lambda)^\vee\]
and denote $\Gamma_i = \rH_1(U_i; \Lambda)^\vee\cong \rH^1(U_i; \Lambda^\vee)\subset \Gamma$. Using this decomposition we write elements $\gamma\in\rH_1(\Sigma; \Lambda)$ as pairs $(\lambda, \mu)$, where $\lambda\in\Gamma_i^\vee$ and $\mu\in\Gamma_i$. As in \cref{ex:quantumtorus} the $\cA_S$-module $\cM_i$ is $\C[\Gamma_i^\vee][\![\hbar]\!]$ with a topological $\C[\![\hbar]\!]$-basis $B_\nu$ for $\nu\in\Gamma_i^\vee$ and the left $\cA_S$-module structure given by
\[A_{\lambda, \mu}\cdot B_\nu = \exp(-\hbar (\lambda+2\nu, \mu))B_{\lambda + \nu}.\]

Consider the universal cover
\[\exp\colon \widetilde{L}_i = \rH^1(U_i; \Lambda^\vee\otimes_\Z\C)\longrightarrow L_i=\rH^1(U_i; \Lambda^\vee\otimes_\Z\C^\times)\]
with $\Gamma_i$ the group of deck transformations, where $\widetilde{L}_i\subset \widetilde{S}$ is Lagrangian. Components of $L_0\cap L_1$ are parametrized by torsion elements $[\gamma]\in \Gamma / (\Gamma_0+\Gamma_1)$. Then
\[L_0\cap L_1 = \coprod_{[\gamma]\in (\Gamma / (\Gamma_0+\Gamma_1))^{\tors}} \widetilde{L}_0\cap (\widetilde{L}_1 + \gamma) / (\Gamma_0\cap \Gamma_1).\]

Denote by $b_\nu$ for $\nu\in\rH_1(U_i; \Lambda)$ the corresponding linear function on $\widetilde{L}_i$. Then the $\hbar$-connection $D_\cA$ on the DQ algebra $\exp^* \cA_S$ defined in the proof of \cref{prop:quantumtorusperiod} extends to an $\hbar$-connection $(D_\cA, D_{\cM_i})$ on the pair $(\exp^*\cA_S, \exp^* \cM_i)$ quantizing $(\widetilde{S}, \widetilde{L}_i)$ with
\[D_{\cM_i}(b_\nu) = b_\nu / 2,\qquad D_{\cM_i}(\hbar) = \hbar.\]
Moreover, the pair $(D_\cA, D_{\cM_i})$ is $\Gamma_i$-equivariant with the $\Gamma_i$-equivariance data provided by $P_\alpha=-\pi i a_\alpha/2$ as in the proof of \cref{prop:quantumtorusperiod}. Indeed:
\begin{enumerate}
    \item The 2-cocycle $c(\alpha, \beta) = \pi^2 \langle \beta, \alpha\rangle$ vanishes when restricted to $\alpha,\beta\in \Gamma_i$ since $\Gamma_i\subset \rH_1(\Sigma; \Lambda^\vee)$ is Lagrangian with respect to the intersection pairing.
    \item $P_\alpha|_{L_i} = 0$ since the composite $\Gamma_i\rightarrow \rH_1(\Sigma; \Lambda^\vee)\rightarrow \rH_1(U_i; \Lambda^\vee)$ is zero.
\end{enumerate}

Therefore, by \cref{prop:periodquantizedLagrangianintersection} we get that $\Per(T) = 0$ on the trivial connected component $\tilde{L}_0\cap \tilde{L}_1 / (\Gamma_0\cap \Gamma_1)$ of $L_0\cap L_1$. The quantization of $(\tilde{S}, \tilde{L}_1+\gamma)$ is obtained from the quantization $(\exp^*\cA_S, \exp^*\cM_1)$ of $(\tilde{S}, \tilde{L}_1)$ by applying the automorphism $\tau_\gamma$. Since $\langle \gamma, \alpha\rangle = 0$ for every $\alpha\in\Gamma_0\cap \Gamma_1$, we get that $\Per(T) = 0$ on all components of $L_0\cap L_1$.
\end{proof}

\subsection{Cohomology computation}

The goal of this section is to compute a certain cohomology group which will be used in the next section to compute the period in the nonabelian case. Throughout this section the cohomology $\rH^p(X)$ for a complex algebraic stack $X$ will mean the cohomology with complex coefficients and $G$ denotes a connected semisimple group with maximal torus $T$. Consider the moment map $\mu_g\colon G^{2g}\rightarrow G$ as in \eqref{eq:momentmap} and let $\mu_g^{-1}(1)_0\subset \mu_g^{-1}(1)$ be the connected component of the element $(1, \dots, 1)\in G^{2g}$. The inclusion $T^{2g}\rightarrow G^{2g}$ factors through
\[T^{2g}\longrightarrow \mu_g^{-1}(1)_0.\]

\begin{prop}\label{prop:RepGonedimensional}
Let $G$ be a connected semisimple group and $g\geq 1$. Suppose either $g\neq 2$ or the universal cover $\tilde{G}\rightarrow G$ has no $\SL_3$ factor. Then the restriction morphism
\[\rH^2(\mu_g^{-1}(1)_0)\longrightarrow \rH^2(T^{2g})\]
is injective.
\end{prop}

To prove the above statement we will show a related statement which might be of independent interest. Let $\Sigma$ be a connected smooth projective curve of genus $g$. Let $\B G = [\pt / G]$ be the classifying stack of $G$. Consider the following algebraic stacks:
\begin{itemize}
    \item $\Bun_G(\Sigma)$ is the moduli stack of $G$-bundles on $\Sigma$.
    \item $\Higgs_G(\Sigma)$ is the moduli stack of $G$-Higgs bundles on $\Sigma$ and $\Higgs_G^{\ss}(\Sigma)\subset \Higgs_G(\Sigma)$ is the open substack of semistable $G$-Higgs bundles. There is a natural morphism $\Bun_G(\Sigma)\rightarrow \Higgs_G(\Sigma)$ given by setting the Higgs field to be zero.
    \item $\Loc_G(\Sigma) = [\Hom(\pi_1(\Sigma), G)/G]$ is the moduli stack of $G$-local systems.
\end{itemize}

For a $G$-Higgs bundle $(P_G, \theta_G)\in\Higgs_G(\Sigma)$ and a $G$-representation $V$ we denote by
\[\rH^\bullet(P_G, \theta_G, V) = \rH^\bullet(\Sigma, P_G\times^G V\xrightarrow{[\theta_G, -]} P_G\times^G V\otimes K_\Sigma)\]
the corresponding Higgs cohomology. We denote by $\Bun^0_G(\Sigma)$ the connected component of the trivial $G$-bundle and similarly for the other stacks.

\begin{remark}
For $G$ connected semisimple we have
\[\pi_0(\Bun_G(\Sigma))\cong \pi_0(\Higgs_G(\Sigma))\cong \pi_0(\Higgs^{\ss}_G(\Sigma))\cong \pi_0(\Loc_G(\Sigma))\cong \pi_1(G).\]
In particular, if $G$ is simply-connected, all these stacks are connected.
\end{remark}

We have a natural isomorphism $\rH^{2k}(\B G)\cong \Sym^k(\fg^*)^G$. If $X_G$ denotes any of the above stacks, there is a natural morphism
\[\rH^n(\B G)\longrightarrow \rH^{n-2}(X_G)\]
given by the pullback along the evaluation map and integration along $\Sigma$.

\begin{thm}\label{thm:Higgscohomology}
Let $G$ be a connected semisimple group and $g\geq 1$. Suppose either $g\neq 2$ or the universal cover $\tilde{G}\rightarrow G$ has no $\SL_3$ factor. Let $X_G$ be one of the following stacks:
\begin{enumerate}
    \item $X_G = \Bun^0_G(\Sigma)$.
    \item $X_G = \Higgs^0_G(\Sigma)$.
    \item $X_G = \Higgs^{0, \ss}_G(\Sigma)$.
    \item $X_G = \Loc^0_G(\Sigma)$.
\end{enumerate}
Then $\rH^0(X_G)$ is one-dimensional, $\rH^1(X_G) = 0$ and the morphism
\[\rH^4(\B G)\longrightarrow \rH^2(X_G)\]
is an isomorphism.
\end{thm}

\begin{proof}[Proof of \cref{prop:RepGonedimensional} assuming \cref{thm:Higgscohomology}]
We have $\Loc^0_G(\Sigma)\cong [\mu_g^{-1}(1)_0/G]$. Using the Serre spectral sequence and the vanishing of the cohomology of $\B G$ in degrees $1$, $2$ and $3$ we get that the pullback map
\[\rH^2(\Loc^0_G(\Sigma))\longrightarrow \rH^2(\mu_g^{-1}(1)_0)\]
is an isomorphism. Consider the commutative diagram
\[
\xymatrix{
\rH^4(\B G) \ar[r] \ar[d] & \rH^2(\Loc_G^0(\Sigma)) \ar[r] \ar[d] & \rH^2(\mu^{-1}_g(1)_0) \ar[d] \\
\rH^4(\B T) \ar[r] & \rH^2(\Loc_T(\Sigma)) \ar[r] & \rH^2(T^{2g}).
}
\]
The morphisms in the top row are isomorphisms (by \cref{thm:Higgscohomology}(4) and what we have just proved). Thus, we have to show that the composite $\rH^4(\B G)\rightarrow \rH^4(\B T)\rightarrow \rH^2(T^{2g})$ is injective. We may identify
\[\rH^2(T^{2g})\cong \wedge^2(\ft^*\otimes_\Z \rH_1(\Sigma; \Z)),\]
i.e. the space of alternating forms on $\ft\otimes_\Z\rH^1(\Sigma; \Z)$. The map $\rH^4(\B G)\rightarrow \rH^2(T^{2g})$ sends a $W$-invariant symmetric bilinear form $(-, -)$ on $\ft$ to the alternating form
\[x_1\otimes\alpha_1, x_2\otimes \alpha_2\mapsto (x_1, x_2)\int_\Sigma \alpha_1\wedge \alpha_2\]
on $\ft\otimes_\Z\rH^1(\Sigma; \Z)$. Since $g\geq 1$, this map is injective.
\end{proof}

To prove \cref{thm:Higgscohomology} we will use the following cohomology vanishing result. For a closed substack $Z\subset X$ of an algebraic stack we denote by $\rH^\bullet_Z(X) = \rH^\bullet(Z, i^! \C_X)$, where $i\colon Z\rightarrow X$ is the inclusion, the cohomology of $X$ with support on $Z$. It fits into a long exact sequence
\[\dots\longrightarrow \rH^p_Z(X)\longrightarrow \rH^p(X)\longrightarrow \rH^p(X\setminus Z)\longrightarrow \dots\]

\begin{lm}\label{lm:lcicohomologyvanishing}
Let $X$ be an algebraic stack which is a local complete intersection of pure dimension $\dim X$ and $Z\subset X$ a closed substack of dimension $\leq d$. Then $\rH^p_Z(X) = 0$ for $p < \dim X - d$.
\end{lm}
\begin{proof}
Since $X$ is a local complete intersection of pure dimension $\dim X$, the sheaf $\C_X[\dim X]$ is perverse: indeed, the claim is smooth local on $X$ in which case it follows from the case when $X$ is a scheme \cite[Theorem 5.1.20]{Dimca}. Therefore, if $i\colon Z\rightarrow X$ denotes the inclusion, we have that $i^! \C_X[\dim X]$ has perverse cohomology in nonnegative degrees. By the assumption on the dimension of $Z$ we have that $\C_Z[d]$ has perverse cohomology in nonpositive degrees. Therefore, $\Hom_{\bD(Z)}(\C_Z[d], i^! \C_X[\dim X])$, where $\bD(Z)$ is the derived category of sheaves on $Z$, is concentrated in nonnegative cohomological degrees.
\end{proof}

\begin{cor}\label{cor:openstratificationrestriction}
Let $X$ be an algebraic stack which is a local complete intersection of pure dimension $\dim X$ and which is equipped with a stratification with an open stratum $U\subset X$. Suppose the dimension of the strata in $X\setminus U$ are at most $d$. Then the restriction map
\[\rH^p(X)\longrightarrow \rH^p(U)\]
is an isomorphism for $p \leq \dim X - d - 2$ and injective for $p = \dim X - d - 1$.
\end{cor}

We will also need an estimate on the dimension of the moduli stack of parabolic Higgs bundles. Fix a Borel subgroup $B\subset G$ with a maximal torus $T\subset B$. Let $\Phi\supset \Phi^+\supset \Delta$ the sets of all, positive and simple roots. For a root $\beta\in\Phi$ we denote by $\fg_\beta\subset \fg$ the corresponding root space. Let $\Lambda_G=\Hom(T, \Gm)$ and $\hLambda_G = \Hom(\Gm, T)$ be the character and cocharacter lattices. Denote their rationalizations by $\Lambda^\Q_G = \Lambda_G\otimes_\Z\Q$ and $\hLambda^\Q_G = \hLambda_G\otimes_\Z\Q$. Let $P\subset G$ be a standard parabolic subgroup (i.e. a parabolic subgroup containing $B$) with Levi factor $L$. Let $\hLambda_{G, P} = \pi_1(P)$ and recall the slope map $\phi_P\colon \hLambda_{G, P}\rightarrow \hLambda^\Q_G$ from \cite[Section 2.1]{Schieder}. It is constructed so that for a character $\lambda\colon P\rightarrow \Gm$ and $d\in\pi_1(P)$ we have
\[\langle \phi_P(d), \lambda\rangle = \langle d, \lambda\rangle,\]
where the pairing on the left is between $\hLambda^\Q_G$ and $\Lambda^\Q_G$ and on the right between $\pi_1(P)$ and $\Hom(P, \Gm)$.

By \cite[Theorem 8.4.3]{Springer} standard parabolic subgroups are in bijection with subsets $I\subset \Delta$ of roots appearing in the root decomposition of the Lie algebra of $L$; we denote by $[I]\subset \Phi$ the root system of $L$. For every $\alpha\in I$ and $d\in\pi_1(P)$ we have
\[\langle \phi_P(d), \alpha\rangle = 0.\]

\begin{defn}
Let $P\subset G$ be a standard parabolic subgroup corresponding to a subset $I\subset \Delta$ of simple roots. An element $d\in\pi_1(P)$ is \defterm{dominant $P$-regular} if $\langle \phi_P(d), \alpha\rangle > 0$ for every $\alpha\in\Delta\setminus I$.
\end{defn}

Let $\Higgs_P(\Sigma)$ be the stack of $P$-Higgs bundles and denote by $\Higgs^{\ss}_P(\Sigma)$ the stack which fits into a Cartesian square
\[
\xymatrix{
\Higgs^{\ss}_P(\Sigma) \ar[r] \ar[d] & \Higgs_P(\Sigma) \ar[d] \\
\Higgs^{\ss}_L(\Sigma) \ar[r] & \Higgs_L(\Sigma)
}
\]

For $d\in\pi_1(P)$ we denote by $\Higgs^{d, \ss}_P(\Sigma)$ the stack of semistable $P$-Higgs bundles whose underlying $P$-bundle has degree $d\in\pi_1(P)$.

\begin{remark}
The notation $\Higgs^0_G(\Sigma)$ is consistent with the previous definition as the moduli stack of $G$-Higgs bundles of degree $0$ is connected.
\end{remark}

\begin{lm}\label{lm:HiggsPdimension}
Let $P\subset G$ be a standard parabolic subgroup with Levi factor $L$. Suppose $g\geq 2$. Let $d\in\pi_1(P)$ be a dominant $P$-regular element. Then
\[\dim \Higgs^{d, \ss}_P(\Sigma)= (2g-2)\dim P + \dim Z(L).\]
\end{lm}
\begin{proof}
By \cite[Proposition 2.2]{Fringuelli} we have
\[\dim\Higgs_L(\Sigma) = (2g-2)\dim L + \dim Z(L).\]
If $P=G$, the claim is proven. Let us now assume that $P\subset G$ is a proper parabolic. Consider the morphism
\[\pi\colon \R\Higgs^{d, \ss}_P(\Sigma)\longrightarrow \R\Higgs^{d, \ss}_L(\Sigma)\]
of the natural derived enhancements. We will now prove that $\pi$ is smooth.

For a point $(P_P, \theta_P)\in \Higgs^{d, \ss}_P(\Sigma)$, where $P_P$ is a principal $P$-bundle of degree $d$ and $\theta_P\in\rH^0(\Sigma, P_P\times^P \fp\otimes K_\Sigma)$ its Higgs field, the cohomology of the relative cotangent complex is given by the Higgs cohomology
\[\rH^n(\bbL_{\R\Higgs^{d, \ss}_P(\Sigma)/\R\Higgs^{d, \ss}_L(\Sigma), (P_P, \theta_P)}) = \rH^{n+1}(P_P, \theta_P, \fu^*),\]
where $\fu$ is the Lie algebra of the unipotent radical of $P$. To show that $\pi$ is smooth, we have to show that the cohomology group for $n=-1$ vanishes.

Considering the filtration of $\fu$ by the lower central series and comparing to the associated graded we get that
\[\dim \rH^0(P_P, \theta_P, \fu^*)\leq \dim \rH^0(P_L, \theta_L, \fu^*),\]
where $(P_L, \theta_L)$ is the associated $L$-Higgs bundle. Thus, we have to show that $\rH^0(P_L, \theta_L, \fu^*) = 0$.

Let $\fu = \oplus_n \fu_n$ be a decomposition of $\fu$ into irreducible $L$-representations. Using \cite[Lemma 4.3(ii)]{BGO} we get that the associated Higgs bundle
\[V_n = P_L\times^L \fu_n^*\]
equipped with the Higgs field $\theta_n$ induced from $\theta_L$ is semistable for any $n$.

If $I\subset \Delta$ is the subset of simple roots appearing in the root decomposition of the Lie algebra of $L$, then
\[\fu = \bigoplus_{\beta\in\Phi^+\setminus [I]} \fg_\beta.\]
For any $\beta\in\Phi^+\setminus [I]$ we have $\beta = \sum_{\alpha\in\Delta} n_\alpha \alpha$, where all $n_\alpha\geq 0$ and for some $\alpha\in\Delta\setminus I$ we have $n_\alpha > 0$. In particular, $\det \fu_n$ has a $T$-weight $\lambda_n = \sum_{\alpha\in\Delta} m_\alpha \alpha$, where all $m_\alpha\geq 0$ and for some $\alpha\in\Delta\setminus I$ we have $m_\alpha > 0$. The degree of $V_n$ is
\[\deg(V_n) = -\langle d, \lambda_n\rangle = -\langle \phi_P(d), \lambda_n\rangle < 0.\]
Since $(V_n, \theta_n)$ is a semistable Higgs bundle of negative degree, it has no nonzero global $\theta_n$-invariant sections. Thus, $\rH^0(P_L, \theta_L, \fu_n^*) = 0$ and hence $\rH^0(P_P, \theta_P, \fu^*) = 0$. This finishes the proof that $\pi$ is smooth.

Since $\pi$ is smooth, the morphism of classical truncations $\Higgs^{d, \ss}_P(\Sigma)\rightarrow \Higgs^{d, \ss}_L(\Sigma)$ is smooth as well and
\[\dim(\Higgs^{d, \ss}_P(\Sigma)/\Higgs^{d, \ss}_L(\Sigma)) = \dim(\R\Higgs^{d, \ss}_P(\Sigma)/\R\Higgs^{d, \ss}_L(\Sigma)) = (2g-2)\dim U,\]
where the last equality is obtained from the standard Grothendieck--Riemann--Roch computation. Combined with the computation of $\dim \Higgs_L(\Sigma)$ this implies the result.
\end{proof}

\begin{proof}[Proof of \cref{thm:Higgscohomology}]
There is a natural $\rH^1(\Sigma; \rZ(G))$-action on $X_G$. Let $G_{\ad} = G / \rZ(G)$ and consider the commutative diagram
\[
\xymatrix{
\rH^4(\B G_{\ad}) \ar[r] \ar[d] & \rH^2(X_{G_{\ad}}) \ar[d] \\
\rH^4(\B G) \ar[r] & \rH^2(X_G)
}
\]
Since $\rH^4(\B G_{\ad})\rightarrow \rH^4(\B G)$ is an isomorphism and $\rH^2(X_{G_{\ad}})\rightarrow \rH^2(X_G)$ factors through $\rH^1(\Sigma; \rZ(G))$-invariants, we get that the image of $\rH^4(\B G)\rightarrow \rH^2(X_G)$ lands in $\rH^1(\Sigma; \rZ(G))$-invariants. Next, let $\tilde{G}\rightarrow G$ be the universal cover with kernel $\Gamma$. Then $\rH^2(X_G)\cong \rH^2(X_{\tilde{G}})^{\rH^1(\Sigma; \Gamma)}$. Since $\rH^1(\Sigma; \Gamma)$ acts trivially on $\rH^2(X_{\tilde{G}})$, we see that the claim for $\tilde{G}$ implies the claim for $G$. Thus, using the K\"unneth formula we can assume that $G$ is simple and simply-connected (and so we will drop the superscript $0$ from the notation).

Next, consider the commutative diagram
\[
\xymatrix{
\rH^4(\B G) \ar[r] \ar[d] & \rH^2(X_G) \ar[d] \\
\rH^4(\B T) \ar[r] & \rH^2(X_T)
}
\]
The map $\rH^4(\B G)\rightarrow \rH^4(\B T)\rightarrow \rH^2(X_T)$ is injective which is easily seen using an explicit description of $X_T$ (see the proof of \cref{prop:RepGonedimensional}). Thus, $\rH^4(\B G)\rightarrow \rH^2(X_G)$ is injective. Since $\rH^4(\B G)$ is one-dimensional, it is enough to prove that $\rH^2(X_G)$ and $\rH^0(X_G)$ are one-dimensional while $\rH^1(X_G)$ is zero-dimensional.

It is shown in \cite{NAHT} that there is an isomorphism $\rH^\bullet(\Loc_G(\Sigma))\cong \rH^\bullet(\Higgs_G^{\ss}(\Sigma))$. Thus, the claims (3) and (4) are equivalent. We will prove them in the complementary cases $g=1$ and $g\geq 2$. Let $K\subset G$ be a maximal compact subgroup.

\begin{enumerate}
    \item The claim about $\rH^\bullet(\Bun_G(\Sigma))$ follows from the Atiyah--Bott computation of the cohomology of gauge groups over Riemann surfaces, see \cite[Formula (2.9)]{AtiyahBott} for the case $K=\mathrm{U}(n)$ which generalizes to the case of any compact Lie group. Alternatively, it follows from the computation of $\rH^\bullet(\Bun_G(\Sigma))$ via nonabelian Poincar\'e duality as in \cite[Theorem 1.4.9]{GaitsgoryLurie}.
    \item The morphism $\Higgs_G(\Sigma)_0\rightarrow \Bun_G(\Sigma)_0$ is an $\bA^1$-deformation retract, so the morphism $\rH^\bullet(\Bun_G(\Sigma))\rightarrow \rH^\bullet(\Higgs_G(\Sigma))$ is an isomorphism. Thus, this claim follows from claim (1).
    \item Suppose $g\geq 2$. By claim (2) it is enough to show that the restriction $\rH^n(\Higgs_G(\Sigma))\rightarrow \rH^n(\Higgs_G^{\ss}(\Sigma))$ is an isomorphism for $n=0,1,2$. It is shown in \cite{BeilinsonDrinfeld} that $\Higgs_G(\Sigma)$ is a local complete intersection of dimension
    \[\dim\Higgs_G(\Sigma) = (2g-2)\dim G.\]
    Now consider the Harder--Narasimhan stratification of $\Higgs^0_G(\Sigma)$:
    \[\Higgs^0_G(\Sigma) = \coprod_{(P, d)} \Higgs^{d, \ss}_P(\Sigma),\]
    where the strata are parametrized by pairs consisting of a standard parabolic subgroup $P\subset G$ and a coweight $d\in\pi_1(P)$ whose image under $\pi_1(P)\rightarrow \pi_1(G)$ is zero and which is dominant $P$-regular. By \cref{lm:HiggsPdimension} we have
    \[\codim \Higgs^{d, \ss}_P(\Sigma) = (2g-2)\dim U - \dim Z(L),\]
    where $U\subset P$ is the unipotent radical and $L = P/U$ is the Levi quotient. As in \cite[Proposition 5.1]{Shu} for $P$ a proper parabolic we have that $\codim \Higgs^{d, \ss}_P(\Sigma)\geq 5$ unless $G=\SL_2$ with $g=2, 3$ or $G=\SL_3$ with $g=2$. Thus, apart from these exceptional cases the fact that $\rH^n(\Higgs_G(\Sigma))\rightarrow \rH^n(\Higgs^{\ss}_G(\Sigma))$ is an isomorphism for $n=0,1,2$ follows from \cref{cor:openstratificationrestriction}. The case $G=\SL_2$ and any $g\geq 2$ is analyzed in \cite[Theorem 1.1]{DWWW}, where it is shown that $\rH^2(\Higgs^{\ss}_{\SL_2}(\Sigma))$ and $\rH^0(\Higgs^{\ss}_{\SL_2}(\Sigma))$ are one-dimensional while $\rH^1(\Higgs^{\ss}_{\SL_2}(\Sigma)) = 0$.
    \item Suppose $g = 1$. Then $\Loc_G(\Sigma)$ deformation retracts onto $\Loc_K(\Sigma)$ \cite{PettetSouto}. Thus, it is enough to prove the claim for the maximal compact subgroup. This immediately follows from the computation of the cohomology of the space of commuting pairs of elements in $K$ given in \cite{Baird}.
\end{enumerate}
\end{proof}

\begin{remark}
While we do not know $b_2(\Higgs^{\ss}_{\SL_3}(\Sigma))$ (equivalently, $b_2(\Loc_{\SL_3}(\Sigma))$) for $g=2$, it is shown in \cite{Gothen} that the second Betti number of a non-identity component of $\Higgs^{\ss}_{\PGL_3}(\Sigma)$ (which is smooth) is $b_2 = 3$.
\end{remark}

\subsection{Proof of the main theorem}

Continue with the notation from \cref{sect:skein,sect:obsabelian}. In particular, $G$ denotes a general connected reductive group and $\Per(G)\in \hbar^2\rH^1_{\dR}(\Loc^{\fr}_G(M))[\![\hbar^2]\!]$. In this section we assemble all ingredients proven in the previous sections to relate the generic completed skein module to the cohomological DT invariant of the 3-manifold. Our first step is to generalize the computation of the period for $G$ a torus from \cref{prop:obsGm} to the case of a general connected reductive group $G$.

\begin{prop}\label{prop:obsvanishes}
We have $\Per(G) = 0$.
\end{prop}
\begin{proof}
As in the proof of \cref{prop:Mepsselfdual} consider the isogeny $G\rightarrow G/[G, G]\times G/Z(G)$. The construction of the period is obviously compatible with isogenies and products. So, using that $\Per(T)=0$ by \cref{prop:obsGm} we are reduced to showing that $\Per(G) = 0$ for $G$ connected semisimple which we assume from now on. As in \cref{rmk:Heegaardstabilization} we may assume that the Heegaard genus satisfies $g\geq 3$.

Since $G$ is connected semisimple, $\rH^1_{\dR}(G) = 0$ and hence $\rH^1_{\dR}(G^g) = 0$. The Lagrangians $L_0, L_1\subset G^{2g}$ factor through $\mu_g^{-1}(1)$; since they are moreover connected, they factor through $\mu_g^{-1}(1)_0$. Then by \cref{prop:periodproperties2}(2) it is enough to show that the restriction of the period $\Per(\cA_S)|_{\mu_g^{-1}(1)_0}$ is constant.

Recall that in \cref{sect:QDO} we have defined the $(\rD_q(T^g), \rD_q(G^g))$-bimodule $\rM_q(B^g)$ simple along $B^{2g}\subset G^{2g}\times T^{2g}$. Thus, using \cite[Theorem 1.1.4, Lemma 5.3.5]{BGKP} we get $\Per(\cA_S)|_{B^{2g}} = \Per(\rD_q(T^{g}))|_{B^{2g}}$. The projection $B^{2g}\rightarrow T^{2g}$ is a homotopy equivalence; thus, using that $\Per(\rD_q(T^{g}))$ is constant by \cref{prop:quantumtorusperiod} we get that $\Per(\cA_S)|_{T^{2g}}$ is constant. But by \cref{prop:RepGonedimensional} the restriction $\rH^2(\mu_g^{-1}(1)_0)[\![\hbar]\!]\rightarrow \rH^2(T^{2g})[\![\hbar]\!]$ is injective. Thus, $\Per(\cA_S)|_{\mu_g^{-1}(1)_0}$ is constant.
\end{proof}

We are ready to prove the main theorem.

\begin{thm}\label{thm:main}
Let $M$ be a closed oriented 3-manifold and $G$ a connected reductive group. Then there is an isomorphism of $\C(\!(\hbar)\!)$-vector spaces
\[\widehat{\Sk}^{\gen}_G(M)\cong \rH^0_{\blacktriangle}(\Loc_G(M), \varphi_{\Loc_G(M)})(\!(\hbar)\!).\]
\end{thm}
\begin{proof}
Combining \cref{prop:DTcohomologyLocstackscheme} and \cref{prop:LocGfrintersection} we get isomorphisms of $\C$-vector spaces
\[\rH^0_{\blacktriangle}(\Loc_G(M), \varphi_{\Loc_G(M)})\cong \rH^0(\Loc^{\fr}_G(M), \varphi_{\Loc^{\fr}_G(M)})\cong \rH^0(L_0\cap L_1, \varphi_{L_0\cap L_1}),\]
where the oriented d-critical structure on $L_0\cap L_1$ arises from the orientations of the Lagrangians $L_i\cong G^g\subset S_{G, g}$ defined by a Haar volume form. 

The left-hand side can be analyzed using the result of \cref{sect:DQDT}. Namely, we are in the following setting:
\begin{itemize}
    \item $\rD_q(G^g)$ is a deformation quantization of the Poisson variety $(\bD(G)^g, \pi_{\bD(G), g})$.
    \item $\cM_0 = \cO_q(G^g)$ is a self-dual DQ module simple along $L_0=G^g\subset G^{2g}$, see \cref{prop:DqGproperties} and \cref{prop:OqGselfudal} and similarly for $\cM_1 = \sigma(\cO_q(G^g))$ which is a self-dual DQ module simple along $L_1 = \sigma(L_0)$.
    \item The class $\Per_{\cap}(\cA_S, \cM_0, \cM_1)=\Per(G)\in\rH^1_{\dR}(L_0\cap L_1)[\![\hbar^2]\!]$ is zero by \cref{prop:obsvanishes}.
\end{itemize}

Therefore, using \cref{prop:skeinDQ} which relates $\widehat{\Sk}^{\gen}_G(M)$ to quantized Lagrangian intersections and \cref{thm:DQDT} which relates quantized Lagrangian intersections and the DT sheaf, we get an isomorphism of $\C(\!(\hbar)\!)$-vector spaces
\[\widehat{\Sk}^{\gen}_G(M)\cong \rH^0(L_0\cap L_1, \varphi_{L_0\cap L_1})(\!(\hbar)\!),\]
where the orientations of $L_i$ are induced by the isomorphism \eqref{eq:simpleDQmoduleorientation2} associated to the self-duality structures on $\cM_i$. Thus, it remains to show that the orientation of $L_i$ induced by a Haar volume form is isomorphic to the orientation constructed using the self-duality structure of $\cO_q(G^g)$ as a $\rD_q(G^g)$-module in \eqref{eq:simpleDQmoduleorientation2}.

Recall that the self-duality of $\cO_q(G^g)$ as a $\rD_q(G^g)$-module was defined in \cref{prop:OqGselfudal} using the self-duality of the augmentation module as a $\cO_q(G^g)$-module from \cref{prop:Mepsselfdual}. Thus, the trivialization of $K_{L_0}$ given by \eqref{eq:simpleDQmoduleorientation2} is given by the composite isomorphism
\[K_{L_0}\cong K_{L_0/\bD(G)^g}\cong \cO_{L_0}\otimes K_{\pt/G^g}\cong \cO_{L_0},\]
where the first isomorphism comes from the trivialization of $K_{\bD(G)^g}|_{L_0}$ using the symplectic volume form associated to the bivector $\pi_{\bD(G), g}$, the second isomorphism comes from the obvious compatibility of relative canonical bundles with products as the inclusion is $L_0=(G\times \{1\})^g\rightarrow (G\times G)^g$ and the third isomorphism is given by the isomorphism \eqref{eq:simpleDQmoduleorientation1} applied to the augmentation module over $\cO_q(G^g)$. To identify orientations it remains to show that the isomorphism $K_{L_0}\cong \cO_{L_0}$ is given by multiplying a Haar volume form by the square of a function. The second isomorphism $K_{L_0/\bD(G)^g}\cong \cO_{L_0}\otimes K_{\pt/G^g}$ is obviously invariant under left translations. The precise form of the last isomorphism is irrelevant as it involves trivializing a $\C$-vector space $K_{\pt/G^g}$. The claim then follows from \cref{cor:symplecticHaarDG} which relates the symplectic volume form on $S_{G, g}$ and a Haar volume form.
\end{proof}

\section{Applications}

In this section we list several applications of the isomorphism between the completed generic skein module and critical cohomology established in \cref{thm:main}.

\subsection{Parabolic induction}

In this section we will describe interesting structures on the completed generic skein module. Throughout the section $M$ will be a closed spin 3-manifold. Recall that every closed oriented 3-manifold admits a spin structure and the set of isomorphism classes of spin structures on $M$ is a torsor for $\rH^1(M; \Z/2\Z)$. We have the following analog of \cite[Corollary 9.12]{KPS} in our context.

\begin{thm}\label{thm:parabolicinduction}
Let $M$ be a closed spin 3-manifold and $G$ a connected reductive group. Let $P\subset G$ be a parabolic subgroup with Levi factor $L$. There is a $\C(\!(\hbar)\!)$-linear \defterm{parabolic induction map}
\[\ind_P\colon \widehat{\Sk}^{\gen}_L(M)\longrightarrow \widehat{\Sk}^{\gen}_G(M)\]
which has the following properties:
\begin{enumerate}
    \item For the parabolic subgroup $G\subset G$ the map
    \[\ind_G\colon \widehat{\Sk}^{\gen}_G(M)\longrightarrow \widehat{\Sk}^{\gen}_G(M)\]
    is the identity.
    \item For a pair of parabolic subgroups $P_1\subset G_1$ and $P_2\subset G_2$ with Levi factors $L_1$ and $L_2$ we have
    \[\ind_{P_1}\otimes \ind_{P_2} = \ind_{P_1\times P_2}\colon \widehat{\Sk}^{\gen}_{L_1}(M)\otimes \widehat{\Sk}^{\gen}_{L_2}(M)\longrightarrow \widehat{\Sk}^{\gen}_{G_1\times G_2}(M).\]
    \item Let $G_3$ be a connected reductive group with a parabolic subgroup $P_{23}\subset G_3$ with Levi factor $G_2$ and $P_{12}\subset G_2$ a parabolic subgroup with Levi factor $G_1$. Consider the parabolic subgroup $P_{13} = P_{12}\times_{G_2} P_{23}\subset G_3$ with Levi factor $G_1$. Then we have
    \[\ind_{P_{23}}\circ \ind_{P_{12}} = \ind_{P_{13}}\colon \widehat{\Sk}^{\gen}_{G_1}(M)\longrightarrow \widehat{\Sk}^{\gen}_{G_3}(M)\]
\end{enumerate}
\end{thm}
\begin{proof}
Using \cref{thm:main} we have to construct the parabolic induction map
\[\ind_P\colon \rH^0_{\blacktriangle}(\Loc_L(M), \varphi_{\Loc_L(M)})\longrightarrow \rH^0_{\blacktriangle}(\Loc_G(M), \varphi_{\Loc_G(M)})\]
satisfying the three properties. Consider the correspondence
\[
\xymatrix{
& \Loc_P(M) \ar_{\pi_L}[dl]\ar^{\pi_G}[dr] & \\
\Loc_L(M) && \Loc_G(M)
}
\]
In \cite[Proposition 9.11]{KPS} it is shown that there is an isomorphism
\[\zeta_P\colon \varphi_{\Loc_L(M)}\cong (\pi_L)_* \pi_G^! \varphi_{\Loc_G}(M)\]
satisfying local analogs of the three properties. The morphism $\pi_L\colon \Loc_P(M)\rightarrow \Loc_L(M)$ is safe in the sense of \cite[Definition 10.2.2]{DGfiniteness}. Therefore, $\zeta_P$ can be considered as an isomorphism
\[\zeta_P\colon \varphi_{\Loc_L(M)}\cong (\pi_L)_\blacktriangle \pi_G^! \varphi_{\Loc_G}(M).\]
We define the morphism $\ind_P$ by the composition
\begin{align*}
\rH^0_{\blacktriangle}(\Loc_L(M), \varphi_{\Loc_L(M)}) &\xrightarrow{\zeta_P} \rH^0_{\blacktriangle}(\Loc_L(M), (\pi_L)_\blacktriangle \pi_G^! \varphi_{\Loc_G}(M)) \\
&\cong \rH^0_{\blacktriangle}(\Loc_G(M), (\pi_G)_\blacktriangle \pi_G^! \varphi_{\Loc_G}(M)) \\
&\rightarrow \rH^0_{\blacktriangle}(\Loc_G(M), \varphi_{\Loc_G}(M)),
\end{align*}
where in the last step we have used the counit of the adjunction $(\pi_G)_\blacktriangle \pi_G^!\rightarrow \id$ which exists since $\pi_G\colon \Loc_P(M)\rightarrow \Loc_G(M)$ is schematic and proper by \cite[Theorem 3.47]{NaefSafronov}. The stated properties for $\ind_P$ follow from the corresponding properties of $\zeta_P$.
\end{proof}

\begin{remark}
We refer to \cite[Remark 9.13]{KPS} for the dependence of $\ind_P$ on the spin structure. In particular, $\ind_P$ is independent of the spin structure if the modular character $\Delta_P\colon L\rightarrow \Gm$ of $P$ is a square.
\end{remark}

A particularly interesting case of the parabolic induction map is the case $G = \GL_n$. Recall that there is a standard parabolic subgroup $P_{n, m}\subset \GL_{n+m}$ with Levi factor $\GL_n\times \GL_m$ which consists of matrices of the form
\[
\begin{pmatrix}
A_{nn} & B_{nm} \\
0 & D_{mm}
\end{pmatrix}
\]
with $A_{nn}\in\GL_n$ and $D_{mm}\in\GL_m$. Applying the parabolic induction map for this parabolic subgroup we obtain a Hall multiplication on the $\GL_n$ skein module, which is a variant of \cite[Theorem 9.15]{KPS}.

\begin{thm}\label{thm:hallmultiplication}
Let $M$ be a closed spin 3-manifold and
\[\widehat{\Sk}^{\gen}_{\GL}(M) = \bigoplus_{n\geq 0} \widehat{\Sk}^{\gen}_{\GL_n}(M).\]
Then the maps
\[\widehat{\Sk}^{\gen}_{\GL_n}(M)\otimes \widehat{\Sk}^{\gen}_{\GL_m}(M)\cong \widehat{\Sk}^{\gen}_{\GL_n\times \GL_m}(M)\xrightarrow{\ind_{P_{n, m}}} \widehat{\Sk}^{\gen}_{\GL_{n+m}}(M)\]
as well as the obvious isomorphism $e\colon \C(\!(\hbar)\!)\cong \widehat{\Sk}^{\gen}_{\GL_0}(M)$ define a graded algebra structure on $\widehat{\Sk}^{\gen}_{\GL}(M)$.
\end{thm}
\begin{proof}
The claim follows from the fact that
\[P_{n_1, n_2}\times_{\GL_{n_1+n_2}} P_{n_1+n_2, n_3} = P_{n_1, n_2, n_3} = P_{n_2, n_3}\times_{\GL_{n_2+n_3}} P_{n_1, n_2+n_3}\]
as well as the properties of the parabolic induction map from \cref{thm:parabolicinduction}.
\end{proof}

\subsection{Finite character stacks}

Let $M$ be a connected closed oriented 3-manifold and $G$ a connected reductive group as in \cref{sect:skein}. As before, let $\Loc_G(M)=\Hom(\pi_1(M), G) / G$ be the character stack and denote by
\[\Ch_G(M) = \Hom(\pi_1(M), G) \sslash G\]
the character scheme. A closed point $x\in\Ch_G(M)$ corresponds to a closed $G$-orbit on $\Hom(\pi_1(M), G)$. For a closed point $x\in\Ch_G(M)$ we denote by $G_x$ the stabilizer of a point on the closed orbit. As is well-known (see e.g. \cite[Proposition 2.19]{DrezetLuna}), $G_x$ is reductive (but possibly disconnected).

\begin{thm}\label{thm:SkfiniteLocG}
Suppose $\Ch_G(M)$ is finite and
\[\Loc_G(M) = \coprod_{x\in \Ch_G(M)} \B G_x.\]
Then
\[\widehat{\Sk}_G(M)\cong \cO(\Loc_G(M))[\![\hbar]\!].\]
\end{thm}
\begin{proof}
Recall from \cref{prop:LocGoriented} the orientation of the d-critical stack $\Loc_G(M)$ is specified by an isomorphism
\[\tau\colon \cO_{\Loc_G(M)}\xrightarrow{\sim} K^{\vir}_{\Loc_G(M)}\]
determined by the adjoint Reidemeister torsion. Since $\B G_x$ is smooth, it provides a critical chart for $\Loc_G(M)$, so we have the following:
\begin{enumerate}
    \item There is a canonical isomorphism
    \[f_x\colon K_{\B G_x}^{\otimes 2}\xrightarrow{\sim} K^{\vir}_{\Loc_G(M)}|_{\B G_x}.\]
    \item There is a canonical isomorphism $\varphi_{\Loc_G(M)}|_{\B G_x}\cong P_x\otimes_{\mu_2} \C_{\B G_x}[-\dim G_x]$, where $P_x$ is the $\mu_2$-torsor over $\B G_x$ which parametrizes isomorphisms $g_x\colon \cO_{\B G_x}\xrightarrow{\sim} K_{\B G_x}$ such that the composite
    \[\cO_{\B G_x}\xrightarrow{g_x\otimes g_x} K_{\B G_x}^{\otimes 2}\xrightarrow{f_x} K^{\vir}_{\Loc_G(M)}|_{\B G_x}\]
    coincides with $\tau$.
\end{enumerate}
From the above description of $P_x$ we see that it is the $\mu_2$-torsor $\cL_{\Delta_x}$ on $\B G_x$ associated to the modular character $\Delta_x\colon \pi_0(G_x)\rightarrow \mu_2$. Using \cref{prop:zerothrenormalizedcohomology} we get
\[\rH^0_\blacktriangle(\B G_x, P_x\otimes_{\mu_2} \C_{\B G_x}[-\dim G_x])\cong \C.\]
Thus, using \cref{thm:main} we get
\[\dim \rH^0_{\blacktriangle}(\Loc_G(M), \varphi_{\Loc_G(M)}) = \dim \cO(\Loc_G(M)).\]
Since $\widehat{\Sk}_G(M)$ is a complete $\C[\![\hbar]\!]$-module and $\widehat{\Sk}_G(M)/\hbar\cong \cO(\Loc_G(M))$ is finite-dimensional, by Nakayama's lemma we get that $\widehat{\Sk}_G(M)$ is a finitely generated module over $\C[\![\hbar]\!]$. Since the generic dimension $\dim_{\C(\!(\hbar)\!)} \widehat{\Sk}^{\gen}_G(M)$ coincides with the dimension $\dim_\C \widehat{\Sk}_G(M)/\hbar$, we get that $\widehat{\Sk}_G(M)$ is free by the structure theorem for finitely generated modules over a PID.
\end{proof}

\begin{example}\label{ex:skeinfigureeight}
Under the assumptions of \cref{thm:SkfiniteLocG} the ordinary skein module $\Sk_G(M)$ is not necessarily free over $\C[\![\hbar]\!]$. For instance, let $G=\SL_2$ and $M$ the closed oriented 3-manifold obtained by the slope $4$ surgery on the figure-eight knot (see \cite[Example 4.11]{GJS}). Then
\[\Loc_{\SL_2}(M)\cong \B\SL_2\coprod \B\SL_2\coprod \B\Gm\coprod \B\mu_2\coprod \B\mu_2\]
and so from \cref{thm:SkfiniteLocG} we get $\widehat{\Sk}_{\SL_2}(M)\cong \C[\![\hbar]\!]^{\oplus 5}$. However, $\dim_{\C(\!(\hbar)\!)} \Sk^{\gen}_{\SL_2}(M) = 7$, so using \cite[Proposition 4.10]{GJS} we get
\[\Sk_{\SL_2}(M)\cong \C(\!(\hbar)\!)^{\oplus 2}\oplus \C[\![\hbar]\!]^{\oplus 5}.\]
In particular, the Kauffman bracket skein module of $M$ is not tame in the sense of \cite{DKS}.
\end{example}

\printbibliography

\end{document}